\documentclass[a4paper,11pt]{amsart}
\usepackage[a4paper,hmargin={2.4cm,2.4cm},vmargin={2.4cm,2.4cm}]{geometry}
\usepackage{mathrsfs}
\usepackage[utf8]{inputenc}
\usepackage{comment}
\usepackage{color}
\usepackage[T1]{fontenc}
\usepackage{lmodern}
\usepackage{amsmath,amssymb,amsthm,mathtools}
\usepackage{etoolbox,needspace}
\usepackage[hidelinks]{hyperref}
\allowdisplaybreaks[4]
\newtheorem{thm}{Theorem}[section]
\AtBeginEnvironment{thm}{%
  \par
  \interlinepenalty=10000
  \predisplaypenalty=10000
  \postdisplaypenalty=10000
  \interdisplaylinepenalty=10000\relax
}
\newtheorem{cor}[thm]{Corollary}
\newtheorem{lem}[thm]{Lemma}
\newtheorem{prop}[thm]{Proposition}
\theoremstyle{remark}
\newtheorem{rem}[thm]{Remark}
\theoremstyle{definition}

\numberwithin{equation}{section}

\newcommand{\eps}{{\mathcal E}}
\newcommand{\R}{\mathbb R}

\newcommand{\N}{\mathbb N}
\newcommand{\e}{\varepsilon}

\newcommand{\ii}{\mathrm{i}}

\title[Sobolev regularity and Calder\'on--Zygmund estimates]{Sobolev regularity and Calder\'on--Zygmund estimates
for the symmetric p-Laplace system}

\author{Felice Iandoli, Berardino Sciunzi, Giuseppe Spadaro, Domenico Vuono}
\email[Felice Iandoli]{felice.iandoli@unical.it}
\email[Berardino Sciunzi]{berardino.sciunzi@unical.it}
\email[Giuseppe Spadaro]{giuseppe.spadaro@unical.it}
\email[Domenico Vuono]{domenico.vuono@unical.it}
\address{Dipartimento di Matematica e Informatica, Universit\`a della Calabria,
Ponte Pietro Bucci 31B, 87036 Arcavacata di Rende, Cosenza, Italy}
\keywords{Symmetric gradient, $p$-Laplace systems,
second-order regularity, Calder\'on--Zygmund estimates,
weighted estimates}

\subjclass[2020]{Primary 35B65, 35J47; Secondary 35J92, 35B45}
\date{}
\begin{document}
\begin{abstract}
We establish local second-order estimates for weak solutions of the
symmetric $p$-Laplace system
$-\operatorname{div}(|\mathcal Eu|^{p-2}\mathcal Eu)=f$
in $\Omega\subset\mathbb R^n$, where $n\ge2$ and $\mathcal Eu$ denotes
the symmetric gradient.
For $p$ in an explicit neighborhood of $2$ and $0<\alpha\le1/4$,
we obtain local $W^{1,2}$ estimates for the weighted symmetric gradient
$|\mathcal Eu|^{(p-2-\alpha)/2}\mathcal Eu$ under suitable assumptions on $f$.
For the stress tensor $|\mathcal Eu|^{p-2}\mathcal Eu$, we prove the same
regularity for a range of $p$ independent of $n$, assuming only that
$f\in L^2_{\mathrm{loc}}(\Omega)$.
For each $1<q<\infty$, we give quantitative conditions on $p$ and $f$
that yield local $W^{2,q}$ estimates for $u$.
The upper bound on $p$ is independent of $n$ for every $q>1$.
For $q\ge2$, the lower bound is also independent of $n$.
As $q\to\infty$, the upper bound on $p-2$ is of order $1/(q-1)$,
and we show that this order is optimal.
For $q>n$, the estimates imply local $C^{1,1-n/q}$ regularity.
A key step for $q\ge2$ is a Calder\'on--Zygmund estimate for the
symmetric Laplacian with constant $C(q-1)$, where $C$ is independent
of $n$ and $q$. 
\end{abstract}
\maketitle
\addtolength{\abovedisplayskip}{0pt minus 1.5pt}
\addtolength{\belowdisplayskip}{0pt minus 1.5pt}
\tableofcontents
 
\section{Introduction}

In this work, we investigate the system 
\begin{equation}\label{eq:system}
-\operatorname{div}(\mathcal A_p(\eps u))=f\qquad\text{in }\Omega,
\end{equation}
where $\Omega$ is an open subset of $\R^n$, $n\ge2$, and
$u:\Omega\to\R^n$ is a vector-valued function. Here $\eps u$ denotes the symmetric gradient of $u$,
namely
\[
\eps u=\frac12\bigl(\nabla u+(\nabla u)^T\bigr).
\]
Moreover, for \(1<p<\infty\), we define the nonlinear operator \(\mathcal A_p:\mathbb R^{n\times n}\to\mathbb R^{n\times n}\) by
\begin{equation}\label{eq:Ap}
\mathcal A_p(\xi):=|\xi|^{p-2}\xi.
\end{equation}
The quantity $\mathcal A_p(\eps u)$ is referred to as the stress tensor.

\subsection*{State of the art}Nonlinear partial differential systems involving the symmetric gradient $\eps u$ constitute an important class of problems in continuum mechanics and fluid dynamics. A prominent related example is provided by the mathematical modeling of non-Newtonian fluids, which leads to the so called $p$-Stokes system. This system couples the momentum balance equation with an incompressibility constraint and includes the pressure as an additional unknown. Within this framework, the tensor $\mathcal A_p(\eps u)$ describes the viscous response of the fluid. We refer to \cite{Ladyzenskaja1967,MalekNecasRuzicka1993} for classical contributions to this theory.

From a mathematical perspective, system \eqref{eq:system} can be regarded as the symmetric-gradient analogue of the classical \(p\)-Laplace system
\begin{align}\label{classical-system}
-\operatorname{div}\bigl(\mathcal A_p(\nabla u)\bigr)=f
\qquad \text{in }\Omega,
\end{align}
where the unknown is now a mapping \(u:\Omega\to\mathbb R^N\), with \(N\geq 1\). In this formulation, the full gradient \(\nabla u\) takes the place of its symmetric part \(\eps u\).

Over the past decades, the regularity theory for \eqref{classical-system} and its various generalizations has been extensively investigated, resulting in a rich and well-established literature.
The first result goes back to Uhlenbeck
\cite{Uhlenbeck1977}, who proved local H\"older continuity of
$\nabla u$ for the homogeneous system when $p\ge2$.
Acerbi and Fusco \cite{AcerbiFusco1989} treated the singular range
$1<p<2$. Chen and DiBenedetto \cite{ChenDiB} obtained gradient
estimates up to the boundary for nonlinear parabolic systems,
which also yield boundary $C^{1,\alpha}$ regularity for the
stationary system with homogeneous Dirichlet data. For global gradient bounds and pointwise Calder\'on--Zygmund estimates
for \eqref{classical-system}, we refer to \cite{Cma}
and \cite{BreitCianchiDieningKuusiSchwarzacher2018}, respectively.

Nevertheless, the question of whether solutions to \eqref{eq:system} enjoy \(C^{1,\alpha}\)-regularity remains open. In this direction, such a result has been established only in the two-dimensional case \(n=2\), see \cite{DieningKaplickySchwarzacher2014,KaplickyMalekSara1999}, where regularity results for the \(p\)-Stokes system are also obtained.

In this paper, we investigate the local second-order regularity of solutions to \eqref{eq:system}. In the context of the classical \(p\)-Laplace system \eqref{classical-system}, this question has been extensively studied. In particular, Balci, Diening, Cianchi and Maz'ya \cite{BalciDieningCianchiMazya22}, under the restriction $p>2(2-\sqrt{2})$, proved
that
\begin{align*}
\mathcal A_p(\nabla u)\in W^{1,2}_{\mathrm{loc}}(\Omega)
\quad\Longleftrightarrow\quad
f\in L^2_{\mathrm{loc}}(\Omega).
\end{align*}
Whether this equivalence remains valid throughout the entire range \(p>1\) in the vectorial setting is still an open question.
We highlight that in the scalar case the previous equivalence is valid for every $p>1$, see \cite{Cma2}.
Under suitable additional assumptions on the source term $f$, the
results in \cite{MMSV,SSV} yield $u\in W^{2,2}_{\mathrm{loc}}(\Omega)$
for weak solutions to \eqref{classical-system} whenever $1<p<3$.
More generally, for every $p>1$, local $W^{1,2}$ estimates hold for
the weighted gradients $|\nabla u|^\beta\nabla u$ over a range of
exponents $\beta$ depending on $p$.

We also refer to \cite{Cafu,Marc,Cma3,DP,KuuMin,16,M,DiKaSc2} for further developments concerning this and related regularity problems.

The analogous regularity questions for the stress tensor \(\mathcal A_p(\eps u)\) arising from the symmetric-gradient system \eqref{eq:system} are considerably more delicate.

As shown by Behn, Cianchi, Diening and Peng in \cite[Example 1.1]{BCDP26}, the stress tensor may fail to exhibit this Sobolev regularity for \(p \leq \frac32\), even in the homogeneous case \(f=0\). Consequently, the property
\[
\mathcal A_p(\eps u)\in W^{1,2}_{\mathrm{loc}}(\Omega)
\]
cannot be expected to hold throughout the entire range \(p>1\). On the other hand, the authors also established that, under the sole assumption \(f\in L^2_{\mathrm{loc}}(\Omega)\), the stress tensor belongs to \(W^{1,2}_{\mathrm{loc}}(\Omega)\) for an appropriate range of \(p\). Specifically, in high dimensions $n$, this condition restricts $p$ to a neighborhood of $2$. For homogeneous Dirichlet problems on bounded
$C^{2,1}$ domains, Behn and Diening
\cite{BehnDiening2024} established the global regularity
$|\eps u|^{(p-2)/2}\eps u\in W^{1,2}(\Omega)$
for every $p>1$.

Motivated by these results, we investigate whether imposing additional regularity assumptions on the source term \(f\) leads to improved regularity properties for weak solutions to \eqref{eq:system}, and for which range of \(p\), possibly independent of the dimension $n$, such improvements can be obtained.
\subsection*{Main results}In our first main theorem, we require  $f \in W_\alpha(B_{2R}),$ where the functional space $W_\alpha(B_{2R})$ is defined, for any parameter $1-p<\alpha<1$ and for every ball $B_{2R}\Subset\Omega$, as follows
\begin{equation}\label{assumption_on_f_space}
    W_\alpha(B_{2R}):=\left\{v \in L^q(B_{2R}) : \nabla v \in L^{p/(p-1+\alpha)}(B_{2R})\right\},
\end{equation}
and
\[
q =
\begin{cases}
2, & \text{if } p \geq \dfrac{2n}{n+2}, \\[6pt]
(p^*)', & \text{if } 1 < p < \dfrac{2n}{n+2},
\end{cases}
\]
where $(p^*)'$ is the conjugate exponent of $p^*:=np/(n-p)$.

\needspace{16\baselineskip}
Our first result is the following.

\begin{thm}\label{main_sec_4}
Let $\Omega\subset\R^n$ be open, with $n\ge2$ and 
$f\in W_\alpha(B_{2R})$ for every ball $B_{2R}\Subset\Omega$,
where $W_\alpha(B_{2R})$ is defined in
\eqref{assumption_on_f_space}. Assume that
\[
 0<\alpha\le\frac14,
 \qquad -\frac15\le p-2\le\frac14.
\]
If $u\in W^{1,p}_{\mathrm{loc}}(\Omega)$ is a weak
solution to \eqref{eq:system}, then
\[
|\eps u|^{(p-2-\alpha)/2}\eps u
\in W^{1,2}_{\mathrm{loc}}(\Omega).
\]
Moreover, for every $B_{2R}\Subset\Omega$,
\begin{equation}\label{eq:main-weighted-estimate}
\begin{split}
&\left\|
|\eps u|^{(p-2-\alpha)/2}\eps u
\right\|_{W^{1,2}(B_R)}^2
\\
&\qquad\le
C(n,p,\alpha,R)\left(
\|\nabla f\|_{L^{p/(p-1+\alpha)}(B_{2R})}
\|\eps u\|_{L^p(B_{2R})}^{1-\alpha}+
\|\eps u\|_{L^{p-\alpha}(B_{2R})}^{p-\alpha}\right).
\end{split}
\end{equation}
\end{thm}
Remarks~\ref{rem:explicit-range-p-greater-two}
and~\ref{rem:explicit-range-p-less-two} give a wider range of $\alpha$
and $p$.

\vspace{5mm}
For the stress tensor $|\eps u|^{p-2}\eps u$,
corresponding to $\alpha=2-p$, we only need $f\in L^2_{\mathrm{loc}}(\Omega)$. In the following theorem, we consider local approximable
solutions in the sense of \cite[Section~5]{BCDP26}.

\begin{thm}\label{thm:stress-L2}
Let $\Omega\subset\R^n$ be open, $n\ge2$, and assume that
\[
 -\frac{1}{1+\sqrt{12}}<p-2<\frac{1}{\sqrt{12}-1}.
\]
Let $f\in L^2_{\mathrm{loc}}(\Omega;\R^n)$ and let $u$ be a local approximable solution to
\eqref{eq:system}. Then $$ |\eps u|^{p-2}\eps u\in W^{1,2}_{\mathrm{loc}}(\Omega).$$
Moreover, for every $B_{2R}\Subset\Omega$,
\[
 \||\eps u|^{p-2}\eps u\|_{W^{1,2}(B_R)}
 \le C(n,p,R)\left(\|f\|_{L^2(B_{2R})}
 +\||\eps u|^{p-1}\|_{L^1(B_{2R})}\right).
\]
\end{thm}

This range of $p$ is independent of $n$.
For $n\ge12$, Theorem~\ref{thm:stress-L2} improves both bounds
of Behn, Cianchi, Diening and Peng \cite[Theorem~1.2, equation~(1.7)]{BCDP26}.

\begin{rem}
Consider the scalar equation $-\Delta_p u=f$ in $\Omega\subset\R^n$.
For every $p>1$ and $0<\alpha<1$, it is known that
\[
|\nabla u|^{(p-2-\alpha)/2}\nabla u
\in W^{1,2}_{\mathrm{loc}}(\Omega)
\]
if $f\in W^{1,1}_{\mathrm{loc}}(\Omega)\cap L^q_{\mathrm{loc}}(\Omega)$
for some $q>n$. We refer to \cite{DamascelliSciunzi2004} for earlier
local estimates and to \cite{MontoroMugliaSciunzi2025,SpadaroVuono2026}
for estimates up to the boundary.

Adapting the proof of Theorem~\ref{main_sec_4} to the scalar equation,
we obtain the same regularity for every $p>1$ and $0<\alpha<1$
under the assumption that $f\in W_\alpha(B_{2R})$ for every
$B_{2R}\Subset\Omega$. In particular, \eqref{eq:main-weighted-estimate}
holds with $\nabla u$ in place of $\eps u$. To the best of our knowledge, quantitative estimate of this kind are new. Unlike previous results in the literature, we do not use $L^\infty$-estimates of the gradient in the proof of Theorem~\ref{main_sec_4}, we only need local $L^p$ integrability of $\nabla u$. Similar considerations apply to vector-valued weak solutions of \eqref{classical-system}, under suitable restrictions on \(p\) and \(\alpha\).
\end{rem}

For the local $W^{2,q}$ estimates, we assume that $f\in V_\alpha(B_{2R})$, where
\begin{equation}\label{eq:data-space-V}
V_\alpha(B_{2R})
:=
\begin{cases}
L^{\max\{s_q,(p^*)'\}}(B_{2R}),
& 1<p<2,\quad q>1,
\\[2mm]
\left\{
v\in L^2(B_{2R}):
\nabla v\in L^{p/(p-1+\alpha)}(B_{2R})
\right\},
& p>2,\quad 1<q\le2,
\\[2mm]
\left\{
v\in L^\infty(B_{2R}):
\nabla v\in L^{p/(p-1+\alpha)}(B_{2R})
\right\},
& p>2,\quad q>2,
\end{cases}
\end{equation}
with $s_q:=\frac{pq}{p-q(2-p)}$ defined for $q(2-p)<p$. For $1<p<2$, we note that
$s_q\ge(p^*)'$ whenever $q\ge np/(n+p)$.
In particular, for $q\ge2$, the first condition reduces to
$f\in L^{s_q}(B_{2R})$.

\needspace{21\baselineskip}
For $q\ge2$, the admissible range of $p$ is independent of the dimension.

\begin{thm}\label{zappebuone}
Let $\Omega\subset\R^n$ be open, $n\ge2$, $2\le q<\infty$ and
$0<\alpha\le1/4$. Assume that
\begin{equation}\label{assunzionisupTeoprincipale}
 -\frac{1}{C}
 <(p-2)(q-1)<
 \min\left\{\frac{1}{C},\alpha\right\},
\end{equation}
where $C\ge 3/2$ is independent of $n$ and $q$.
If $q=2$ and $p>2$, it suffices to assume $p-2<\alpha$.
Let $u\in W^{1,p}_{\mathrm{loc}}(\Omega)$ be a weak solution to
\eqref{eq:system}, and assume that $f\in V_\alpha(B_{2R})$ for every
ball $B_{2R}\Subset\Omega$, with $V_\alpha(B_{2R})$ as in
\eqref{eq:data-space-V}. Then
\[
 u\in W^{2,q}_{\mathrm{loc}}(\Omega).
\]
Moreover, the following estimates hold.
If $1<p<2$, then
\[
 \|\nabla\eps u\|_{L^q(B_R)}
 \le C(n,p,q,R)\left(
 \|f\|_{L^{s_q}(B_{2R})}\|\eps u\|_{L^p(B_{2R})}^{2-p}
 +\|u\|_{W^{1,p}(B_{2R})}\right).
\]
If $p>2$, then
\[
\begin{aligned}
 \|\nabla\eps u\|_{L^q(B_R)}
 &\le C(n,p,q,\alpha,R)\Bigg(
 \|f\|_{L^q(B_{2R})}+\|u\|_{W^{1,2}(B_{2R})}\\
 &\quad+\|f\|_{L^\infty(B_{2R})}^{1-2/q}
 \left(
 \|\nabla f\|_{L^{p/(p-1+\alpha)}(B_{2R})}
 \|\eps u\|_{L^p(B_{2R})}^{1-\alpha}
 +\|\eps u\|_{L^{p-\alpha}(B_{2R})}^{p-\alpha}
 \right)^{1/q}\Bigg).
\end{aligned}
\]
\end{thm}
\begin{rem}
For $q=2$, Plancherel's identity gives $\bar C(n,2)=\sqrt{2}$,
see Remark~\ref{rem:cz-all-q}.
However, for $1<p<2$, the definition of $s_2$ also
requires $2(2-p)<p$.
Consequently, by Theorem~\ref{zappebuone},
we have
\begin{equation*}
u\in W^{2,2}_{\mathrm{loc}}(\Omega)\quad\iff\quad -\frac23<p-2<\alpha.
\end{equation*}
\end{rem}
Theorem~\ref{zappebuone} and Morrey's inequality give the following consequence.
\begin{cor}
Under the assumptions of Theorem~\ref{zappebuone}, if $q>n$, then
\[
 u\in C^{1,1-n/q}_{\mathrm{loc}}(\Omega).
\]
\end{cor}

\begin{rem}
For $p>2$, the order $1/(q-1)$ of the upper bound on $p-2$
in Theorem~\ref{zappebuone} is optimal as $q\to\infty$.
Indeed, consider
\[
u(x)=\frac{p-1}{p}|x_1|^{\frac{p}{p-1}}e_1,
\qquad x\in\R^n.
\]
Then $u\in W^{1,p}_{\mathrm{loc}}(\R^n)$ and
\[
\eps u
=
\operatorname{sgn}(x_1)|x_1|^{\frac1{p-1}}
e_1\otimes e_1,
\qquad
\mathcal A_p(\eps u)=x_1e_1\otimes e_1.
\]
Thus $u$ is a weak solution to \eqref{eq:system}
with the constant datum $f=-e_1$.
Moreover,
\[
|D^2u(x)|=|\nabla\eps u(x)|
=
\frac1{p-1}|x_1|^{-\frac{p-2}{p-1}},
\qquad\text{for }x_1\ne0.
\]
Integration in the $x_1$-direction therefore gives,
for every $q\ge2$,
\[
\begin{aligned}
u\in W^{2,q}_{\mathrm{loc}}(\R^n)
\Longleftrightarrow
0<p-2<\frac{1}{q-1}.
\end{aligned}
\]
In particular, the weak solution $u\notin W^{2,q}_{\rm loc}$ when
$p-2\ge 1/(q-1)$.
\end{rem}

\needspace{19\baselineskip}
For $1<q<2$, only the lower bound on $p$ depends on $n$.

\begin{thm}\label{thm:W2q-below-two}
Let $\Omega\subset\R^n$ be open, $n\ge2$, $1<q<2$ and
$0<\alpha\le1/4$. Assume that
\begin{equation}\label{eq:p-range-below-two}
 -\sqrt{\frac{2}{n+1}}\,\frac{(q-1)^2}{2q-1}
 <p-2<
 {\alpha}.
\end{equation}
Let $u\in W^{1,p}_{\mathrm{loc}}(\Omega)$ be a weak solution to
\eqref{eq:system}, and assume that $f\in V_\alpha(B_{2R})$ for every
ball $B_{2R}\Subset\Omega$, with $V_\alpha(B_{2R})$ as in
\eqref{eq:data-space-V}. Then
\[
 u\in W^{2,q}_{\mathrm{loc}}(\Omega).
\]
For $1<p<2$, the estimate in Theorem~\ref{zappebuone} holds unchanged.
For $p>2$, we retain the $L^q(B_R)$ norm on the left and use the
right-hand side of the estimate in Theorem~\ref{zappebuone} for $q=2$,
with a constant $C(n,p,q,\alpha,R)$.
\end{thm}

\begin{rem}
Moreover, for $q>2$, combining Propositions~\ref{prop:cz-symmetric-gradient}
and~\ref{prop:cz-symmetric-heat} allows us to replace
\eqref{assunzionisupTeoprincipale} in Theorem~\ref{zappebuone} by
\[
 -\frac{1}{\bar C(n,q)}
 <p-2<
 \min\left\{\frac{1}{\bar C(n,q)},\frac{\alpha}{q-1}\right\},
\]
where, as in \eqref{eq:cz-constant}, since $q>2$,
\[
 \bar C(n,q)=\min\left\{C(q-1),\sqrt{\frac{n+1}{2}}\,(q^2-1)\right\}.
\]
\end{rem}

\begin{rem}
For the scalar equation $-\Delta_p u=f$, it was proved in
\cite{BarattaSciunziVuono2026} (see also \cite{MercuriRieySciunzi2016})
that, for every $q\ge2$, weak solutions belong to
$W^{2,q}_{\mathrm{loc}}(\Omega)$ when $p$ is sufficiently close to $2$
and $f\in W^{1,1}_{\mathrm{loc}}(\Omega)\cap C^{0,\beta}_{\mathrm{loc}}(\Omega)$
for some $\beta\in(0,1)$. The condition in their proof is
$|p-2|C(n,q)<1$, where $C(n,q)$ is the constant in the classical
Calder\'on--Zygmund inequality. For $p>2$, they also require
$q<(p-1)/(p-2)$. See also \cite{IandoliVuono2025,IandoliSpadaroVuono2026}
for related higher-order estimates.

Adapting the proof of Theorems~\ref{zappebuone} and~\ref{thm:W2q-below-two} to the scalar $p$-Laplace equation yields $u\in W^{2,q}_{\mathrm{loc}}(\Omega)$ for each $1<q<\infty$ and $p$ sufficiently close to $2$, under the assumption that $f\in V_\alpha(B_{2R})$ for every ball $B_{2R}\Subset\Omega$. This gives an explicit admissible range of $p$, which may differ from the ranges in \eqref{assunzionisupTeoprincipale} and \eqref{eq:p-range-below-two}, and two quantitative local estimates for $D^2u$ (one for $1<p<2$ and the other for $p>2$) which are not present in the literature. We stress that the proof does not require an $L^\infty_{\mathrm{loc}}$ bound on $\nabla u$; only the local $L^p$ integrability of $\nabla u$ is needed. To the best of our knowledge, analogous local $W^{2,q}$-estimates
have not been established for vector-valued solutions of the
$p$-Laplace system.
\end{rem}

An essential tool in the proof of Theorem~\ref{zappebuone}
is the following Calder\'on--Zygmund estimate for the
symmetric Laplacian $\Delta^{sym}u=\operatorname{div}(\eps u)$,
which is also of independent interest.
\begin{thm}\label{thm:cz-symmetric-laplacian}
Let $n\ge2$ and $2\le q<\infty$.
For every $u\in W^{2,q}(\R^n;\R^n)$, we have
\[
 \|\nabla\eps u\|_{L^q(\R^n)}
 \le C(q-1)\|\Delta^{sym}u\|_{L^q(\R^n)},
\]
where $C\ge 3/2$ is a positive constant independent of $n$ and $q$.
\end{thm}

\begin{rem}\label{rem:cz-all-q}
For $1<q<2$ we obtain the following estimate for $u\in W^{2,q}(\R^n;\R^n)$, namely
\[
 \|\nabla\eps u\|_{L^q(\R^n)}
 \le\sqrt{\frac{n+1}{2}}\,\frac{2q-1}{(q-1)^2}
 \|\Delta^{sym}u\|_{L^q(\R^n)}.
\]
This is the result of 
Proposition~\ref{prop:cz-symmetric-heat}, whose proof relies on  Hyt\"onen's
estimate \cite{Finlandese}.
For $q=2$, Plancherel's identity gives
\[
 \|\nabla\eps u\|_{L^2(\R^n)}
 \le \sqrt{2}\,\|\Delta^{sym}u\|_{L^2(\R^n)}.
\]
For $q>2$, combining Propositions~\ref{prop:cz-symmetric-gradient}
and~\ref{prop:cz-symmetric-heat} gives the more precise estimate
\[
 \|\nabla\eps u\|_{L^q(\R^n)}
 \le\min\left\{C(q-1),\sqrt{\frac{n+1}{2}}\,(q^2-1)\right\}
 \|\Delta^{sym}u\|_{L^q(\R^n)}.
\]
\end{rem}

\subsection*{Ideas behind the proofs}
Let $B_{2R}=B_{2R}(x_0)\Subset\Omega$.
We first assume that $f\in C^\infty(\Omega)$ and follow
the approximation scheme in \cite{BCDP26}.
Choose a sequence $\{u_m\}\subset C^\infty(\Omega)$
converging to $u$ in $W^{1,p}_{\mathrm{loc}}(\Omega)$.
For $\e\in(0,1)$ and $m\in\N$, we consider the regularized
problem
\[
\begin{cases}
-\operatorname{div}\bigl(
a_{p,\e}(|\eps u_{\e,m}|)\eps u_{\e,m}
\bigr)=f
&\text{in }B_{2R},\\
u_{\e,m}=u_m
&\text{on }\partial B_{2R},
\end{cases}
\]
where $a_{p,\e}$ is defined in \eqref{aeps}.
The existence and uniqueness of a weak solution
$u_{\e,m}\in u_m+W^{1,2}_0(B_{2R})$ follow from
a variational argument.

The proofs of Theorems~\ref{main_sec_4}, \ref{thm:stress-L2},
\ref{zappebuone} and~\ref{thm:W2q-below-two} rely on local estimates for
$u_{\e,m}$ that are uniform with respect to $\e$,
for each fixed $m$. These estimates allow us to pass
to the limit as $\e\to0$ and obtain the corresponding
bounds for $w_m$, the weak solution of the original
system with boundary datum $u_m$.
We then establish bounds independent of $m$ and use
the convergence of $w_m$ to $u$ to pass to the limit
as $m\to\infty$. This yields the desired estimates
for smooth source terms.
Finally, we approximate $f$ in the spaces appearing
in the statements.

\smallskip
\noindent\textbf{Ideas of the proof of Theorem~\ref{main_sec_4}.}
In Section~\ref{sec:stimeseconde}, we first establish integral
estimates for arbitrary functions $u\in C^3(\Omega)$, without
assuming that they solve an equation. The starting point is
the expression
\[
\varphi:=
\frac12\sum_{i=1}^n\partial_{x_i}
\left(
\frac{
\tilde a\!\left(\sqrt{\varepsilon+|\mathcal Eu|^2+|\operatorname{div}u|^2}\right)
}{
\tilde a\!\left(\sqrt{\varepsilon+|\mathcal Eu|^2}\right)
}
\frac{(u_i+\nabla^T u^i)\,\psi^2}
{(\varepsilon+|\mathcal Eu|^2+|\operatorname{div}u|^2)^{\alpha/2}}\right)
\]
where $\psi\in C^{\infty}(B_{2R})$.
The argument differs substantially from the approach based
on the linearized equation used for the scalar $p$-Laplace
equation; see, for instance, \cite{DamascelliSciunzi2004}.
Here, we do not linearize the equation. Instead, we directly
expand the integral of
$\operatorname{div}(a_{p,\e}(|\eps u|)\eps u)\cdot\varphi$.

We expand this integral in two different ways and combine
the resulting identities. This produces a positive term
containing $|\nabla\eps u|^2$, together with terms involving
$\Delta u$ and $\nabla\operatorname{div}u$.
These additional terms are used to control the mixed
contributions through Young's inequality.
The cases $p>2$ and $p<2$ are treated separately in
Lemmas~\ref{lem:local-estimate-p-greater-two}
and~\ref{lem:local-estimate-p-less-two}.
For $\alpha>0$ sufficiently small and $p$ in a suitable
neighborhood of $2$, the remaining negative terms can be
absorbed into the positive contribution involving
$|\nabla\eps u|^2$. In particular, writing
$\tilde{a}=a_{p,\e}(|\eps u|)$, we obtain
\[
\begin{aligned}
&\left\|
\sqrt{\tilde{a}}\,
(\e+|\eps u|^2)^{-\alpha/4}\eps u
\right\|_{W^{1,2}(B_R)}^2
\\
&\qquad\le
C(n,p,\alpha,R)\left(
\int_{B_{2R}}
|\nabla\operatorname{div}(\tilde{a}\eps u)|\,
|\eps u|^{1-\alpha}\,dx
+
\int_{B_{2R}}
\tilde{a}(\e+|\eps u|^2)^{-\alpha/2}
|\eps u|^2\,dx\right),
\end{aligned}
\]
with constants independent of $\e$.

The purpose of Section~4 is to apply these estimates to
solutions and carry out the approximation procedure
described above.
We first extend the integral inequalities to
$W^{2,2}$ functions by smooth approximation.
This allows us to use the regularized equation and replace
the divergence term by the source term.
The first integral on the right-hand side is then
$\int_{B_{2R}}|\nabla f|\,|\eps u_{\e,m}|^{1-\alpha}\,dx$.
H\"older's inequality controls this quantity through
$\nabla f\in L^{p/(p-1+\alpha)}$ and $\eps u_{\e,m} \in L^p$.
The remaining integral is controlled by $\|\eps u_{\e,m}\|_{L^p}$.

We thus obtain bounds that are uniform in $\e$ and,
after the first limit, in $m$.
Compactness and weak lower semicontinuity allow us to
pass these bounds to
$|\eps u|^{(p-2-\alpha)/2}\eps u$.
Finally, approximation of the source term gives the
stated assumptions on $f$.

\smallskip
\noindent\textbf{Ideas of the proof of Theorem~\ref{thm:cz-symmetric-laplacian}.}
In Lemma~\ref{lem:symmetric-riesz-reconstruction}, we construct
a Fourier multiplier $\mathcal L$ such that
$\mathcal L(-\Delta^{sym}u)=\nabla\eps u$.
The main difficulty is to obtain an $L^q$ bound for
$\mathcal L$ which is independent of the dimension and
grows linearly in $q$.
To this end, in Lemma~\ref{cz:four}, we reduce the problem
to a bilinear estimate involving third and first derivatives
of two heat extensions.
The key point in Proposition~\ref{cz:heat} is the choice
of two reciprocal weights, which allows us to estimate
these derivatives separately.
Combining this result with the case $q=2$ and an interpolation
argument yields the desired bound for $q\ge2$, see
Proposition~\ref{prop:cz-symmetric-gradient}.
Finally, in Proposition~\ref{prop:cz-symmetric-heat},
we express $\mathcal L$ in terms of two operators involving
second-order Riesz transforms. Applying Hyt\"onen's estimate
\cite{Finlandese} to each of these operators yields
the explicit bound
$\|\mathcal L\|_{q\to q}\le
\sqrt{(n+1)/2}\,(\tilde q^2-1)$,
where $\tilde q=\max\{q,q/(q-1)\}$.
This approach also allows us to cover the range $1<q<2$.

\smallskip
\noindent\textbf{Ideas of the proof of Theorems~\ref{zappebuone} and~\ref{thm:W2q-below-two}.}
In Proposition~\ref{prop:localized-calderon}, the estimates in Theorem~\ref{thm:cz-symmetric-laplacian} and Remark~\ref{rem:cz-all-q} are used to derive a local bound for $\nabla\eps u$
in terms of $\operatorname{div}(\tilde{a}\eps u)/\tilde{a}$.
To this end, we note
\[
\Delta^{sym}u
=
\frac{\operatorname{div}(\tilde{a}\eps u)}{\tilde{a}}
-
\frac{\tilde{a}'\sqrt{\e+|\eps u|^2}}{\tilde{a}}
\frac{[\eps u(\nabla\eps u\eps u)]^T}
{\e+|\eps u|^2}.
\]
Indeed, by \eqref{eq:hat-bounds}, the second term is bounded by
$|p-2|\,|\nabla\eps u|$.
Hence, for compactly supported smooth functions,
the preceding Calder\'on--Zygmund estimate gives
\[
\bigl(1-\bar C(n,{q})|p-2|\bigr)
\|\nabla\eps u\|_{L^q(\R^n)}
\le \bar C(n,{q})
\left\|
\frac{\operatorname{div}(\tilde{a}\eps u)}
{\tilde{a}}
\right\|_{L^q(\R^n)},
\]
where $\bar C(n,q)$ is defined in \eqref{eq:cz-constant}.
The terms produced by the cutoff require more care.
They involve the $L^q$ norms of $u$ and $\nabla u$,
whereas the approximation procedure only provides uniform
bounds in $W^{1,\min\{p,2\}}$.
Interpolation on annuli and Giaquinta's iteration lemma
\cite[Chapter~V, Lemma~3.1]{Giaquinta1983}
control the cutoff terms through the available energy
bounds, yielding
\[
\begin{aligned}
\|\nabla\eps u\|_{L^q(B_R)}
&\le C(n,p,q)
\left\|
\frac{\operatorname{div}(\tilde{a}\eps u)}
{\tilde{a}}
\right\|_{L^q(B_{2R})}
+C(n,p,q,R)
\|u\|_{W^{1,\min\{p,2\}}(B_{2R})},
\end{aligned}
\]
with constants independent of $\e$.
For $q\le\min\{p,2\}$, the lower-order norm is replaced
by the $W^{1,q}$ norm.

Although this estimate holds for smooth functions,
its application to weak solutions of
the regularized problem presents another
difficulty when $q>2$.
Approximating a solution in $W^{2,2}_{\mathrm{loc}}$
does not ensure that the nonlinear divergences of
the approximations converge in $L^q$, even when the
limiting divergence equals the smooth function $-f$.
This is why a separate regularity argument is needed.
Following the contraction argument in
\cite[Lemma~9.16]{GilbargTrudinger2001},
the operator $\mathcal L$ allows the localized equation
to be written as a fixed-point equation.
Its $L^q$ bound makes the resulting map a contraction
under the same condition $\bar C(n,q)|p-2|<1$.
The argument in
Proposition~\ref{prop:regularized-local-W2q}
then yields $W^{2,q}_{\mathrm{loc}}$ regularity
for weak solutions of the regularized system,
for each fixed $\e>0$.

The local estimate can now be applied to $u_{\e,m}$,
whose equation identifies the normalized divergence
with $-f/\tilde{a}$.
The remaining issue is to control this term uniformly
in $\e$.
For $p<2$, this follows from H\"older's inequality and
the energy bounds.
For $p>2$, the estimate proved in Section~5 gives
the required bound under an additional restriction on $p$.
In particular, if $p>2$ and $1<q<2$, we estimate $f/\tilde a$
in $L^2$ and apply Proposition~\ref{prop:localized-calderon} at $q=2$.

These bounds are independent of $\e$ and allow us
to pass to the limit and conclude the proof.

\section{Notation and preliminary results}\label{sec:preliminaries}
\noindent In this section, we introduce the notation used throughout the paper
and collect some preliminary identities and estimates. We also
recall the regularized coefficients used in the approximation
arguments and their basic properties. For further details on
this regularization, we refer to \cite{BCDP26}.

For $\R^n$-valued functions, we omit the target $\R^n$ from
the notation for the various function spaces considered below,
unless needed to avoid ambiguity.

Generic fixed numerical constants will be denoted by $C$. Unless fixed, $C$ may change from line to line.

Given a vector-valued function $u:\Omega\to\R^m$, we use the notation
\[
u=(u^1,\ldots,u^m),\qquad
u_i=\partial_{x_i}u
=(\partial_{x_i}u^1,\ldots,\partial_{x_i}u^m),
\qquad i=1,\ldots,n.
\]
The upper indices denote components, while the lower indices denote partial
derivatives. Thus $u_i^j=\partial_{x_i}u^j$. The same convention applies
to $f$ and to the other vector-valued functions appearing in the following.
For each scalar component $u^j$, we denote its gradient by
\[
\nabla u^j
=(\partial_{x_1}u^j,\ldots,\partial_{x_n}u^j)^T\in \R^{n\times 1}.
\]
Accordingly, we denote:
\begin{equation*}\label{eq:gradient-convention}
\nabla u=(\nabla u^1\;\cdots\;\nabla u^m)\in \R^{n\times m},
\qquad (\nabla u)_{ij}=\partial_{x_i}u^j=u_i^j.
\end{equation*}
Moreover, we use the notation $\nabla^T u$ to denote $(\nabla u)^T$ and by $D^2{u}$ we denote the Hessian of $u$, given by
 $(D^2 {u})^{\alpha}_{i,j} = u_{ij}^\alpha$, with $\alpha=1,...,m$ and $i,j=1,...,n$.
 For a matrix-valued function $G:\Omega\to\R^{n\times m}$, its divergence is
\begin{equation*}
\operatorname{div}G
:=\left(\sum_{i=1}^n\partial_{x_i}G_{i1},\ldots,
\sum_{i=1}^n\partial_{x_i}G_{im}\right)\in \R^{1\times m}.
\end{equation*}
Moreover, the dot ''\(\cdot\)'' denotes the Euclidean inner product for vectors and the Frobenius inner product for matrices. The corresponding norm is written as $|\cdot|$.

For later use, we collect a few preliminary identities.
The symmetric gradient is given in components by
\[
\eps_{ij}u=\frac12(\partial_{x_i}u^j+\partial_{x_j}u^i)
=\frac12(u_i^j+u_j^i).
\]
Moreover, since 
\begin{equation}\label{siamoforti}
\partial_{ij}u^k=\partial_i(\eps_{jk}u)+\partial_j(\eps_{ik}u)-\partial_k(\eps_{ij}u),   
\end{equation}
we have $|D^2u|\leq 3|\nabla \eps u|$.
We define the symmetric Laplace operator by
\begin{equation}\label{eq:5}
\Delta^{sym}u=\operatorname{div}(\eps u)
=\frac12\Delta u+\frac12\nabla^T\operatorname{div}u.
\end{equation}
Moreover, we have
\begin{equation}\label{eq:contraction}
\bigl(\nabla\eps u\eps u\bigr)^k
=\sum_{i,j=1}^{n}\partial_{x_k}(\eps_{ij}u)\,\eps_{ij}u, \qquad
\nabla\eps u\eps u=\nabla\!\left(\frac12|\eps u|^2\right).
\end{equation}
Given $p>1$, let $a_p(t)=t^{p-2}$ for $t>0$. Hence
$\mathcal A_p(\xi)=a_p(|\xi|)\xi$, and \eqref{eq:system} can be written as
\begin{equation}\label{eq:eff-viscosity}
-\operatorname{div}\bigl(a_p(|\eps u|)\eps u\bigr)=f.
\end{equation}
In particular, exploiting the divergence, we have
\begin{align}\label{eq:div-unregularized}
\operatorname{div}(\mathcal A_p(\eps u))
=\frac12|\eps u|^{p-2}
\bigl(\Delta u+\nabla^T\operatorname{div}u\bigr)+(p-2)|\eps u|^{p-4}\bigl[\eps u (\nabla\eps u\eps u)\bigr]^T.
\end{align}
Following \cite{BCDP26}, we introduce the regularized coefficients
that will be used in the proofs of our main results. For $\e\in(0,1)$, we define
\begin{equation}\label{eq:hat-a}
\tilde{a}(t)=\frac{t^{p-2}+\e}{1+\e t^{p-2}}
\qquad\text{for }t>0.
\end{equation}
In addition, we set
\begin{equation}\label{aeps}
\begin{aligned}
&a_{p,\e}(t)=\tilde{a}\!\left(\sqrt{\e+t^2}\right)=\frac{(\e+t^2)^{(p-2)/2}+\e}
{1+\e(\e+t^2)^{(p-2)/2}},\qquad t\ge0,
\\&\mathcal A_{p,\e}(\xi):=a_{p,\e}(|\xi|)\xi, \qquad\qquad\qquad\qquad\qquad\qquad \xi\in \R^{n\times n}.
\end{aligned}
\end{equation}
For $a_{p,\e}$ defined in \eqref{aeps}, we define
\begin{equation}\label{eq:Bp-epsilon}
B_{p,\e}(t):=\int_0^t a_{p,\e}(s)s\,ds,
\qquad t\ge0.
\end{equation}
By \cite[(2.33)]{BCDP26}, we have
\begin{equation}\label{eq:a-B-comparison}
\min\{p,2\}\,B_{p,\e}(t)
\le a_{p,\e}(t)t^2
\le \max\{p,2\}\,B_{p,\e}(t),
\qquad t\ge0.
\end{equation}
Moreover, again by \cite[(2.35)]{BCDP26}, there exist positive
constants $c_1(p)$ and $c_2(p)$, independent of $\e$, such that
\begin{equation}\label{eq:B-power-bounds}
c_1(p)\min\bigl\{t^{\min\{p,2\}},t^{\max\{p,2\}}\bigr\}
\le B_{p,\e}(t)
\le
c_2(p)\max\bigl\{t^{\min\{p,2\}},t^{\max\{p,2\}}\bigr\},
\qquad t\ge0.
\end{equation}
Notice that $a_{p,\e}$ has the same monotonicity as $t^{p-2}$ and satisfies
\begin{equation}\label{abound}
\begin{split}
a_{p,\e}\in C^\infty([0,\infty)),\qquad
\e\le a_{p,\e}(t)\le\e^{-1}\quad\text{for }t\ge0.
\end{split}
\end{equation}
In addition,
\begin{equation}\label{eq:hat-derivative}
\frac{t\tilde{a}'(t)}{\tilde{a}(t)}
=(p-2)\frac{(1-\e^2)t^{p-2}}
{(t^{p-2}+\e)(1+\e t^{p-2})},\qquad t>0.
\end{equation}
Consequently,
\begin{equation}\label{eq:hat-bounds}
\min\{p-2,0\}\le\frac{t\tilde{a}'(t)}{\tilde{a}(t)}
\le\max\{p-2,0\},\qquad t>0.
\end{equation}
Throughout the integral calculations below, we use the conventions
\begin{equation}\label{eq:hat-convention}
\begin{aligned}
&\tilde{a}=\tilde{a}\!\left(\sqrt{\e+|\eps u|^2}\right)
=a_{p,\e}(|\eps u|),\quad
\tilde{a}'=\tilde{a}'\!\left(\sqrt{\e+|\eps u|^2}\right),\\
&\tilde{a}_1=\tilde{a}\!\left(\sqrt{\e+|\eps u|^2+|\operatorname{div}u|^2}\right)
=a_{p,\e}\left(\sqrt{|\eps u|^2+|\operatorname{div}u|^2}\right)\\
&\tilde{a}_1'=\tilde{a}'\!\left(\sqrt{\e+|\eps u|^2+|\operatorname{div}u|^2}\right).
\end{aligned}
\end{equation}
We record two differential identities that will be used
to derive the local integral identity in
Section~\ref{sec:stimeseconde}.
\begin{lem}[\cite{BCDP26}]\label{lem:DeltaSymDelta}
Let $u\in C^3(\Omega)$. Then,
\begin{align}
\Delta^{sym}u\cdot\Delta u
&=|\nabla\eps u|^2
+\operatorname{div}\!\left(\eps u(\Delta u)^T
-\nabla \eps u \eps u\right),\label{DeltaSymDelta}\\
\nabla^T\operatorname{div}u\cdot\Delta u
&=|\nabla\operatorname{div}u|^2+\operatorname{div}\!\left(\operatorname{div}u\,(\Delta u)^T
-\operatorname{div}u\,\nabla\operatorname{div}u\right).
\label{eq:mixed-divergence}
\end{align}
\end{lem}

We next introduce some notation and recall two operator
estimates that will be used in Section~\ref{sec:cz-estimates}. For Banach spaces $X$ and $Y$ and a bounded linear operator
$T:X\to Y$, we write
\[
\|T\|_{X\to Y}
:=
\sup_{0\ne v\in X}\frac{\|Tv\|_Y}{\|v\|_X}.
\]
When the underlying spaces are clear, we abbreviate the
operator norm between $L^q$ spaces as $\|T\|_{q\to q}$,
also when their target dimensions differ.

Let $\ii$ denote the imaginary unit. For
$h\in\mathcal S(\R^n)$, we define
\[
\mathcal F(h)(\xi)=\widehat h(\xi)
:=
\int_{\R^n}e^{-\ii x\cdot\xi}h(x)\,dx.
\]
With this convention,
$\mathcal F(\partial_jh)(\xi)=\ii\xi_j\widehat h(\xi)$.
For vector-valued functions, the Fourier transform
is defined componentwise.

For $t>0$, the heat extension
$e^{\frac12t\Delta}h$ of a real-valued scalar function
$h\in\mathcal S(\R^n)$ is defined by
\[
\widehat{e^{\frac12t\Delta}h}(\xi)
:=
e^{-\frac12t|\xi|^2}\widehat h(\xi).
\]
The operator extends to $L^q(\R^n)$ for
$1\le q<\infty$.
For a vector-valued function
$f=(f^1,\ldots,f^N)$, it acts componentwise:
\[
e^{\frac12t\Delta}f
:=
\left(
e^{\frac12t\Delta}f^1,\ldots,
e^{\frac12t\Delta}f^N
\right).
\]

We shall use the following estimate due to Hyt\"onen
for operators represented through heat extensions; see
\cite[Section~2, formulas~(2.1)--(2.2)]{Finlandese}.

\begin{lem}[\cite{Finlandese}]\label{Finlandia}
Let $1<q<\infty$, and let
\(
T:L^q(\R^n;\R^N)\longrightarrow L^q(\R^n;\R^M)
\)
be a bounded linear operator.
Suppose that, for every
$f\in\mathcal S(\R^n;\R^N)$ and
$g\in\mathcal S(\R^n;\R^M)$,
\begin{equation}\label{LemmaFinlandese}
\begin{split}
\int_{\R^n}\langle Tf(x),g(x)\rangle\,dx
&=
\int_0^\infty\int_{\R^n}
\langle A(x,t)D_xu(x,t),D_xv(x,t)\rangle
\,dx\,dt,
\end{split}
\end{equation}
where
$u(x,t)=e^{\frac12t\Delta}f(x)$,
$v(x,t)=e^{\frac12t\Delta}g(x)$,
and $D_x$ denotes differentiation with respect to $x$.
Assume that
$A(x,t):\R^{nN}\to\R^{nM}$
is a measurable family of linear maps.
Then
\[
\|T\|_{q\to q}
\le
(\tilde q-1)
\sup_{(x,t)\in\R^n\times(0,\infty)}
\|A(x,t)\|_{\R^{nN}\to\R^{nM}},
\qquad
\tilde q=\max\left\{q,\frac{q}{q-1}\right\}.
\]
\end{lem}

\section{Integral inequalities for smooth functions}\label{sec:stimeseconde}
In this section, we establish weighted integral estimates for
smooth functions, with constants independent of the regularization
parameter $\e$. We first derive a local integral identity and then
estimate its terms distinguishing between the cases $p>2$ and $1<p<2$.
These estimates will be used in the approximation arguments developed in the following sections.

For the sake of clarity, we introduce the quantities below in order to state the following lemma.
For $u\in C^3(\Omega;\R^n)$ and $\psi\in C_c^\infty(\Omega)$,
we set
\begin{equation*}
\begin{split}
J_1
&:=
\int_\Omega
\frac{\tilde a_1\,\psi^2}
     {(\e+|\eps u|^2+|\operatorname{div}u|^2)^{\alpha/2}}
\Bigl(
2|\nabla\eps u|^2+|\Delta u|^2
+5|\nabla\operatorname{div}u|^2
\Bigr)\,dx ,
\\[2mm]
J_2
&:=
\int_\Omega
\nabla\!\left(
\frac{\tilde a_1}
     {(\e+|\eps u|^2+|\operatorname{div}u|^2)^{\alpha/2}}
\right)
\cdot
\Bigl[
\nabla\eps u\,\eps u
+\eps u\bigl((\Delta u)^T+2\nabla\operatorname{div}u\bigr)
\\
&\hspace{60mm}
+\frac32\operatorname{div}u\,
 \bigl(\nabla\operatorname{div}u-(\Delta u)^T\bigr)
\Bigr]\psi^2\,dx ,
\\[2mm]
J_3
&:=
\int_\Omega
\frac{\tilde a'\,\psi^2}
     {\tilde a\sqrt{\e+|\eps u|^2}}\,
\bigl[\eps u(\nabla\eps u\,\eps u)\bigr]
\cdot
\left[
\eps u\,\nabla\!\left(
\frac{\tilde a_1}
     {(\e+|\eps u|^2+|\operatorname{div}u|^2)^{\alpha/2}}
\right)
\right]\,dx
\\
&\qquad\qquad\qquad-
\int_\Omega
\frac{\tilde a_1(\tilde a')^2\,\psi^2}
     {\tilde a^{\,2}(\e+|\eps u|^2)
      (\e+|\eps u|^2+|\operatorname{div}u|^2)^{\alpha/2}}
\bigl|\eps u(\nabla\eps u\,\eps u)\bigr|^2\,dx .
\end{split}
\end{equation*}
We also set
\begin{equation*}
\begin{split}
\operatorname{R.H.S.}
:=
&-\sum_{i=1}^n\int_\Omega
\frac{\tilde a_1\,\psi^2}
     {\tilde a
      (\e+|\eps u|^2+|\operatorname{div}u|^2)^{\alpha/2}}
\partial_{x_i}\operatorname{div}(\tilde a\eps u)
\cdot\bigl(u_i+\nabla^T u^i\bigr)\,dx
\\
&-
4\int_\Omega
\frac{\tilde a_1\tilde a'}
     {\tilde a\sqrt{\e+|\eps u|^2}
      (\e+|\eps u|^2+|\operatorname{div}u|^2)^{\alpha/2}}
\bigl[\eps u(\nabla\eps u\,\eps u)\bigr]
\cdot(\eps u\,\nabla\psi)\,\psi\,dx
\\
&-
\int_\Omega
\frac{\tilde a_1}
     {(\e+|\eps u|^2+|\operatorname{div}u|^2)^{\alpha/2}}
\Bigl[
\nabla\eps u\,\eps u
+\eps u\bigl((\Delta u)^T+2\nabla\operatorname{div}u\bigr)
\\
&\hspace{42mm}
+\frac32\operatorname{div}u\,
 \bigl(\nabla\operatorname{div}u-(\Delta u)^T\bigr)
\Bigr]\cdot\nabla\psi\,\psi\,dx .
\end{split}
\end{equation*}

\begin{lem}\label{prop:local-identity}
Let $\Omega\subset\R^n$ be open, $n\ge2$, $p>1$,
$\e\in(0,1)$ and $\alpha\in\R$.
For every $u\in C^3(\Omega;\R^n)$ and
$\psi\in C_c^\infty(\Omega)$, we have
\begin{equation}\label{eq:local-identityTEO}
\begin{split}
\frac14J_1+\frac12J_2+2J_3
=\operatorname{R.H.S.}
\end{split}
\end{equation}
\end{lem}

\begin{proof}
First of all, we consider the following function $\varphi:=\sum_{i=1}^n\partial_{x_i}\tilde \varphi_i\in \R^{1\times n}$, where 
\begin{equation}\label{eq:test-function}
\tilde\varphi_i
:=\frac12
\frac{
\tilde a\!\left(\sqrt{\varepsilon+|\mathcal Eu|^2+|\operatorname{div}u|^2}\right)
}{
\tilde a\!\left(\sqrt{\varepsilon+|\mathcal Eu|^2}\right)
}
\frac{(u_i+\nabla^T u^i)\,\psi^2}
{(\varepsilon+|\mathcal Eu|^2+|\operatorname{div}u|^2)^{\alpha/2}} ,
\end{equation}
and $\psi\in C^{\infty}_c(\Omega)$ is a scalar function. Integrating by parts, we get 
\begin{equation}\label{to_expand}
    \int_{\Omega}\operatorname{div}(\tilde{a}\eps u)\cdot\varphi \ dx=-\sum_{i=1}^n\int_{\Omega}\partial_{x_i}\operatorname{div}(\tilde{a}\eps u)\cdot\tilde \varphi_i \ dx.
\end{equation}
Our aim is to expand the following expression $\int_{\Omega}\operatorname{div}(\tilde{a}\eps u)\cdot\varphi\,dx$. By the definition of $\varphi$ and using the notations $\tilde a$ and $\tilde a_1$, see \eqref{eq:hat-convention}, we derive the following
\begin{equation}\label{cactus}
\begin{split}
\varphi={}&\frac{\tilde a_1}
{\tilde a}
\,\Delta^{sym}u\,\frac{\psi^2}{(\varepsilon+|\mathcal Eu|^2+|\operatorname{div}u|^2)^{\alpha/2}}+
\left[
\mathcal Eu\,\nabla\!\left(
\frac{\tilde a_1}
{(\varepsilon+|\mathcal Eu|^2+|\operatorname{div}u|^2)^{\alpha/2}\,\tilde a}
\right)
\right]^T\psi^2\\
&\quad+2\frac{\tilde a_1}
{(\varepsilon+|\mathcal Eu|^2+|\operatorname{div}u|^2)^{\alpha/2}\,\tilde a}
(\mathcal Eu\,\nabla\psi)^T\psi=:\Phi_1+\Phi_2+\Phi_{3}^{\nabla \psi},
\end{split}
\end{equation}
where we used the following identity
\begin{equation*}
     \sum_{i=1}^{n}(u_i+\nabla^T u^i)\psi_{i} = 2\bigl(\eps u\nabla\psi\bigr)^T.
\end{equation*}
Moreover, expanding the term $\Phi_2$, we obtain
\begin{equation}\label{phigrande2}
\begin{split}
\Phi_2=&
\frac{\psi^2}{\tilde a}
\left[
\mathcal Eu\,\nabla\!\left(
\frac{\tilde a_1}
{(\varepsilon+|\mathcal Eu|^2+|\operatorname{div}u|^2)^{\alpha/2}}
\right)
\right]^T
\\
&\qquad-
\frac{(\varepsilon+|\mathcal Eu|^2)^{-\frac12}\,\tilde a_1\,\tilde a'\,\psi^2}
{\tilde a^{\,2}
 (\varepsilon+|\mathcal Eu|^2+|\operatorname{div}u|^2)^{\alpha/2}}
\bigl[\mathcal Eu(\nabla\mathcal Eu\,\mathcal Eu)\bigr]^T=:\Phi_{2,1}+\Phi_{2,2}.
\end{split}
\end{equation}
Recalling the definition of $\tilde{a}$ and applying the chain rule, we also have
\begin{equation}
\begin{split}
\operatorname{div}(\tilde{a}\eps u) &=\tilde{a}\Delta^{sym}u+\nabla^T\tilde{a}\,\eps u\\
&=\tilde{a}\Delta^{sym}u +\tilde{a}'\,(\e+|\eps u|^2)^{-1/2}\bigl[\eps u (\nabla\eps u\eps u)\bigr]^T.
\label{eq:div-expanded}
\end{split}
\end{equation}
By \eqref{cactus} and \eqref{eq:div-expanded}, the equality \eqref{to_expand} becomes 
\begin{equation}\label{eq:substituted-test}
\begin{split}
&\int_{\Omega}\left(\tilde{a}\Delta^{sym}u+\tilde{a}'\,(\e+|\eps u|^2)^{-1/2}\bigl[\eps u (\nabla\eps u\eps u)\bigr]^T\right)\cdot\left(\Phi_1+\Phi_2+\Phi_3^{\nabla \psi}\right) \ dx\\
&\qquad\qquad\qquad=-\sum_{i=1}^n\int_{\Omega}\partial_{x_i}\operatorname{div}(\tilde{a}\eps u)\cdot\tilde \varphi_i \ dx.
\end{split}
\end{equation}
By \eqref{eq:div-expanded}, we have
\begin{equation}
    \int_\Omega \operatorname{div}(\tilde a\eps u)\cdot\Phi_1\,dx=\int_\Omega \tilde a\,\Delta^{sym}u\cdot\Phi_1\,dx
+\int_\Omega (\eps u\,\nabla\tilde a)^T\cdot\Phi_1\,dx.
\end{equation}
Using the decomposition $\Phi_2=\Phi_{2,1}+\Phi_{2,2}$
and \eqref{eq:div-expanded}, we obtain
\begin{equation}
\int_\Omega \operatorname{div}(\tilde a\eps u)\cdot\Phi_2\,dx
=
\int_\Omega \tilde a\,\Delta^{sym}u\cdot\Phi_{2,1}\,dx
+\int_\Omega \tilde a\,\Delta^{sym}u\cdot\Phi_{2,2}\,dx
+\int_\Omega (\eps u\,\nabla\tilde a)^T\cdot\Phi_2\,dx.
\end{equation}
To proceed, we derive two identities from \eqref{eq:substituted-test}, by expanding its terms in two
different ways. For the first identity, we use Lemma~\ref{lem:DeltaSymDelta}, specifically
\eqref{DeltaSymDelta}, to obtain the term $|\nabla\eps u|^2$. For the second identity,
we proceed by expanding directly
\(
|\Delta^{sym}u|^2.
\)
Finally, we add the two resulting identities.

With this aim, since \(
(\mathcal Eu\,\nabla\tilde a)^T\cdot\Phi_1
+\tilde a\,\Delta^{\mathrm{sym}}u\cdot\Phi_{2,2}=0\), we now write out explicitly the terms in $\Phi_1+\Phi_2$ appearing in
\eqref{eq:substituted-test}, namely, adding the previous equalities,
\begin{equation}
\begin{split}
\int_\Omega\operatorname{div}(\tilde a\mathcal Eu)
 \cdot(\Phi_1+\Phi_2)\,dx
=&
\int_\Omega
\frac{\tilde a_1\psi^2}
{(\varepsilon+|\mathcal Eu|^2+|\operatorname{div}u|^2)^{\alpha/2}}
|\Delta^{\mathrm{sym}}u|^2\,dx\quad\\
&\quad+\int_\Omega \psi^2\,\Delta^{\mathrm{sym}}u\cdot
\left[\mathcal Eu\,\nabla\!\left(
\frac{\tilde a_1}
{(\varepsilon+|\mathcal Eu|^2+|\operatorname{div}u|^2)^{\alpha/2}}
\right)\right]^Tdx\\
&\quad+\int_\Omega(\mathcal Eu\,\nabla\tilde a)^T\cdot\Phi_2\,dx.
\label{eq:collected-test}
\end{split}
\end{equation}
Applying \eqref{DeltaSymDelta} to the first integral on the
right-hand side of \eqref{eq:collected-test} and using
\eqref{eq:5}, we obtain
\begin{equation}\label{eq:first-divergence}
\begin{split}
&\int_\Omega \operatorname{div}(\tilde a\eps u)
\cdot(\Phi_1+\Phi_2)\,dx=
\frac12\int_\Omega
\frac{\tilde a_1\,\psi^2}
{(\e+|\eps u|^2+|\operatorname{div}u|^2)^{\alpha/2}}
|\nabla\eps u|^2\,dx
\\
&\quad+
\frac12\int_\Omega
\frac{\tilde a_1\,\psi^2}
{(\e+|\eps u|^2+|\operatorname{div}u|^2)^{\alpha/2}}
\operatorname{div}\!\left(
\eps u(\Delta u)^T-\nabla\eps u\,\eps u
\right)\,dx
\\
&\quad+
\frac14\int_\Omega
\frac{\tilde a_1\,\psi^2}
{(\e+|\eps u|^2+|\operatorname{div}u|^2)^{\alpha/2}}
|\nabla\operatorname{div}u|^2\,dx+
\frac14\int_\Omega
\frac{\tilde a_1\,\psi^2(\Delta u)^T\cdot\nabla\operatorname{div}u}
{(\e+|\eps u|^2+|\operatorname{div}u|^2)^{\alpha/2}}
dx
\\
&\quad+
\int_\Omega
\Delta^{sym}u\cdot
\left[
\eps u\,\nabla\!\left(
\frac{\tilde a_1}
{(\e+|\eps u|^2+|\operatorname{div}u|^2)^{\alpha/2}}
\right)
\right]^T\psi^2\,dx
\\
&\quad+
\int_\Omega
\tilde a'\,(\e+|\eps u|^2)^{-\frac12}
\bigl[\eps u(\nabla\eps u\,\eps u)\bigr]^T
\cdot\Phi_2\,dx
=:\tilde\Phi_1+\cdots+\tilde\Phi_6 .
\end{split}
\end{equation}
We now integrate by parts in $\tilde\Phi_2$ and add
$\tilde\Phi_5$. By \eqref{eq:5}, we obtain
\begin{equation}\label{zucche}
\begin{split}
\tilde\Phi_{2,5}:=\tilde\Phi_2+\tilde\Phi_5
=&
\frac12\int_\Omega
\nabla\!\left(
\frac{\tilde a_1}
{(\e+|\eps u|^2+|\operatorname{div}u|^2)^{\alpha/2}}
\right)
\cdot\left(\nabla\eps u\,\eps u+\eps u\,\nabla\operatorname{div}u\right)
\,\psi^2\,dx
\\
&-
\int_\Omega
\frac{\tilde a_1}
{(\e+|\eps u|^2+|\operatorname{div}u|^2)^{\alpha/2}}
\bigl[\eps u(\Delta u)^T-\nabla\eps u\,\eps u\bigr]
\cdot\nabla\psi\,\psi\,dx .
\end{split}
\end{equation}
We are now ready to treat \eqref{eq:substituted-test} differently, without using Lemma \ref{lem:DeltaSymDelta}.
The substitution of \eqref{eq:collected-test} into \eqref{eq:substituted-test}, together with \eqref{eq:5} and the expansion of \( |\Delta^{sym}u|^2 \), yields
\begin{equation}\label{dioc}
\begin{split}
&-\sum_{i=1}^n\int_\Omega
\partial_{x_i}\operatorname{div}(\tilde a\eps u)
\cdot\tilde\varphi_i\,dx
\\
&\quad\qquad=
\frac14\int_\Omega
\frac{\tilde a_1\,\psi^2}
{(\e+|\eps u|^2+|\operatorname{div}u|^2)^{\alpha/2}}
\left(
|\Delta u|^2
+2(\Delta u)^T\cdot\nabla\operatorname{div}u
+|\nabla\operatorname{div}u|^2
\right)\,dx
\\
&\qquad\qquad+
\int_\Omega
\Delta^{sym}u\cdot
\left[
\eps u\,\nabla\!\left(
\frac{\tilde a_1}
{(\e+|\eps u|^2+|\operatorname{div}u|^2)^{\alpha/2}}
\right)
\right]^T\psi^2\,dx
\\
&\qquad\qquad+
\int_\Omega
\tilde a'\,(\e+|\eps u|^2)^{-\frac12}\,
\bigl[\eps u(\nabla\eps u\,\eps u)\bigr]^T
\cdot\Phi_2\,dx
\\
&\qquad\qquad+
\int_\Omega
\operatorname{div}(\tilde a\eps u)
\cdot\Phi_3^{\nabla\psi}\,dx
=:\bar{\boldsymbol{\Phi}}_1+\bar{\boldsymbol{\Phi}}_2
+\bar{\boldsymbol{\Phi}}_3
+\bar{\boldsymbol{\Phi}}_4^{\nabla\psi}.
\end{split}
\end{equation}
We now sum the two resulting identities in \eqref{dioc} and \eqref{eq:substituted-test} (derived in \eqref{eq:first-divergence} and \eqref{zucche}). This gives
\begin{equation}\label{oliverio}
    -2\sum_{i=1}^n\int_\Omega
\partial_{x_i}\operatorname{div}(\tilde a\eps u)
\cdot\tilde\varphi_i\,dx=\bar{\boldsymbol{\Phi}}_1+\bar{\boldsymbol{\Phi}}_2
+\bar{\boldsymbol{\Phi}}_3
+2\bar{\boldsymbol{\Phi}}_4^{\nabla\psi}+\tilde\Phi_1+\tilde\Phi_{2,5}+\tilde\Phi_3 +\tilde\Phi_4+\tilde\Phi_6.
\end{equation}
Collecting the terms in $\tilde\Phi_3$, $\tilde\Phi_4$
and $\bar{\boldsymbol{\Phi}}_1$, we obtain
\begin{equation}
\begin{split}
\tilde\Phi_3+\tilde\Phi_4+\bar{\boldsymbol{\Phi}}_1
&=
\frac14\int_\Omega
\frac{\tilde a_1\,\psi^2}
{(\e+|\eps u|^2+|\operatorname{div}u|^2)^{\alpha/2}}
|\Delta u|^2\,dx
\\
&\quad+
\frac12\int_\Omega
\frac{\tilde a_1\,\psi^2}
{(\e+|\eps u|^2+|\operatorname{div}u|^2)^{\alpha/2}}
|\nabla\operatorname{div}u|^2\,dx
\\
&\quad+
\frac34\int_\Omega
\frac{\tilde a_1\,\psi^2}
{(\e+|\eps u|^2+|\operatorname{div}u|^2)^{\alpha/2}}
(\Delta u)^T\cdot\nabla\operatorname{div}u\,dx .
\end{split}
\end{equation}
We apply
\eqref{eq:mixed-divergence} to the third term on the right hand side of the previous equality, namely
\begin{equation}
\begin{split}
&\frac34\int_\Omega
\frac{\tilde a_1\,\psi^2}
     {(\e+|\eps u|^2+|\operatorname{div}u|^2)^{\alpha/2}}
\Delta u\cdot\nabla^T\operatorname{div}u\,dx
\\
&\quad=
\frac34\int_\Omega
\frac{\tilde a_1\,\psi^2}
     {(\e+|\eps u|^2+|\operatorname{div}u|^2)^{\alpha/2}}
|\nabla\operatorname{div}u|^2\,dx
\\
&\qquad+
\frac34\int_\Omega
\frac{\tilde a_1\,\psi^2}
     {(\e+|\eps u|^2+|\operatorname{div}u|^2)^{\alpha/2}}
\operatorname{div}\!\left(
\operatorname{div}u\,
\bigl[(\Delta u)^T-\nabla\operatorname{div}u\bigr]
\right)\,dx .
\end{split}
\end{equation}
Integrating by parts the last term in the above equality, it follows that
\begin{equation}\label{zuccotto}
\begin{split}
&\tilde\Phi_3+\tilde\Phi_4+\bar{\boldsymbol{\Phi}}_1
\\
&\quad=
\frac14\int_\Omega
\frac{\tilde a_1\,\psi^2}
     {(\e+|\eps u|^2+|\operatorname{div}u|^2)^{\alpha/2}}
\Bigl(
|\Delta u|^2+5|\nabla\operatorname{div}u|^2
\Bigr)\,dx
\\
&\qquad+
\frac34\int_\Omega
\nabla\!\left(
\frac{\tilde a_1}
     {(\e+|\eps u|^2+|\operatorname{div}u|^2)^{\alpha/2}}
\right)
\cdot\bigl[\nabla\operatorname{div}u-(\Delta u)^T\bigr]
\operatorname{div}u\,\psi^2\,dx
\\
&\qquad+
\frac32\int_\Omega
\frac{\tilde a_1}
     {(\e+|\eps u|^2+|\operatorname{div}u|^2)^{\alpha/2}}
\bigl[\nabla\operatorname{div}u-(\Delta u)^T\bigr]
\cdot\nabla\psi\,\operatorname{div}u\,\psi\,dx .
\end{split}
\end{equation}
Finally, using \eqref{zuccotto}, the thesis follows by \eqref{oliverio}. For clarity, we indicate how the terms in \eqref{oliverio}
give \eqref{eq:local-identityTEO}.
The sum of $\tilde\Phi_1$ and the first integral on the
right-hand side of \eqref{zuccotto} is $\frac14J_1$.
By \eqref{eq:5}, the first integral in \eqref{zucche},
the second integral in \eqref{zuccotto} and
$\bar{\boldsymbol{\Phi}}_2$ together give $\frac12J_2$.
Moreover, \eqref{phigrande2} yields
\begin{equation*}
\begin{split}
\tilde\Phi_6+\bar{\boldsymbol{\Phi}}_3
&=2\int_\Omega
\frac{\tilde a'}{\sqrt{\e+|\eps u|^2}}\,
\bigl[\eps u(\nabla\eps u\,\eps u)\bigr]^T
\cdot\Phi_2\,dx
=2J_3 .
\end{split}
\end{equation*}
The integrals involving $\nabla\psi$ are obtained by
$2\bar{\boldsymbol{\Phi}}_4^{\nabla\psi}$ and the last
integrals in \eqref{zucche} and \eqref{zuccotto}.
\end{proof}

We now use Lemma~\ref{prop:local-identity} to obtain a weighted integral
estimate for $\nabla\eps u$. We distinguish between the cases $p>2$ and $1<p<2$, starting with the former.

\begin{lem}\label{lem:local-estimate-p-greater-two}
Let $\Omega\subset\R^n$ be open, with $n\ge2$.
There exists $\bar\alpha>0$ such that, for every
$\alpha\in(0,\bar\alpha)$, there exists $\rho_+(\alpha)>0$ such that,
if $0<p-2<\rho_+(\alpha)$, then,
for every $\e\in(0,1)$, $u\in C^3(\Omega;\R^n)$ and
$\psi\in C_c^\infty(\Omega)$, we have
\begin{equation}\label{eq:local-estimate-p-greater-two}
\begin{split}
&\int_\Omega
\frac{\tilde a}{(\e+|\eps u|^2)^{\alpha/2}}
|\nabla\eps u|^2\psi^2\,dx
\\
&\quad\le
C(n,p,\alpha)\Biggl|
\int_\Omega
\frac{\tilde a_1}
     {\tilde a\,(\e+|\eps u|^2+|\operatorname{div}u|^2)^{\alpha/2}}
\sum_{i=1}^n
\partial_{x_i}\operatorname{div}(\tilde a\eps u)
\cdot\bigl(u_i+\nabla^T u^i\bigr)\psi^2\,dx
\Biggr|
\\
&\qquad\qquad+
C(n,p,\alpha)
\int_\Omega
\frac{\tilde a}{(\e+|\eps u|^2)^{\alpha/2}}
|\eps u|^2|\nabla\psi|^2\,dx .
\end{split}
\end{equation}
Here $\tilde a$ and $\tilde a_1$ are defined as in
\eqref{eq:hat-convention} and 
$C(n,p,\alpha)$ is a positive constant.
\end{lem}

\begin{proof}
Recalling the definition of $J_1$ given at the beginning of
Section~\ref{sec:stimeseconde}, we decompose
$J_1=J_{1,1}+J_{1,2}$, where
\begin{equation}\label{eq:J1-decomposition}
\begin{split}
J_{1,1}
&:=2\int_\Omega
\frac{\tilde a_1\psi^2}
     {(\e+|\eps u|^2+|\operatorname{div}u|^2)^{\alpha/2}}
|\nabla\eps u|^2\,dx ,
\\
J_{1,2}
&:=\int_\Omega
\frac{\tilde a_1\psi^2}
     {(\e+|\eps u|^2+|\operatorname{div}u|^2)^{\alpha/2}}
\bigl(|\Delta u|^2+5|\nabla\operatorname{div}u|^2\bigr)\,dx .
\end{split}
\end{equation}
Similarly, we write $J_2=J_{2,1}+J_{2,2}$.
By \eqref{eq:hat-convention} and the chain rule, setting
\begin{equation}\label{eq:tv_V}
\begin{split}
t&=
\frac{\tilde a_1'
      \sqrt{\e+|\eps u|^2+|\operatorname{div}u|^2}}
     {\tilde a_1},
\qquad
v=(t-\alpha)
\frac{\nabla\eps u\,\eps u+
      \operatorname{div}u\,\nabla\operatorname{div}u}
     {\e+|\eps u|^2+|\operatorname{div}u|^2},
\end{split}
\end{equation}
we have $0\le t\le p-2$ by \eqref{eq:hat-bounds}, and
\begin{equation*}
\begin{split}
\nabla\!\left(
\frac{\tilde a_1}
     {(\e+|\eps u|^2+|\operatorname{div}u|^2)^{\alpha/2}}
\right)
=
\frac{\tilde a_1}
     {(\e+|\eps u|^2+|\operatorname{div}u|^2)^{\alpha/2}}\,v .
\end{split}
\end{equation*}
We define
\begin{equation}\label{eq:J2-decomposition}
\begin{split}
J_{2,1}
&:=\int_\Omega
\frac{\tilde a_1(t-\alpha)\psi^2}
     {(\e+|\eps u|^2+|\operatorname{div}u|^2)^{(\alpha+2)/2}}
\bigl|\nabla\eps u\,\eps u+
      \operatorname{div}u\,\nabla\operatorname{div}u\bigr|^2\,dx ,
\\
J_{2,2}&:=J_2-J_{2,1}.
\end{split}
\end{equation}
From Lemma~\ref{prop:local-identity}, the identity
\eqref{eq:local-identityTEO} becomes
\begin{equation}\label{eq:identity-J-decomposed}
\begin{split}
\frac14J_{1,1}+\frac14J_{1,2}
+\frac12J_{2,1}+\frac12J_{2,2}+2J_3
=\operatorname{R.H.S.}
\end{split}
\end{equation}
We first estimate $\frac14J_{1,2}+\frac12J_{2,2}$.
Collecting the terms involving $\Delta u$ and
$\nabla\operatorname{div}u$, we obtain
\begin{equation}\label{eq:J12-J22-grouped}
\begin{split}
\frac14J_{1,2}+\frac12J_{2,2}
&=\int_\Omega
\frac{\tilde a_1\psi^2}
     {(\e+|\eps u|^2+|\operatorname{div}u|^2)^{\alpha/2}}
\Biggl\{
\frac54|\nabla\operatorname{div}u|^2+\frac14|\Delta u|^2
\\
&\qquad\qquad+
\nabla\operatorname{div}u\cdot
\left(\eps u\,v+\frac14\operatorname{div}u\,v\right)
\\
&\qquad\qquad+
(\Delta u)^T\cdot
\left(\frac12\eps u\,v-\frac34\operatorname{div}u\,v\right)
\Biggr\}\,dx .
\end{split}
\end{equation}
We now apply Young's inequality separately to the two mixed terms. In particular,
we use $\frac34|\nabla\operatorname{div}u|^2$ for the first
and $\frac14|\Delta u|^2$ for the second. Hence
\begin{equation}\label{eq:J12-J22-young}
\begin{split}
\frac14J_{1,2}+\frac12J_{2,2}
&\ge
\frac12\int_\Omega
\frac{\tilde a_1\psi^2}
     {(\e+|\eps u|^2+|\operatorname{div}u|^2)^{\alpha/2}}
|\nabla\operatorname{div}u|^2\,dx
\\
&\quad-
\int_\Omega
\frac{\tilde a_1\psi^2}
     {(\e+|\eps u|^2+|\operatorname{div}u|^2)^{\alpha/2}}
\Biggl\{
\frac13\left|\eps u\,v+\frac14\operatorname{div}u\,v\right|^2
\\
&\hspace{47mm}
+\left|\frac12\eps u\,v-\frac34\operatorname{div}u\,v\right|^2
\Biggr\}\,dx .
\end{split}
\end{equation}
Expanding the squares in \eqref{eq:J12-J22-young} and using
Cauchy--Schwarz, we get
\begin{equation}\label{eq:combined-squares-p-greater-two}
\begin{split}
&\frac13\left|\eps u\,v+\frac14\operatorname{div}u\,v\right|^2
+\left|\frac12\eps u\,v-\frac34\operatorname{div}u\,v\right|^2
\\
&\qquad=
\frac7{12}\Bigl(
|\eps u\,v|^2
-\operatorname{div}u\,(\eps u\,v)\cdot v
+|\operatorname{div}u|^2|v|^2
\Bigr)
\le
\frac78\bigl(|\eps u|^2+|\operatorname{div}u|^2\bigr)|v|^2 .
\end{split}
\end{equation}
Recalling the expression for $v$, we therefore deduce that
\begin{equation*}
\begin{split}
\frac14J_{1,2}+\frac12J_{2,2}
\ge
\frac12\int_\Omega
\frac{\tilde a_1\psi^2}
     {(\e+|\eps u|^2+|\operatorname{div}u|^2)^{\alpha/2}}
|\nabla\operatorname{div}u|^2\,dx+J_r ,
\end{split}
\end{equation*}
where
\begin{equation}\label{eq:Jr-definition}
\begin{split}
J_r:=
-\frac78\int_\Omega
\frac{\tilde a_1(t-\alpha)^2\psi^2}
     {(\e+|\eps u|^2+|\operatorname{div}u|^2)^{(\alpha+2)/2}}
\bigl|\nabla\eps u\,\eps u+
      \operatorname{div}u\,\nabla\operatorname{div}u\bigr|^2\,dx .
\end{split}
\end{equation}
Consequently, \eqref{eq:identity-J-decomposed} gives
\begin{equation}\label{eq:identity-after-Jr}
\begin{split}
&\frac14J_{1,1}
+\frac12\int_\Omega
\frac{\tilde a_1\psi^2}
     {(\e+|\eps u|^2+|\operatorname{div}u|^2)^{\alpha/2}}
|\nabla\operatorname{div}u|^2\,dx
+
\frac12J_{2,1}+2J_3+J_r
\le \operatorname{R.H.S.}
\end{split}
\end{equation}
We next combine $\frac12J_{2,1}$, $2J_3$ and $J_r$.
By \eqref{eq:J2-decomposition} and \eqref{eq:Jr-definition},
\begin{equation*}
\begin{split}
\frac12J_{2,1}+J_r
&=\int_\Omega
\frac{\tilde a_1\theta(\alpha,p,t)\psi^2}
     {(\e+|\eps u|^2+|\operatorname{div}u|^2)^{(\alpha+2)/2}}
\bigl|\nabla\eps u\,\eps u+
      \operatorname{div}u\,\nabla\operatorname{div}u\bigr|^2\,dx ,
\end{split}
\end{equation*}
where
\begin{equation*}
\begin{split}
\theta(\alpha,p,t)
:=\frac{t-\alpha}{2}-\frac78(t-\alpha)^2,
\qquad t\in[0,p-2].
\end{split}
\end{equation*}
Moreover, the definition of $J_3$ gives
\begin{equation*}
\begin{split}
J_3
&=\int_\Omega
\frac{\tilde a_1\psi^2}
     {(\e+|\eps u|^2+|\operatorname{div}u|^2)^{\alpha/2}}
\frac{\eps u\,\nabla\tilde a}{\tilde a}
\cdot\left(\eps u\,v-
           \frac{\eps u\,\nabla\tilde a}{\tilde a}\right)\,dx .
\end{split}
\end{equation*}
For each $k=1,\ldots,n$, applying Cauchy--Schwarz to the vectors
$\bigl((\partial_{x_k}\eps_{ij}u)_{i,j=1}^n,
\partial_{x_k}\operatorname{div}u\bigr)$ and
$\bigl((\eps_{ij}u)_{i,j=1}^n,\operatorname{div}u\bigr)$, we obtain
\begin{equation*}
\begin{split}
&\left|
\sum_{i,j=1}^n \partial_{x_k}(\eps_{ij}u)\,\eps_{ij}u
+(\partial_{x_k}\operatorname{div}u)\operatorname{div}u
\right|^2\le
\bigl(|\partial_{x_k}\eps u|^2
     +|\partial_{x_k}\operatorname{div}u|^2\bigr)
\bigl(|\eps u|^2+|\operatorname{div}u|^2\bigr).
\end{split}
\end{equation*}
Summing over $k$ and dividing by
$\e+|\eps u|^2+|\operatorname{div}u|^2$, we deduce that 
\begin{equation}\label{sorcio}
\begin{split}
\frac{\bigl|\nabla\eps u\,\eps u+
      \operatorname{div}u\,\nabla\operatorname{div}u\bigr|^2}
     {\e+|\eps u|^2+|\operatorname{div}u|^2}
\le |\nabla\eps u|^2+|\nabla\operatorname{div}u|^2 .
\end{split}
\end{equation}
Using this inequality and \eqref{eq:hat-bounds}, we have
\begin{equation*}
\begin{split}
|\eps u\,v|
 \le |t-\alpha|
\bigl(|\nabla\eps u|^2+|\nabla\operatorname{div}u|^2\bigr)^{1/2},\quad
\frac{|\eps u\,\nabla\tilde a|}{\tilde a}
&\le (p-2)|\nabla\eps u|.
\end{split}
\end{equation*}
Substituting these two bounds into the expression for $J_3$, we obtain
\begin{equation*}
\begin{split}
J_3
&\ge
-\int_\Omega
\frac{\tilde a_1\psi^2}
     {(\e+|\eps u|^2+|\operatorname{div}u|^2)^{\alpha/2}}
\Bigl[
(p-2)|t-\alpha|\,|\nabla\eps u|\,
\bigl(|\nabla\eps u|^2+|\nabla\operatorname{div}u|^2\bigr)^{1/2}
\\
&\hspace{58mm}
+(p-2)^2|\nabla\eps u|^2
\Bigr]\,dx
\\
&\ge
-\int_\Omega
\frac{\tilde a_1\psi^2}
     {(\e+|\eps u|^2+|\operatorname{div}u|^2)^{\alpha/2}}
\Bigl[(p-2)|t-\alpha|+(p-2)^2\Bigr]
\bigl(|\nabla\eps u|^2+|\nabla\operatorname{div}u|^2\bigr)\,dx ,
\end{split}
\end{equation*}
where in the last inequality we have used \(
|\nabla\mathcal Eu|\,
\sqrt{|\nabla\mathcal Eu|^2+|\nabla\operatorname{div}u|^2}
\le
|\nabla\mathcal Eu|^2+|\nabla\operatorname{div}u|^2\) and \(
|\nabla\mathcal Eu|^2
\le
|\nabla\mathcal Eu|^2+|\nabla\operatorname{div}u|^2.
\)
By \eqref{sorcio} applied to the term $\frac12J_{2,1}+J_r$ in the case $\theta (\alpha,p,t)$ is negative, we thus obtain
\begin{equation}\label{eq:J21-J3-Jr}
\begin{split}
\frac12J_{2,1}+2J_3+J_r
&\ge
\int_\Omega
\frac{\tilde a_1\psi^2}
     {(\e+|\eps u|^2+|\operatorname{div}u|^2)^{\alpha/2}}
\bigl(|\nabla\eps u|^2+|\nabla\operatorname{div}u|^2\bigr)
\\
&\qquad\qquad\times
\Bigl[
\min\{0,\theta(\alpha,p,t)\}
-2(p-2)|t-\alpha|-2(p-2)^2
\Bigr]\,dx .
\end{split}
\end{equation}
We now estimate the right-hand side. To estimate the terms
involving $\nabla\psi$, by \eqref{siamoforti}, we use
\begin{equation*}
\begin{split}
|\operatorname{div}u|&\le\sqrt n\,|\eps u|,
\qquad
|\nabla\operatorname{div}u|\le\sqrt n\,|\nabla\eps u|,
\qquad
|\Delta u|\le3\sqrt n\,|\nabla\eps u|.
\end{split}
\end{equation*}
Thus, the terms involving $\nabla\psi$ are bounded above by
\begin{equation*}
\begin{split}
C(p)(n+1)\int_\Omega
\frac{\tilde a_1}
     {(\e+|\eps u|^2+|\operatorname{div}u|^2)^{\alpha/2}}
|\eps u|\,|\nabla\eps u|\,|\nabla\psi|\,|\psi|\,dx .
\end{split}
\end{equation*}
Applying weighted Young's inequality and recalling
\eqref{eq:J1-decomposition}, we obtain, for every $\delta>0$,
\begin{equation}\label{eq:RHS-J11-estimate}
\begin{split}
\operatorname{R.H.S.}
\le \delta J_{1,1}
&+C(p,\delta)(n+1)^2\int_\Omega
\frac{\tilde a_1}
     {(\e+|\eps u|^2+|\operatorname{div}u|^2)^{\alpha/2}}
|\eps u|^2|\nabla\psi|^2\,dx
\\
&+
\left|\int_\Omega
\frac{\tilde a_1\psi^2}
     {\tilde a\,(\e+|\eps u|^2+|\operatorname{div}u|^2)^{\alpha/2}}
\sum_{i=1}^n
\partial_{x_i}\operatorname{div}(\tilde a\eps u)
\cdot\bigl(u_i+\nabla^T u^i\bigr)\,dx\right|.
\end{split}
\end{equation}
To conclude, set
\begin{equation*}
\begin{split}
\bar c(p,\alpha)
:=\inf_{s\in[0,p-2]}
\Bigl[
\min\{0,\theta(\alpha,p,s)\}
-2(p-2)|s-\alpha|-2(p-2)^2
\Bigr].
\end{split}
\end{equation*}
Combining \eqref{eq:identity-after-Jr}, \eqref{eq:J21-J3-Jr}
and \eqref{eq:RHS-J11-estimate}, the coefficient of
$|\nabla\eps u|^2$ on the left-hand side is bounded from
below by
\begin{equation}\label{eq:before-final-absorption}
\begin{split}
\frac12-2\delta+\bar c(p,\alpha),
\end{split}
\end{equation}
and the coefficient of $|\nabla\operatorname{div}u|^2$
is bounded from below by $\frac12+\bar c(p,\alpha)$. We seek the values of $p$ and $\alpha$ for which
$\frac12+\bar c(p,\alpha)>0$.
Since both $\min\{0,\theta(\alpha,p,\cdot)\}$ and
$t\mapsto-2(p-2)|t-\alpha|$ are concave, the infimum
is attained at $t=0$ or $t=p-2$.

Hence, we conclude that
$\frac12+\bar c(p,\alpha)>0$ precisely when
$0<\alpha<\bar\alpha$ and $0<p-2<\rho_+(\alpha)$, where
\begin{equation*}
\begin{split}
\bar\alpha&=\frac{2}{1+\sqrt8}\quad \text{ and } \quad
\rho_+(\alpha)
=\frac14\min\left\{
\sqrt{4-4\alpha-3\alpha^2}-2\alpha,\,
\alpha+\sqrt{\alpha^2+2}
\right\}.
\end{split}
\end{equation*}
Throughout this range, the coefficient in
\eqref{eq:before-final-absorption} is bounded from below by
$c(p,\alpha)=\frac12+\bar c(p,\alpha)>0$, independently of $\e$. Choosing $\delta>0$ sufficiently small
in \eqref{eq:before-final-absorption}, we obtain 
\begin{equation}\label{lucertola}
\begin{split}
&\int_\Omega
\frac{\tilde a_1\,|\nabla\eps u|^2\,\psi^2}
     {(\e+|\eps u|^2+|\operatorname{div}u|^2)^{\alpha/2}}\,dx
\\
&\quad\quad\le C(p,\alpha)
\left|
\int_\Omega
\frac{\tilde a_1\,\psi^2}
     {\tilde a\,(\e+|\eps u|^2+|\operatorname{div}u|^2)^{\alpha/2}}
\sum_{i=1}^n
\partial_{x_i}\operatorname{div}(\tilde a\eps u)
\cdot\bigl(u_i+\nabla^T u^i\bigr)\,dx
\right|
\\
&\quad\qquad\qquad+
C(n,p,\alpha)\int_\Omega
\frac{\tilde a_1\,|\eps u|^2\,|\nabla\psi|^2}
     {(\e+|\eps u|^2+|\operatorname{div}u|^2)^{\alpha/2}}\,dx,
\end{split}
\end{equation}
where $C(p,\alpha)$ and $C(n,p,\alpha)$ are positive constants.

Finally, using $|\operatorname{div}u|^2\le n|\eps u|^2$ and
\eqref{eq:hat-bounds}, since the function $\tilde a(t)/t^{p-2}$ is decreasing, we get
\begin{equation*}
\begin{split}
1\le\frac{\tilde a_1}{\tilde a}
&\le
\left(
\frac{\e+|\eps u|^2+|\operatorname{div}u|^2}
     {\e+|\eps u|^2}
\right)^{(p-2)/2}
\le(n+1)^{(p-2)/2}.
\end{split}
\end{equation*}
Consequently,
\begin{equation*}
\begin{split}
(n+1)^{-\alpha/2}
\frac{\tilde a}{(\e+|\eps u|^2)^{\alpha/2}}
&\le
\frac{\tilde a_1}
     {(\e+|\eps u|^2+|\operatorname{div}u|^2)^{\alpha/2}}
\le
(n+1)^{(p-2)/2}
\frac{\tilde a}{(\e+|\eps u|^2)^{\alpha/2}} .
\end{split}
\end{equation*}
Applying these inequalities to \eqref{lucertola} we prove the thesis.
\end{proof}

\begin{rem}\label{rem:explicit-range-p-greater-two}
The proof of Lemma~\ref{lem:local-estimate-p-greater-two} shows
that the estimate holds for every $0<\alpha<\bar\alpha$ and
$0<p-2<\rho_+(\alpha)$, where
\begin{equation}\label{eq:explicit-alpha-threshold}
\bar\alpha=\frac{2}{1+\sqrt{8}}
\end{equation}
and
\begin{equation}\label{eq:explicit-p-threshold}
\rho_+(\alpha)
=\frac14\min\left\{
\sqrt{4-4\alpha-3\alpha^2}-2\alpha,\,
\alpha+\sqrt{\alpha^2+2}
\right\}.
\end{equation}
Both thresholds are independent of $n$. In particular,
\eqref{eq:explicit-p-threshold} gives the simpler range
\[
0<\alpha\le\frac14,
\qquad
0<p-2\le\frac14.
\]
\end{rem}
We now consider the case $1<p<2$. The estimate for
$\frac14J_{1,2}+\frac12J_{2,2}$ is the same as in the
preceding lemma. In estimating $J_3$, we shall also use
the fact that $\tilde a'\le0$.

\begin{lem}\label{lem:local-estimate-p-less-two}
Let $\Omega\subset\R^n$ be open, with $n\ge2$.
There exists $\bar\alpha>0$ such that, for every
$\alpha\in(0,\bar\alpha)$, there exists
$\rho_-(\alpha)\in(0,1)$ such that,
if $-\rho_-(\alpha)<p-2<0$, then, for every $\e\in(0,1)$,
$u\in C^3(\Omega;\R^n)$ and $\psi\in C_c^\infty(\Omega)$,
we have
\begin{equation}\label{eq:local-estimate-p-less-two}
\begin{split}
&\int_\Omega
\frac{\tilde a}{(\e+|\eps u|^2)^{\alpha/2}}
|\nabla\eps u|^2\psi^2\,dx
\\
&\qquad\quad\le
C(n,p,\alpha)\Biggl|
\int_\Omega
\frac{\tilde a_1}
     {\tilde a\,(\e+|\eps u|^2+|\operatorname{div}u|^2)^{\alpha/2}}
\sum_{i=1}^n
\partial_{x_i}\operatorname{div}(\tilde a\eps u)
\cdot\bigl(u_i+\nabla^T u^i\bigr)\psi^2\,dx
\Biggr|
\\
&\qquad\qquad\qquad+
C(n,p,\alpha)\int_\Omega
\frac{\tilde a}{(\e+|\eps u|^2)^{\alpha/2}}
|\eps u|^2|\nabla\psi|^2\,dx .
\end{split}
\end{equation}
Here $\tilde a$ and $\tilde a_1$ are defined as in
\eqref{eq:hat-convention} and $C(n,p,\alpha)$ is a positive constant.
\end{lem}

\begin{proof}
We follow the proof of Lemma~\ref{lem:local-estimate-p-greater-two}.
Recalling the identity \eqref{eq:identity-J-decomposed}, we have
\begin{equation*}
\begin{split}
\frac14J_{1,1}+\frac14J_{1,2}
+\frac12J_{2,1}+\frac12J_{2,2}+2J_3
=\operatorname{R.H.S.}
\end{split}
\end{equation*}
As in the preceding lemma, we set
\begin{equation}\label{def_t}
\begin{split}
t&=
\frac{\tilde a_1'
      \sqrt{\e+|\eps u|^2+|\operatorname{div}u|^2}}
     {\tilde a_1},
\\
v&=(t-\alpha)
\frac{\nabla\eps u\,\eps u+
      \operatorname{div}u\,\nabla\operatorname{div}u}
     {\e+|\eps u|^2+|\operatorname{div}u|^2}.
\end{split}
\end{equation}
Since $1<p<2$, by \eqref{eq:hat-bounds} we have
$p-2\le t\le0$. In particular, $t-\alpha<0$.

We first estimate $\frac14J_{1,2}+\frac12J_{2,2}$.
The application of Young's inequality in
\eqref{eq:J12-J22-young} and the expansion of the two squares
in \eqref{eq:combined-squares-p-greater-two} hold for every $v$.
Therefore, also in this case,
\begin{equation*}
\begin{split}
\frac14J_{1,2}+\frac12J_{2,2}
\ge
\frac12\int_\Omega
\frac{\tilde a_1\psi^2}
     {(\e+|\eps u|^2+|\operatorname{div}u|^2)^{\alpha/2}}
|\nabla\operatorname{div}u|^2\,dx+J_r ,
\end{split}
\end{equation*}
where, as in \eqref{eq:Jr-definition},
\begin{equation}\label{eq:Jr-definition-p-less-two}
\begin{split}
J_r=
-\frac78\int_\Omega
\frac{\tilde a_1(t-\alpha)^2\psi^2}
     {(\e+|\eps u|^2+|\operatorname{div}u|^2)^{(\alpha+2)/2}}
\bigl|\nabla\eps u\,\eps u+
      \operatorname{div}u\,\nabla\operatorname{div}u\bigr|^2\,dx .
\end{split}
\end{equation}
Consequently,
\begin{equation}\label{eq:identity-after-Jr-p-less-two}
\begin{split}
&\frac14J_{1,1}
+\frac12\int_\Omega
\frac{\tilde a_1\psi^2}
     {(\e+|\eps u|^2+|\operatorname{div}u|^2)^{\alpha/2}}
|\nabla\operatorname{div}u|^2\,dx
+\frac12J_{2,1}+2J_3+J_r
\le\operatorname{R.H.S.}
\end{split}
\end{equation}
We next estimate $J_3$. By its definition,
\begin{equation}\label{Jax}
\begin{split}
J_3
=\int_\Omega
\frac{\tilde a_1\psi^2}
     {(\e+|\eps u|^2+|\operatorname{div}u|^2)^{\alpha/2}}
\left[
\frac{\eps u\,\nabla\tilde a}{\tilde a}\cdot(\eps u\,v)
-\left|\frac{\eps u\,\nabla\tilde a}{\tilde a}\right|^2
\right]\,dx .
\end{split}
\end{equation}
Using \eqref{def_t}, we note that
\begin{equation}\label{Jax2}
\begin{split}
&\frac{\eps u\,\nabla\tilde a}{\tilde a}\cdot(\eps u\,v)=
\frac{\tilde a'(t-\alpha)}
     {\tilde a\sqrt{\e+|\eps u|^2}\,
      (\e+|\eps u|^2+|\operatorname{div}u|^2)}
\Bigl[
\bigl|\eps u(\nabla\eps u\,\eps u)\bigr|^2
\\
&\hspace{42mm}
+\operatorname{div}u\,
 \bigl[\eps u(\nabla\eps u\,\eps u)\bigr]
 \cdot\bigl[\eps u\,\nabla\operatorname{div}u\bigr]
\Bigr].
\end{split}
\end{equation}
By Young's inequality,
\begin{equation*}
\begin{split}
&\operatorname{div}u\,
 \bigl[\eps u(\nabla\eps u\,\eps u)\bigr]
 \cdot\bigl[\eps u\,\nabla\operatorname{div}u\bigr]\ge
-\bigl|\eps u(\nabla\eps u\,\eps u)\bigr|^2
-\frac14|\operatorname{div}u|^2
        |\eps u\,\nabla\operatorname{div}u|^2 .
\end{split}
\end{equation*}
Notice that $\tilde a' (t-\alpha)\ge0$. Moreover, \eqref{eq:hat-bounds} gives
\begin{equation*}
\begin{split}
0\le
\frac{\tilde a'(t-\alpha)}
     {\tilde a\sqrt{\e+|\eps u|^2}}
=
\frac{|\tilde a'|\sqrt{\e+|\eps u|^2}}{\tilde a}
\frac{\alpha-t}{\e+|\eps u|^2}
\le
\frac{(2-p)(\alpha-t)}{\e+|\eps u|^2}.
\end{split}
\end{equation*}
It follows that
\begin{equation*}
\begin{split}
\frac{\eps u\,\nabla\tilde a}{\tilde a}\cdot(\eps u\,v)
&\ge
-\frac{(2-p)(\alpha-t)}4
\frac{|\operatorname{div}u|^2}
     {\e+|\eps u|^2+|\operatorname{div}u|^2}
\frac{|\eps u\,\nabla\operatorname{div}u|^2}
     {\e+|\eps u|^2}
\\
&\ge
-\frac{(2-p)(\alpha-t)}4
|\nabla\operatorname{div}u|^2 .
\end{split}
\end{equation*}
For the second term in $J_3$, we use
\begin{equation*}
\begin{split}
\frac{|\eps u\,\nabla\tilde a|}{\tilde a}
&\le
\frac{|\tilde a'|\sqrt{\e+|\eps u|^2}}{\tilde a}
\frac{|\eps u|^2}{\e+|\eps u|^2}
|\nabla\eps u|
\le (2-p)|\nabla\eps u|.
\end{split}
\end{equation*}
Substituting these two bounds into the expression for $J_3$,
we obtain
\begin{equation}\label{eq:J3-bound-p-less-two}
\begin{split}
2J_3
&\ge
-\int_\Omega
\frac{\tilde a_1\psi^2}
     {(\e+|\eps u|^2+|\operatorname{div}u|^2)^{\alpha/2}}
\Bigl[
2(2-p)^2|\nabla\eps u|^2
+\frac{(2-p)(\alpha-t)}2
 |\nabla\operatorname{div}u|^2
\Bigr]\,dx .
\end{split}
\end{equation}
We now combine $\frac12J_{2,1}$ and $J_r$.
Recalling \eqref{eq:J2-decomposition} and
\eqref{eq:Jr-definition-p-less-two}, we have
\begin{equation*}
\begin{split}
\frac12J_{2,1}+J_r
&=
\int_\Omega
\frac{\tilde a_1\theta(\alpha,p,t)\psi^2}
     {(\e+|\eps u|^2+|\operatorname{div}u|^2)^{(\alpha+2)/2}}
\bigl|\nabla\eps u\,\eps u+
      \operatorname{div}u\,\nabla\operatorname{div}u\bigr|^2\,dx ,
\end{split}
\end{equation*}
where
\begin{equation*}
\begin{split}
\theta(\alpha,p,t)
=\frac{t-\alpha}{2}-\frac78(t-\alpha)^2,
\qquad t\in[p-2,0].
\end{split}
\end{equation*}
Since $t-\alpha<0$, we have $\theta(\alpha,p,t)<0$ and
\begin{equation*}
\begin{split}
\partial_t\theta(\alpha,p,t)
=\frac12-\frac74(t-\alpha)>0 .
\end{split}
\end{equation*}
Hence
\begin{equation*}
\begin{split}
\inf_{t\in[p-2,0]}\theta(\alpha,p,t)
=\theta(\alpha,p,p-2)
=-\frac{2-p+\alpha}{2}
 -\frac78(2-p+\alpha)^2 .
\end{split}
\end{equation*}
By \eqref{sorcio} and since $\theta(\alpha,p,p-2)$ is negative, we deduce that
\begin{equation}\label{gianfelice1}
\begin{split}
\frac12J_{2,1}+J_r
&\ge
\theta(\alpha,p,p-2)
\int_\Omega
\frac{\tilde a_1\psi^2}
     {(\e+|\eps u|^2+|\operatorname{div}u|^2)^{\alpha/2}}
\bigl(|\nabla\eps u|^2+|\nabla\operatorname{div}u|^2\bigr)\,dx .
\end{split}
\end{equation}
It remains to estimate the right-hand side of
\eqref{eq:identity-after-Jr-p-less-two}. The terms containing
$\nabla\psi$ are estimated as in \eqref{eq:RHS-J11-estimate},
using $|\eps u\,\nabla\tilde a|/\tilde a
\le(2-p)|\nabla\eps u|$. Thus, for every $\delta>0$,
\begin{equation*}
\begin{split}
\operatorname{R.H.S.}
\le \delta J_{1,1}
&+C(p,\delta)(n+1)^2\int_\Omega
\frac{\tilde a_1}
     {(\e+|\eps u|^2+|\operatorname{div}u|^2)^{\alpha/2}}
|\eps u|^2|\nabla\psi|^2\,dx
\\
&+
\left|\int_\Omega
\frac{\tilde a_1\psi^2}
     {\tilde a\,(\e+|\eps u|^2+|\operatorname{div}u|^2)^{\alpha/2}}
\sum_{i=1}^n\partial_{x_i}\operatorname{div}(\tilde a\eps u)
\cdot\bigl(u_i+\nabla^T u^i\bigr)\,dx\right|.
\end{split}
\end{equation*}
We note that, by \eqref{eq:J3-bound-p-less-two}, \eqref{gianfelice1} and the previous
estimates, we obtain
\begin{equation*}
\begin{split}
&\left(\frac14-\delta\right)J_{1,1}
+\frac12\int_\Omega
\frac{\tilde a_1\psi^2}
     {(\e+|\eps u|^2+|\operatorname{div}u|^2)^{\alpha/2}}
|\nabla\operatorname{div}u|^2\,dx
+\frac12 J_{2,1}+2J_3+J_r
\\
&\qquad\ge
\int_\Omega
\frac{\tilde a_1\psi^2}
     {(\e+|\eps u|^2+|\operatorname{div}u|^2)^{\alpha/2}}
\Biggl[
\left(\frac12+\bar c(p,\alpha)-2\delta\right)|\nabla\eps u|^2
+\left(\frac12+\bar c(p,\alpha)\right)
 |\nabla\operatorname{div}u|^2
\Biggr]\,dx ,
\end{split}
\end{equation*}
where we have set
\begin{equation*}
\bar c(p,\alpha)
:=
\inf_{t\in[p-2,0]}
\left[
\theta(\alpha,p,t)
-\max\left\{
2(2-p)^2,\frac{(2-p)(\alpha-t)}{2}
\right\}
\right].
\end{equation*}
We now determine when $\frac12+\bar c(p,\alpha)>0$.
As observed above, $\theta(\alpha,p,\cdot)$ is increasing on
$[p-2,0]$. Moreover, the maximum in the definition of
$\bar c(p,\alpha)$ is nonincreasing in $t$. Hence the infimum
is attained at $t=p-2$, and
\begin{equation*}
\begin{split}
\bar c(p,\alpha)
={}&-\frac{2-p+\alpha}{2}
-\frac78(2-p+\alpha)^2-\max\left\{
2(2-p)^2,\frac{(2-p)(2-p+\alpha)}2
\right\}.
\end{split}
\end{equation*}
Thus $\frac12+\bar c(p,\alpha)>0$, if $0<\alpha<\bar\alpha=2/(1+\sqrt8)$
and $-\rho_-(\alpha)<p-2<0$, where
\begin{equation*}
\begin{split}
\rho_-(\alpha)
=\min\Bigg\{&
\frac{4\sqrt{6-4\alpha-7\alpha^2}-2-7\alpha}{23},\frac{2\sqrt{12-2\alpha+\alpha^2}-2-9\alpha}{11}
\Bigg\}.
\end{split}
\end{equation*}
For $\delta>0$ sufficiently small, we obtain
\begin{equation}\label{eq:mixed-weight-bound-p-less-two}
\begin{split}
&\int_\Omega
\frac{\tilde a_1\,|\nabla\eps u|^2\,\psi^2}
     {(\e+|\eps u|^2+|\operatorname{div}u|^2)^{\alpha/2}}\,dx
\\
&\qquad\le C(p,\alpha)
\left|
\int_\Omega
\frac{\tilde a_1\,\psi^2}
     {\tilde a\,(\e+|\eps u|^2+|\operatorname{div}u|^2)^{\alpha/2}}
\sum_{i=1}^n
\partial_{x_i}\operatorname{div}(\tilde a\eps u)
\cdot\bigl(u_i+\nabla^T u^i\bigr)\,dx
\right|
\\
&\qquad\qquad+
C(n,p,\alpha)\int_\Omega
\frac{\tilde a_1\,|\eps u|^2\,|\nabla\psi|^2}
     {(\e+|\eps u|^2+|\operatorname{div}u|^2)^{\alpha/2}}\,dx,
\end{split}
\end{equation}
where $C(p,\alpha)$ and $C(n,p,\alpha)$ are positive constants.

Finally, by \eqref{eq:hat-bounds}, the function $\tilde a(s)$
is decreasing and $s\mapsto\tilde a(s)/s^{p-2}$ is increasing.
Using \eqref{eq:hat-convention} and
$|\operatorname{div}u|^2\le n|\eps u|^2$, we obtain
\begin{equation*}
\begin{split}
(n+1)^{(p-2)/2}
&\le
\left(
\frac{\e+|\eps u|^2+|\operatorname{div}u|^2}
     {\e+|\eps u|^2}
\right)^{(p-2)/2}
\le\frac{\tilde a_1}{\tilde a}\le1.
\end{split}
\end{equation*}
Consequently,
\begin{equation*}
\begin{split}
(n+1)^{(p-2-\alpha)/2}
\frac{\tilde a}{(\e+|\eps u|^2)^{\alpha/2}}
&\le
\frac{\tilde a_1}
     {(\e+|\eps u|^2+|\operatorname{div}u|^2)^{\alpha/2}}\le
\frac{\tilde a}{(\e+|\eps u|^2)^{\alpha/2}}.
\end{split}
\end{equation*}
Using the lower bound on the left-hand side of
\eqref{eq:mixed-weight-bound-p-less-two} and the upper bound
in the integral containing $|\nabla\psi|^2$, we obtain
\eqref{eq:local-estimate-p-less-two}.
\end{proof}

\begin{rem}\label{rem:explicit-range-p-less-two}
The proof of Lemma~\ref{lem:local-estimate-p-less-two} shows
that the estimate holds for every $0<\alpha<\bar\alpha$ and
$-\rho_-(\alpha)<p-2<0$, where $\bar\alpha$ is given by
\eqref{eq:explicit-alpha-threshold} and
\begin{equation}\label{eq:explicit-p-threshold-p-less-two}
\begin{split}
\rho_-(\alpha)
=\min\Bigg\{&
\frac{4\sqrt{6-4\alpha-7\alpha^2}-2-7\alpha}{23},\frac{2\sqrt{12-2\alpha+\alpha^2}-2-9\alpha}{11}
\Bigg\}.
\end{split}
\end{equation}
 In particular,
the estimate holds in the range
\begin{equation*}
\begin{split}
0<\alpha\le\frac14,
\qquad -\frac15\le p-2<0.
\end{split}
\end{equation*}
\end{rem}

We conclude this section with an estimate for the regularized
stress tensor. This estimate will be used in the proof of
Theorem~\ref{thm:stress-L2}.

\begin{lem}\label{lem:stress-smooth}
Let $\Omega\subset\R^n$ be open, with $n\ge2$, and assume that
\begin{equation*}
-\frac{1}{1+\sqrt{12}}<p-2<\frac{1}{\sqrt{12}-1}.
\end{equation*}
Then, for every $\e\in(0,1)$, $u\in C^\infty(\Omega;\R^n)$
and $\eta\in C_c^\infty(\Omega)$, we have
\begin{equation}\label{eq:stress-smooth}
\begin{split}
\int_\Omega |\nabla(\tilde a\eps u)|^2\eta^2\,dx
&\le C(n,p)\int_\Omega
|\operatorname{div}(\tilde a\eps u)|^2\eta^2\,dx+C(n,p)\int_\Omega
|\tilde a\eps u|^2|\nabla\eta|^2\,dx .
\end{split}
\end{equation}
Here $\tilde a$ is defined as in \eqref{eq:hat-convention}
and $C(n,p)$ is a positive constant independent of $\e$.
\end{lem}

\begin{proof}
We follow the proofs of
Lemma~\ref{lem:local-estimate-p-greater-two} and \ref{lem:local-estimate-p-less-two}. We apply Lemma~\ref{prop:local-identity} with $\alpha=0$
and
\(
\psi=\sqrt{\tilde a_1}\,\eta\in C_c^\infty(\Omega).
\)
By \eqref{eq:test-function}, we have
\begin{equation*}
\begin{split}
\varphi
&=\frac12\sum_{i=1}^n\partial_{x_i}
\left[
\frac{\tilde a_1}{\tilde a}
\bigl(u_i+\nabla^T u^i\bigr)\psi^2
\right]
=\operatorname{div}\!\left(
\frac{\tilde a_1^2}{\tilde a}\eps u\,\eta^2
\right).
\end{split}
\end{equation*}
By the definition of $\psi$, it follows that
\begin{equation*}
\begin{split}
\nabla \psi^2
=\eta^2\nabla\tilde a_1
+2\tilde a_1\eta\nabla\eta.
\end{split}
\end{equation*}
The equation \eqref{eq:local-identityTEO} with this new test function can be rewritten as follows. By direct inspection one can prove that in the expressions $J_1$, $J_2$,
$J_3$ and $\operatorname{R.H.S.}$ given at the beginning
of Section~\ref{sec:stimeseconde}, one just has to replace the weight
$\tilde a_1(\e+|\eps u|^2+|\operatorname{div}u|^2)^{-\alpha/2}$
by $\tilde a_1^2$ and $\psi$ by $\eta$.

As in \eqref{eq:J1-decomposition} and
\eqref{eq:J2-decomposition}, we write
$J_1=J_{1,1}+J_{1,2}$ and $J_2=J_{2,1}+J_{2,2}$.
In this case, setting
\begin{equation}\label{eq:tv}
\begin{split}
t&=
\frac{\tilde a_1'
      \sqrt{\e+|\eps u|^2+|\operatorname{div}u|^2}}
     {\tilde a_1}, \quad v=2t\,
\frac{\nabla\eps u\,\eps u+
      \operatorname{div}u\,\nabla\operatorname{div}u}
     {\e+|\eps u|^2+|\operatorname{div}u|^2}.
\end{split}
\end{equation}
In particular, we define
\begin{equation*}
\begin{split}
J_{1,1}
&:=2\int_\Omega
\tilde a_1^2|\nabla\eps u|^2\eta^2\,dx ,
\\
J_{2,1}
&:=\int_\Omega
\frac{2t\tilde a_1^2\eta^2}
     {\e+|\eps u|^2+|\operatorname{div}u|^2}
\bigl|\nabla\eps u\,\eps u+
      \operatorname{div}u\,\nabla\operatorname{div}u\bigr|^2\,dx .
\end{split}
\end{equation*}
Recalling \eqref{eq:local-identityTEO}, we obtain
\begin{equation*}
\begin{split}
\frac14J_{1,1}+\frac14J_{1,2}
+\frac12J_{2,1}+\frac12J_{2,2}+2J_3
=\operatorname{R.H.S.}
\end{split}
\end{equation*}
We first estimate $\frac14J_{1,2}+\frac12J_{2,2}$.
The application of Young's inequality in
\eqref{eq:J12-J22-young} and the expansion of the two
squares in \eqref{eq:combined-squares-p-greater-two}
hold for every $v$. Therefore, also in this case,
\begin{equation*}
\begin{split}
\frac14J_{1,2}+\frac12J_{2,2}
&\ge
\frac12\int_\Omega
\tilde a_1^2|\nabla\operatorname{div}u|^2\eta^2\,dx
-
\frac78\int_\Omega
\tilde a_1^2
\bigl(|\eps u|^2+|\operatorname{div}u|^2\bigr)
|v|^2\eta^2\,dx
\\
&\ge
\frac12\int_\Omega
\tilde a_1^2|\nabla\operatorname{div}u|^2\eta^2\,dx
+J_r ,
\end{split}
\end{equation*}
where, recalling the expression for $v$, we have set
\begin{equation*}
\begin{split}
J_r:=
-\frac72\int_\Omega
\frac{\tilde a_1^2t^2\eta^2}
     {\e+|\eps u|^2+|\operatorname{div}u|^2}
\bigl|\nabla\eps u\,\eps u+
      \operatorname{div}u\,\nabla\operatorname{div}u\bigr|^2\,dx.
\end{split}
\end{equation*}
Note that the constant in the latter equation is different from the one in \eqref{eq:Jr-definition}, because in the definition of $v$ in \eqref{eq:tv} we have as coefficient $2t$ instead of $t-\alpha$ in \eqref{eq:tv_V}.

Consequently,
\begin{equation*}
\begin{split}
\frac14J_{1,1}
+\frac12\int_\Omega
\tilde a_1^2|\nabla\operatorname{div}u|^2\eta^2\,dx
+\frac12J_{2,1}+2J_3+J_r
\le\operatorname{R.H.S.}
\end{split}
\end{equation*}
We next estimate $J_3$. By its definition,
\begin{equation*}
\begin{split}
J_3
=\int_\Omega\tilde a_1^2\eta^2
\left[
\frac{\eps u\,\nabla\tilde a}{\tilde a}
\cdot(\eps u\,v)
-\left|\frac{\eps u\,\nabla\tilde a}{\tilde a}\right|^2
\right]\,dx .
\end{split}
\end{equation*}
Using the expression for $v$, we note that
\begin{equation*}
\begin{split}
&\frac{\eps u\,\nabla\tilde a}{\tilde a}
\cdot(\eps u\,v)
=
\frac{2t\tilde a'}
     {\tilde a\sqrt{\e+|\eps u|^2}\,
      (\e+|\eps u|^2+|\operatorname{div}u|^2)}
\Bigl[
\bigl|\eps u(\nabla\eps u\,\eps u)\bigr|^2
\\
&\hspace{42mm}
+\operatorname{div}u\,
 \bigl[\eps u(\nabla\eps u\,\eps u)\bigr]
 \cdot\bigl[\eps u\,\nabla\operatorname{div}u\bigr]
\Bigr].
\end{split}
\end{equation*}
Notice that, by \eqref{eq:hat-bounds}, $t\tilde a'\ge0$
for any $p>1$. Moreover, since $|t| \leq |p-2|$ and by \eqref{eq:hat-bounds} again, the following inequality holds
\begin{equation*}
\begin{split}
0\le
\frac{2t\tilde a'}
     {\tilde a\sqrt{\e+|\eps u|^2}}
&=
\frac{|\tilde a'|\sqrt{\e+|\eps u|^2}}{\tilde a}
\frac{2|t|}{\e+|\eps u|^2}
\le
\frac{2(p-2)^2}{\e+|\eps u|^2}.
\end{split}
\end{equation*}
By Young's inequality, we have 
\begin{equation*}
\begin{split}
&\operatorname{div}u\,
 \bigl[\eps u(\nabla\eps u\,\eps u)\bigr]
 \cdot\bigl[\eps u\,\nabla\operatorname{div}u\bigr]\ge
-\bigl|\eps u(\nabla\eps u\,\eps u)\bigr|^2
-\frac14|\operatorname{div}u|^2
        |\eps u\,\nabla\operatorname{div}u|^2 .
\end{split}
\end{equation*}
It follows that
\begin{equation*}
\begin{split}
\frac{\eps u\,\nabla\tilde a}{\tilde a}
\cdot(\eps u\,v)
&\ge
-\frac{(p-2)^2}{2}
\frac{|\operatorname{div}u|^2}
     {\e+|\eps u|^2+|\operatorname{div}u|^2}
\frac{|\eps u\,\nabla\operatorname{div}u|^2}
     {\e+|\eps u|^2}
\ge
-\frac{(p-2)^2}{2}
|\nabla\operatorname{div}u|^2 .
\end{split}
\end{equation*}
For the second term in $J_3$, we use
\begin{equation*}
\begin{split}
\frac{|\eps u\,\nabla\tilde a|}{\tilde a}
&\le
\frac{|\tilde a'|\sqrt{\e+|\eps u|^2}}{\tilde a}
\frac{|\eps u|^2}{\e+|\eps u|^2}
|\nabla\eps u|
\le |p-2|\,|\nabla\eps u|.
\end{split}
\end{equation*}
Substituting these two bounds into the expression for $J_3$,
we obtain
\begin{equation*}
\begin{split}
2J_3
&\ge
-(p-2)^2\int_\Omega
\tilde a_1^2\eta^2
\Bigl[
2|\nabla\eps u|^2
+|\nabla\operatorname{div}u|^2
\Bigr]\,dx .
\end{split}
\end{equation*}
We now combine $\frac12J_{2,1}$ and $J_r$.
Recalling their definitions, and by \eqref{sorcio}, we have
\begin{equation*}
\begin{split}
\frac12J_{2,1}+J_r
&=
\int_\Omega
\frac{\tilde a_1^2\theta(t)\eta^2}
     {\e+|\eps u|^2+|\operatorname{div}u|^2}
\bigl|\nabla\eps u\,\eps u+
      \operatorname{div}u\,\nabla\operatorname{div}u\bigr|^2\,dx,\\
&\ge \min\left\{0,p-2-\frac72(p-2)^2\right\}\int_\Omega\tilde a_1^2\eta^2
\bigl(|\nabla\eps u|^2+
      |\nabla\operatorname{div}u|^2\bigr)\,dx
\end{split}
\end{equation*}
where
\(\theta(t)=t-\frac72t^2\).
It remains to estimate the right-hand side.
By \eqref{to_expand}, the first term in
$\operatorname{R.H.S.}$ can be written as
\begin{equation*}
\begin{split}
&-\sum_{i=1}^n\int_\Omega
\frac{\tilde a_1^2\eta^2}{\tilde a}
\partial_{x_i}\operatorname{div}(\tilde a\eps u)
\cdot\bigl(u_i+\nabla^T u^i\bigr)\,dx
=
2\int_\Omega
\operatorname{div}(\tilde a\eps u)
\cdot\varphi\,dx .
\end{split}
\end{equation*}
The terms containing $\nabla\eta$ are estimated as in
\eqref{eq:RHS-J11-estimate}. Thus, for every $\delta>0$,
\begin{equation*}
\begin{split}
\operatorname{R.H.S.}
&\le \delta J_{1,1}
+C(n,p,\delta)\int_\Omega
\tilde a_1^2|\eps u|^2|\nabla\eta|^2\,dx
+
2\left|\int_\Omega
\operatorname{div}(\tilde a\eps u)
\cdot\varphi\,dx\right|.
\end{split}
\end{equation*}
We note that, by the estimates for $2J_3$ and
$\frac12J_{2,1}+J_r$, we obtain
\begin{equation*}
\begin{split}
&\left(\frac14-\delta\right)J_{1,1}
+\frac12\int_\Omega
\tilde a_1^2|\nabla\operatorname{div}u|^2\eta^2\,dx
+\frac12J_{2,1}+2J_3+J_r
\\
&\qquad\ge
\int_\Omega\tilde a_1^2\eta^2
\Biggl[
\left(\frac12+\bar c(p)-2\delta\right)|\nabla\eps u|^2
+\left(\frac12+\bar c(p)\right)
|\nabla\operatorname{div}u|^2
\Biggr]\,dx ,
\end{split}
\end{equation*}
where we have set
\begin{equation*}
\bar c(p):=
\min\left\{0,p-2-\frac72(p-2)^2\right\}
-2(p-2)^2 .
\end{equation*}
We have $\frac12+\bar c(p)>0$ if and only if
\begin{equation*}
2-\frac1{1+\sqrt{12}}
<p<
2+\frac1{\sqrt{12}-1}.
\end{equation*}
Choosing $\delta>0$ sufficiently small, we obtain
\begin{equation*}
\begin{split}
\int_\Omega
\tilde a_1^2|\nabla\eps u|^2\eta^2\,dx
&\le
C(p)\left|
\int_\Omega
\operatorname{div}(\tilde a\eps u)
\cdot\varphi\,dx\right|+
C(n,p)\int_\Omega
\tilde a_1^2|\eps u|^2|\nabla\eta|^2\,dx .
\end{split}
\end{equation*}
We now prove that the previous estimate implies \cite[Equation 6.9]{BCDP26}.
Finally, arguing as in the proofs of
Lemmas~\ref{lem:local-estimate-p-greater-two}
and~\ref{lem:local-estimate-p-less-two}, we have
\begin{equation*}
(n+1)^{\min\{p-2,0\}}\tilde a^2
\le\tilde a_1^2
\le(n+1)^{\max\{p-2,0\}}\tilde a^2 .
\end{equation*}
Consequently,
\begin{equation*}
\begin{split}
\int_\Omega
\tilde a^2|\nabla\eps u|^2\eta^2\,dx
&\le
C(n,p)\left|
\int_\Omega
\operatorname{div}(\tilde a\eps u)
\cdot\varphi\,dx\right|
+
C(n,p)\int_\Omega
|\tilde a\eps u|^2|\nabla\eta|^2\,dx .
\end{split}
\end{equation*}
We aim now to estimate the test function $\varphi$,
\begin{equation*}
\begin{split}
|\varphi|
&\le
\frac{\tilde a_1^2}{\tilde a}
|\operatorname{div}(\eps u)|\eta^2
+|\eps u|
\left|\nabla\!\left(\frac{\tilde a_1^2}{\tilde a}\right)\right|
\eta^2
+
2\frac{\tilde a_1^2}{\tilde a}
|\eps u|\,|\eta|\,|\nabla\eta|
\end{split}
\end{equation*}
To estimate the right hand side of the latter inequality, we note that, by \eqref{sorcio}
and $|\nabla\operatorname{div}u|\le\sqrt n\,|\nabla\eps u|$,
\begin{equation*}
\begin{split}
\frac{|\eps u|\,|\nabla\tilde a_1|}{\tilde a_1}
&=\frac12|\eps u|\,|v|
\le |t|
\bigl(|\nabla\eps u|^2+
      |\nabla\operatorname{div}u|^2\bigr)^{1/2}
\le\sqrt{n+1}\,|p-2|\,|\nabla\eps u| .
\end{split}
\end{equation*}
Using also \eqref{eq:hat-bounds}, we deduce that
\begin{equation*}
\begin{split}
|\eps u|
\left|\nabla\!\left(\frac{\tilde a_1^2}{\tilde a}\right)\right|
&\le
\frac{\tilde a_1^2}{\tilde a}
\left(
2\frac{|\eps u|\,|\nabla\tilde a_1|}{\tilde a_1}
+\frac{|\eps u|\,|\nabla\tilde a|}{\tilde a}
\right)
\le C(n,p)\tilde a|\nabla\eps u|.
\end{split}
\end{equation*}
Resuming, we obtained
\begin{equation*}
\begin{split}
|\varphi|
&\le
C(n,p)\tilde a|\nabla\eps u|\eta^2
+C(n,p)|\tilde a\eps u|\,|\eta|\,|\nabla\eta|.
\end{split}
\end{equation*}
Applying Young's inequality, we obtain
\begin{equation*}
\begin{split}
&C(n,p)\left|
\int_\Omega
\operatorname{div}(\tilde a\eps u)
\cdot\varphi\,dx\right|\le
\frac12\int_\Omega
\tilde a^2|\nabla\eps u|^2\eta^2\,dx
\\
&\qquad\qquad+
C(n,p)\int_\Omega
|\operatorname{div}(\tilde a\eps u)|^2\eta^2\,dx
+
C(n,p)\int_\Omega
|\tilde a\eps u|^2|\nabla\eta|^2\,dx .
\end{split}
\end{equation*}
Since $|\nabla(\tilde a\eps u)|
\le\tilde a|\nabla\eps u|
+|\eps u|\,|\nabla\tilde a|
\le(1+|p-2|)\tilde a|\nabla\eps u|,$
we conclude that
\begin{equation*}
\begin{split}
\int_\Omega|\nabla(\tilde a\eps u)|^2\eta^2\,dx
&\le
C(n,p)\int_\Omega
|\operatorname{div}(\tilde a\eps u)|^2\eta^2\,dx
+
C(n,p)\int_\Omega
|\tilde a\eps u|^2|\nabla\eta|^2\,dx .
\end{split}
\end{equation*}

\end{proof}

\section{Second-order estimates}
In this section, we prove Theorems~\ref{main_sec_4} and~\ref{thm:stress-L2}.
We first use the integral inequalities of
Section~\ref{sec:stimeseconde} to establish a weighted
$W^{1,2}$ estimate for weak solutions to the regularized
system, with constants independent of $\e$.
We then obtain the desired estimate by approximation. We state Proposition~\ref{prop:regularized-local-estimate}
for $f\in L^2_{\mathrm{loc}}(\Omega)$ with
$\nabla f\in L^{2/(1+\alpha)}_{\mathrm{loc}}(\Omega)$,
since the estimate is new even for the regularized system.
However, for the proof of Theorem~\ref{main_sec_4}, 
it suffices to establish it for smooth data.

\begin{prop}\label{prop:regularized-local-estimate}
Let $\Omega\subset\R^n$ be open, $n\ge2$, and let $p,\alpha$
satisfy the assumptions of
Lemma~\ref{lem:local-estimate-p-greater-two} or
Lemma~\ref{lem:local-estimate-p-less-two}.
Let $\e\in(0,1)$ and
\[
f\in W^{1,\frac{2}{1+\alpha}}_{\mathrm{loc}}(\Omega)
\cap L^2_{\mathrm{loc}}(\Omega).
\]
If $u\in W^{1,2}_{\mathrm{loc}}(\Omega)$ is a local weak
solution of
\[
-\operatorname{div}\bigl(a_{p,\e}(|\eps u|)\eps u\bigr)=f
\qquad\text{in }\Omega,
\]
then, for every ball $B_R$ such that $B_{2R}\Subset\Omega$,
we have
\begin{equation}\label{eq:regularized-local-estimate}
\begin{split}
&\left\|
\sqrt{\tilde{a}}\,
(\e+|\eps u|^2)^{-\alpha/4}\eps u
\right\|_{W^{1,2}(B_R)}^2
\\
&\qquad\le
C(n,p,\alpha)
\int_{B_{2R}}
|\nabla f|\,|\eps u|^{1-\alpha}\,dx+
C(n,p,\alpha,R)
\int_{B_{2R}}
\tilde{a}(\e+|\eps u|^2)^{-\alpha/2}
|\eps u|^2\,dx.
\end{split}
\end{equation}
Here $\tilde{a}$ is understood according to
\eqref{eq:hat-convention}, and  $C(n,p,\alpha)$ and $C(n,p,\alpha,R)$ are positive constants.
\end{prop}

\begin{proof}
\smallskip
\noindent\textbf{Step 1.}
We first establish an estimate for
$u\in W^{2,2}_{\mathrm{loc}}(\Omega)$. Choose a sequence $\{u_k\}\subset C^\infty(\Omega)$ such that
\begin{equation}\label{bombolo}
 u_k\longrightarrow u
\qquad\text{in }W^{2,2}_{\mathrm{loc}}(\Omega).   
\end{equation}
In the following, in the expressions involving $u_k$, the coefficient $\tilde{a}$
is evaluated at $\sqrt{\e+|\eps u_k|^2}$ and $\tilde{a}_1$ is evaluated at $\sqrt{\e+|\eps u_k|^2+|\operatorname{div}{u_k}|^2}$, according to
\eqref{eq:hat-convention}. Under the assumptions of
Lemma~\ref{lem:local-estimate-p-greater-two} or
Lemma~\ref{lem:local-estimate-p-less-two}, respectively, we have
\begin{equation}\label{eq:W22-smooth-estimate}
\begin{split}
&\int_\Omega
\tilde{a}(\e+|\eps u_k|^2)^{-\alpha/2}
|\nabla\eps u_k|^2\psi^2\,dx
\\
&\le C(n,p,\alpha)\Biggl|
\int_\Omega
\frac{\tilde a_1}
     {\tilde a\,(\e+|\eps u_k|^2+|\operatorname{div}u_k|^2)^{\alpha/2}}
\sum_{i=1}^n
\partial_{x_i}\operatorname{div}(\tilde a\eps u_k)
\cdot\bigl(u_{k,i}+\nabla^T u^i_k\bigr)\psi^2\,dx
\Biggr|
\\
&\qquad\qquad\qquad+C(n,p,\alpha)
\int_\Omega
\tilde{a}(\e+|\eps u_k|^2)^{-\alpha/2}
|\eps u_k|^2|\nabla\psi|^2\,dx.
\end{split}
\end{equation}
By the chain rule and \eqref{eq:hat-bounds}, we note that
\begin{equation}\label{eq:W22-chain-rule}
\begin{split}
&\left|
\nabla\left(
\sqrt{\tilde{a}}\,
(\e+|\eps u_k|^2)^{-\alpha/4}\eps u_k
\right)
\right|^2
\le
\left(1+\frac{|p-2|+\alpha}{2}\right)^2
\tilde{a}(\e+|\eps u_k|^2)^{-\alpha/2}
|\nabla\eps u_k|^2.
\end{split}
\end{equation}
By \eqref{eq:W22-chain-rule} and 
\eqref{eq:W22-smooth-estimate}, we obtain
\begin{equation}\label{eq:W22-localized-bound}
\left\|
\sqrt{\tilde{a}}\,
(\e+|\eps u_k|^2)^{-\alpha/4}\eps u_k\,\psi
\right\|_{W^{1,2}(\Omega)}^2
\le C(n,p,\alpha)(J_1+J_2).
\end{equation}
Here, integrating by parts the first integral on the right-hand side
of \eqref{eq:W22-smooth-estimate}, we have set
\begin{equation}\label{eq:W22-J-definitions}
\begin{split}
J_1
&:=
\left|
\int_\Omega
\operatorname{div}(\tilde{a}\eps u_k)
\cdot
\sum_{i=1}^n\partial_{x_i}
\left[
\frac{ \left(u_{k,i}+\nabla^T u_k^i\right)\tilde a_1}
     {\tilde a\,(\e+|\eps u_k|^2+|\operatorname{div}u_k|^2)^{\alpha/2}}\psi^2
\right]\,dx
\right|,
\\
J_2
&:=
\int_\Omega
\tilde{a}(\e+|\eps u_k|^2)^{-\alpha/2}
|\eps u_k|^2
\bigl(\psi^2+|\nabla\psi|^2\bigr)\,dx.
\end{split}
\end{equation}
Notice that, to recover the full $W^{1,2}$-norm in \eqref{eq:W22-localized-bound}, we added the squared $L^2$-norm to both sides of the inequality.

We now pass to the limit as $k\to\infty$, keeping $\e$ fixed.
Let $\Omega'\Subset\Omega$ be a bounded open set containing
$\operatorname{supp}\psi$.
Passing to a subsequence, still indexed by $k$, by \eqref{bombolo} we have
\begin{equation}\label{eq:W22-common-majorant}
|\nabla u_k|+|D^2u_k|\le g
\qquad\text{a.e. in }\Omega',
\end{equation}
where $g\in L^2(\Omega ')$. By \eqref{eq:hat-bounds} and since $\tilde a_1/\tilde a\leq C(n,p)$, we note that 
\begin{equation*}
\begin{split}
&\left|
\sum_{i=1}^n\partial_{x_i}
\left[
\frac{ \left(u_{k,i}+\nabla^T u_k^i\right)\tilde a_1}
     {\tilde a\,(\e+|\eps u_k|^2+|\operatorname{div}u_k|^2)^{\alpha/2}}\psi^2
\right]
\right|\le
C(n,p,\alpha)\e^{-\alpha/2}
\left(
|D^2u_k|\psi^2
+|\eps u_k||\nabla\psi||\psi|
\right),
\vspace{0.3cm}
\\&\qquad\qquad\qquad\quad\ |\operatorname{div}(\tilde{a}\eps u_k)|
\le C(n,p)\e^{-1}|D^2u_k|.
\end{split}
\end{equation*}
Consequently, by Young's inequality,
\begin{equation}\label{eq:W22-J1-majorant}
\begin{split}
&\left|
\operatorname{div}(\tilde{a}\eps u_k)
\cdot
\sum_{i=1}^n\partial_{x_i}
\left[
\frac{ \left(u_{k,i}+\nabla^T u_k^i\right)\tilde a_1}
     {\tilde a\,(\e+|\eps u_k|^2+|\operatorname{div}u_k|^2)^{\alpha/2}}\psi^2
\right]
\right|
\\
&\qquad\quad\qquad\le
C(n,p,\alpha)\e^{-1-\alpha/2}
\left(
|D^2u_k|^2\psi^2
+|\eps u_k|^2|\nabla\psi|^2
\right).
\end{split}
\end{equation}
For the integrand of $J_2$, \eqref{abound} yields
\begin{equation}\label{eq:W22-J2-majorant}
\begin{split}
\tilde{a}(\e+|\eps u_k|^2)^{-\alpha/2}
|\eps u_k|^2\bigl(\psi^2+|\nabla\psi|^2\bigr)
\le
\e^{-1-\alpha/2}
|\eps u_k|^2\bigl(\psi^2+|\nabla\psi|^2\bigr).
\end{split}
\end{equation}
Thus, by \eqref{eq:W22-common-majorant}, both integrands are
dominated by
\[
C(n,p,\alpha)\e^{-1-\alpha/2}
\max\left\{1,\|\psi\|_\infty^2+\|\nabla\psi\|_\infty^2\right\}g^2
\in L^1(\Omega'),
\]
independently of $k$.
Passing to the limit in \eqref{eq:W22-localized-bound}, we conclude that
\begin{equation}\label{eq:W22-estimate}
\begin{split}
&\left\|
\sqrt{\tilde{a}}\,
(\e+|\eps u|^2)^{-\alpha/4}\eps u\,\psi
\right\|_{W^{1,2}(\Omega)}^2
\\
&\qquad\qquad\le C(n,p,\alpha)
\left|
\int_\Omega
\operatorname{div}(\tilde{a}\eps u)
\cdot
\sum_{i=1}^n\partial_{x_i}
\left[
\frac{ \left(u_{i}+\nabla^T u^i\right)\tilde a_1}
     {\tilde a\,(\e+|\eps u|^2+|\operatorname{div}u|^2)^{\alpha/2}}\psi^2
\right]\,dx
\right|
\\
&\qquad\qquad\qquad+C(n,p,\alpha)
\int_\Omega
\tilde{a}(\e+|\eps u|^2)^{-\alpha/2}
|\eps u|^2\bigl(\psi^2+|\nabla\psi|^2\bigr)\,dx,
\end{split}
\end{equation}
where in the left-hand side we used Fatou’s Lemma.

\smallskip
\noindent\textbf{Step 2.}
Fix $B_{2R}\Subset\Omega$ and $\psi\in C_c^\infty(B_{2R})$.
Choose $\{f_k\}\subset C^\infty(\Omega)$ such that
\[
f_k\longrightarrow f
\quad\text{in }
L^2(B_{2R})\cap W^{1,\frac{2}{1+\alpha}}(B_{2R}).
\]
For every $k$, let $u_k\in W^{1,2}(B_{2R})$ be the unique
weak solution of
\begin{equation}\label{eq:smooth-data-problems}
\begin{cases}
-\operatorname{div}\bigl(a_{p,\e}(|\eps u_k|)\eps u_k\bigr)=f_k
&\text{in }B_{2R},\\
u_k-u\in W^{1,2}_0(B_{2R}).
\end{cases}
\end{equation}
By \cite[proof of Theorem~6.1]{BCDP26}, we recall that 
\begin{equation}\label{eq:smooth-data-strong-convergence}
u_k\longrightarrow u
\qquad\text{in }W^{1,2}(B_{2R}).
\end{equation}
Moreover, since $f_k$ is smooth, by standard regularity results, see \cite{GP26,SergioLeone}, we get $u_k\in W^{2,2}_{\mathrm{loc}}(B_{2R})$.
Applying \eqref{eq:W22-estimate} to $u_k$ and using
\eqref{eq:smooth-data-problems}, we obtain
\begin{equation}\label{eq:smooth-data-estimate}
\left\|
\sqrt{\tilde{a}}\,
(\e+|\eps u_k|^2)^{-\alpha/4}\eps u_k\,\psi
\right\|_{W^{1,2}(B_{2R})}^2
\le C(n,p,\alpha)(J_1+J_2),
\end{equation}
where
\begin{equation*}
\begin{split}
J_1
&:=
\left|
\int_{B_{2R}}f_k\cdot
\sum_{i=1}^n\partial_{x_i}
\left[
\frac{ \left(u_{k,i}+\nabla^T u_k^i\right)\tilde a_1}
     {\tilde a\,(\e+|\eps u_k|^2+|\operatorname{div}u_k|^2)^{\alpha/2}}\psi^2
\right]\,dx
\right|,
\\
J_2
&:=
\int_{B_{2R}}
\tilde{a}(\e+|\eps u_k|^2)^{-\alpha/2}
|\eps u_k|^2\bigl(\psi^2+|\nabla\psi|^2\bigr)\,dx.
\end{split}
\end{equation*}
Integrating by parts in $J_1$ and using the fact that $u_{k,i}+\nabla^T u_k^i\leq 2|\eps u_k|$, we infer that
\begin{equation}\label{eq:smooth-data-J1}
\begin{split}
J_1&=\left|
\sum_{i=1}^n\int_{B_{2R}}
\frac{\partial_{x_i}f_k\cdot
\left(u_{k,i}+\nabla^T u_k^i\right)\tilde a_1}
     {\tilde a\,(\e+|\eps u_k|^2+|\operatorname{div}u_k|^2)^{\alpha/2}}\psi^2\,dx
\right|
\\&\le
C(n,p)\int_{B_{2R}}
|\nabla f_k|\,|\eps u_k|^{1-\alpha}\psi^2\,dx.
\end{split}
\end{equation}
Passing to a subsequence, we may assume that
$\nabla f_k\to\nabla f$ and $\eps u_k\to\eps u$ almost everywhere,
and that
\[
|\nabla f_k|\le h\in L^{\frac{2}{1+\alpha}}(B_{2R}),
\qquad
|\eps u_k|\le g\in L^2(B_{2R}).
\]
The integrands in \eqref{eq:smooth-data-J1} are therefore dominated by
\[
C(n,p)h\,g^{1-\alpha}\|\psi\|_\infty^2\in L^1(B_{2R}),
\]
by H\"older's inequality. For $J_2$, \eqref{abound} gives
\[
\tilde{a}(\e+|\eps u_k|^2)^{-\alpha/2}
|\eps u_k|^2\bigl(\psi^2+|\nabla\psi|^2\bigr)
\le
\e^{-1-\alpha/2}g^2
\bigl(\psi^2+|\nabla\psi|^2\bigr)\in L^1(B_{2R}).
\]
Consequently, for every fixed $\e\in(0,1)$, the sequence $\sqrt{\tilde{a}}\,
(\e+|\eps u_k|^2)^{-\alpha/4}\eps u_k\,\psi$ is uniformly bounded in $W^{1,2}(B_{2R})$ with respect to $k$.
Since $\nabla u_k\to\nabla u$ almost everywhere, the continuity of
$\tilde{a}$ and the fact that $\e>0$ imply that
\[
\sqrt{\tilde{a}}\,
(\e+|\eps u_k|^2)^{-\alpha/4}\eps u_k\,\psi
\longrightarrow
\sqrt{\tilde{a}}\,
(\e+|\eps u|^2)^{-\alpha/4}\eps u\,\psi
\qquad\text{a.e. in } B_{2R}.
\]
Choosing $\psi\in C_c^\infty(B_{2R})$ such that
\[
0\le\psi\le1,\qquad
\psi\equiv1\text{ in }B_R,\qquad
|\nabla\psi|\le\frac{C}{R},
\]
the Dominated Convergence Theorem on the right-hand side and the weak lower semicontinuity of the $W^{1,2}$ norm on the left-hand side yield the desired estimate.
\end{proof}

We now prove Theorem~\ref{main_sec_4} by applying
Proposition~\ref{prop:regularized-local-estimate}
to the approximating solutions and passing to the limit.
We follow the approximation scheme in \cite{BCDP26},
which we recall below.

\begin{proof}[Proof of Theorem \ref{main_sec_4}]
\smallskip
\noindent\textbf{Step 1: approximating problems.}
We first assume that $f\in C^\infty(\Omega)$.
Let $u\in W^{1,p}_{\mathrm{loc}}(\Omega)$ be a weak
solution to \eqref{eq:system}, and fix
$B_{2R}\Subset\Omega$. Choose $u_m\in C^\infty(\Omega)$ such that
\begin{equation}\label{eq:smooth-boundary-approximation}
u_m\longrightarrow u
\qquad\text{in }W^{1,p}_{\mathrm{loc}}(\Omega).
\end{equation}
For $\e\in(0,1)$, let $a_{p,\e}$ and $\mathcal A_{p,\e}$ be defined by \eqref{aeps}.
We denote by
$u_{\e,m}\in u_m+W^{1,2}_0(B_{2R})$
the unique weak solution to
\begin{equation}\label{eq:approximating-dirichlet-problem}
\begin{cases}
-\operatorname{div}\bigl(\mathcal A_{p,\e}
(\eps u_{\e,m})\bigr)=f
&\text{in }B_{2R},\\
u_{\e,m}=u_m
&\text{on }\partial B_{2R}.
\end{cases}
\end{equation}
In the expressions involving $u_{\e,m}$, we use the convention
\[
\tilde{a}
=\tilde{a}\!\left(\sqrt{\e+|\eps u_{\e,m}|^2}\right)
=a_{p,\e}(|\eps u_{\e,m}|).
\]
\smallskip
\smallskip
\noindent\textbf{Step 2: passage to the limit as $\e\to0$.}

Let $f$ and $u$ be as in Step 1.
We fix $m\in\N$ and show that, up to a subsequence,
$u_{\e,m}$ converges to the weak solution
$w_m\in u_m + W^{1,\min \{2,p\}}_0(B_{2R})$ of
\begin{equation}\label{eq:limit-dirichlet-problem}
\begin{cases}
-\operatorname{div}\bigl(\mathcal A_p(\eps w_m)\bigr)=f
&\text{in }B_{2R},\\
w_m=u_m
&\text{on }\partial B_{2R}.
\end{cases}
\end{equation}
We also prove that
$|\eps w_m|^{(p-2-\alpha)/2}\eps w_m\in W^{1,2}(B_R)$
and
\begin{equation}\label{eq:weighted-estimate-fixed-m}
\begin{split}
&\left\|
|\eps w_m|^{(p-2-\alpha)/2}\eps w_m
\right\|_{W^{1,2}(B_R)}^2
\\
&\qquad\quad\le
C(n,p,\alpha)\int_{B_{2R}}
|\nabla f|\,|\eps w_m|^{1-\alpha}\,dx+
C(n,p,\alpha,R)
\int_{B_{2R}}|\eps w_m|^{p-\alpha}\,dx,
\end{split}
\end{equation}
with a constant independent of $m$.

We recall that by 
\cite[(7.8)--(7.10)]{BCDP26}, we have
\begin{equation}\label{eq:uniform-approximation-energy}
\sup_{\e\in(0,1)}
\int_{B_{2R}}B_{p,\e}(|\eps u_{\e,m}|)\,dx
\le C_m,
\end{equation}
where $C_m$ is independent of $\e$, and, by \cite[(7.11)]{BCDP26}, up to a subsequence,
\begin{equation}\label{eq:weak-limit-fixed-m}
u_{\e,m}\rightharpoonup w_m
\qquad\text{weakly in }
W^{1,\min\{p,2\}}(B_{2R}).
\end{equation}
For every ball $B_{2r}\Subset B_{2R}$,
Proposition~\ref{prop:regularized-local-estimate} yields
\begin{equation}\label{eq:weighted-approximation-estimate}
\begin{split}
&\left\|
\sqrt{\tilde{a}}\,
(\e+|\eps u_{\e,m}|^2)^{-\alpha/4}
\eps u_{\e,m}
\right\|_{W^{1,2}(B_r)}^2
\\
&\qquad\qquad\le
C(n,p,\alpha)\int_{B_{2r}}
|\nabla f|\,|\eps u_{\e,m}|^{1-\alpha}\,dx\\
&\qquad\qquad\qquad+
C(n,p,\alpha,r)
\int_{B_{2r}}
\tilde{a}\,(\e+|\eps u_{\e,m}|^2)^{-\alpha/2}
|\eps u_{\e,m}|^2\,dx.
\end{split}
\end{equation}
Here $\tilde{a}$ is evaluated at
$\sqrt{\e+|\eps u_{\e,m}|^2}$.

We claim that, uniformly in $\e$, there exists a positive constant $C(p,\alpha)$ such that
\begin{equation}\label{eq:weighted-energy-comparison}
t^{1-\alpha}
+a_{p,\e}(t)(\e+t^2)^{-\alpha/2}t^2
\le C(p,\alpha)\bigl(1+B_{p,\e}(t)\bigr),
\qquad t\ge0.
\end{equation}
Indeed, for $t\ge1$, \eqref{eq:a-B-comparison} gives
\[
a_{p,\e}(t)(\e+t^2)^{-\alpha/2}t^2
\le a_{p,\e}(t)t^2
\le\max\{p,2\}B_{p,\e}(t).
\]
For $0<t\le1$, monotonicity of
$t\mapsto t a_{p,\e}(t)$ yields
\[
a_{p,\e}(t)(\e+t^2)^{-\alpha/2}t^2
\le a_{p,\e}(1)t^{1-\alpha}\le C(p).
\]
The term $t^{1-\alpha}$, in \eqref{eq:weighted-energy-comparison}, is controlled by
\eqref{eq:B-power-bounds}, since
$0<1-\alpha<\min\{p,2\}$.

Since $\nabla f$ is bounded on $B_{2R}$,
\eqref{eq:uniform-approximation-energy},
\eqref{eq:weighted-approximation-estimate} and
\eqref{eq:weighted-energy-comparison} (with a covering and diagonal argument) show that
\[
\sqrt{\tilde{a}}\,
(\e+|\eps u_{\e,m}|^2)^{-\alpha/4}
\eps u_{\e,m}
\]
is uniformly bounded in $W^{1,2}_{\mathrm{loc}}(B_{2R})$.
We now argue as in \cite[(7.13)--(7.15)]{BCDP26},
applying \cite[Lemma~4.1]{BCDP26} with
\[
a(t)=\sqrt{a_{p,\varepsilon}(t)}
(\varepsilon+t^2)^{-\alpha/4}.
\]
Indeed, by 	\eqref{eq:hat-derivative},
\[
-\frac12<
\frac{\min\{p-2,0\}-\alpha}{2}
\leq\frac{ta'(t)}{a(t)}
\leq\frac{\max\{p-2,0\}}{2},
\]
uniformly in \(\varepsilon\). Consequently, up to a subsequence, we obtain 
\begin{equation}\label{eq:strain-convergence-fixed-m}
\eps u_{\e,m}\longrightarrow\eps w_m
\qquad\text{a.e. in }B_{2R}.
\end{equation}
Arguing as in \cite[(7.16)--(7.18)]{BCDP26},
we conclude that $w_m$ is the unique weak solution to
\eqref{eq:limit-dirichlet-problem}.
Here, the convergence of the stress tensor in
$L^1(B_{2R})$ follows from
\eqref{eq:strain-convergence-fixed-m},
\eqref{eq:uniform-approximation-energy}
and Vitali's convergence theorem.
Therefore, we deduce 
\begin{equation}\label{eq:weighted-field-convergence}
\begin{split}
&\sqrt{\tilde{a}}\,
(\e+|\eps u_{\e,m}|^2)^{-\alpha/4}\eps u_{\e,m}\longrightarrow
|\eps w_m|^{(p-2-\alpha)/2}\eps w_m
\qquad\text{in }L^2_{\mathrm{loc}}(B_{2R}),
\end{split}
\end{equation}
and weakly in $W^{1,2}_{\mathrm{loc}}(B_{2R})$. Passing to the limit in
\eqref{eq:weighted-approximation-estimate}, we obtain
\begin{equation}
\begin{split}
&\left\|
|\eps w_m|^{(p-2-\alpha)/2}\eps w_m
\right\|_{W^{1,2}(B_r)}^2
\\
&\qquad\quad\le
C(n,p,\alpha)\int_{B_{2r}}
|\nabla f|\,|\eps w_m|^{1-\alpha}\,dx+
C(n,p,\alpha,r)
\int_{B_{2r}}|\eps w_m|^{p-\alpha}\,dx.
\end{split}
\end{equation}
Finally, letting $r\rightarrow R$, monotone convergence
yields \eqref{eq:weighted-estimate-fixed-m}.

\smallskip
\noindent\textbf{Step 3: passage to the limit as $m\to\infty$.}

Let $f$ and $u$ be as in Step 1.
The argument leading to \cite[(7.21) and  (7.27)]{BCDP26}
gives
\begin{equation}\label{eq:convergence-wm}
\begin{split}
&\|w_m\|_{W^{1,p}(B_{2R})}\le C,\\
&\eps w_m\longrightarrow\eps u
\qquad\text{in }L^p(B_{2R}),
\end{split}
\end{equation}
where $C$ is independent of $m$.

Since $\nabla f$ is bounded on $B_{2R}$,
\eqref{eq:weighted-estimate-fixed-m} and
\eqref{eq:convergence-wm} imply
\[
\left\|
|\eps w_m|^{(p-2-\alpha)/2}\eps w_m
\right\|_{W^{1,2}(B_R)}
\le C.
\]
Moreover, since $p-\alpha>0$, the
convergence in \eqref{eq:convergence-wm} yields, up to a subsequence, 
\[
|\eps w_m|^{(p-2-\alpha)/2}\eps w_m
\longrightarrow
|\eps u|^{(p-2-\alpha)/2}\eps u
\qquad\text{a.e. in }B_R.
\]
We therefore obtain, up to a further subsequence,
\begin{equation}\label{eq:weighted-field-limit-m}
|\eps w_m|^{(p-2-\alpha)/2}\eps w_m
\rightharpoonup
|\eps u|^{(p-2-\alpha)/2}\eps u
\qquad\text{weakly in }W^{1,2}(B_R).
\end{equation}
Since $0<1-\alpha<p$,
$0<p-\alpha<p$, dominated convergence applies to both integrals on
the right-hand side of \eqref{eq:weighted-estimate-fixed-m}. Combining this with weak lower semicontinuity on the
left-hand side, we conclude that
\begin{equation}\label{eq:weighted-estimate-smooth-data}
\begin{split}
&\left\|
|\eps u|^{(p-2-\alpha)/2}\eps u
\right\|_{W^{1,2}(B_R)}^2
\\
&\qquad\quad\le
C(n,p,\alpha)\int_{B_{2R}}
|\nabla f|\,|\eps u|^{1-\alpha}\,dx+
C(n,p,\alpha,R)
\int_{B_{2R}}|\eps u|^{p-\alpha}\,dx.
\end{split}
\end{equation}
This proves the desired estimate when
$f\in C^\infty(\Omega)$.

\smallskip
\noindent\textbf{Step 4: removing the assumption on $f$.} Let $f \in W_\alpha(B_{2R})$.
Choose $\{f_k\}\subset C^\infty(\Omega)$ such that
\[
f_k\longrightarrow f
\quad\text{in }
W_\alpha(B_{2R}).
\]
For every $k$, let $u_k$ be the unique
weak solution of \begin{equation*}
\begin{cases}
-\operatorname{div}(|\eps u_k|^{p-2}\eps u_k\bigr)=f_k
&\text{in }B_{2R},\\
u_k-u\in W^{1,p}_0(B_{2R}).
\end{cases}
\end{equation*}
Applying \eqref{eq:weighted-estimate-smooth-data} with $u_k$ and $f_k$ in place of $u$ and $f$, we obtain
\begin{equation*}
\begin{split}
&\left\|
|\eps u_k|^{(p-2-\alpha)/2}\eps u_k
\right\|_{W^{1,2}(B_R)}^2
\\
&\qquad\quad\le
C(n,p,\alpha)\int_{B_{2R}}
|\nabla f_k|\,|\eps u_k|^{1-\alpha}\,dx+
C(n,p,\alpha,R)
\int_{B_{2R}}|\eps u_k|^{p-\alpha}\,dx.
\end{split}
\end{equation*}
Moreover, the assumptions on $f$ ensure that $f\in W^{-1,p'}(B_{2R})$. Hence, arguing as in \cite[Proposition 5.1]{BCDP26}, we obtain
\begin{equation}\label{se_domani}
    \eps u_k \rightarrow \eps u \ \text{ in } L^p{(B_{2R})}.
\end{equation}
Hence, passing to the limit as $k\rightarrow +\infty$, by weak lower semicontinuity of the $W^{1,2}$ norm, \eqref{se_domani} and by the assumptions on $f$, we get the corresponding integral
estimate for $u$. Finally, H\"older's inequality gives
\[
\int_{B_{2R}}|\nabla f|\,|\eps u|^{1-\alpha}\,dx
\le
\|\nabla f\|_{L^{p/(p-1+\alpha)}(B_{2R})}
\|\eps u\|_{L^p(B_{2R})}^{1-\alpha}.
\]
Since
\(
\int_{B_{2R}}|\eps u|^{p-\alpha}\,dx
=
\|\eps u\|_{L^{p-\alpha}(B_{2R})}^{p-\alpha},
\)
we obtain \eqref{eq:main-weighted-estimate}.
This concludes the proof.
\end{proof}

We are in position to prove Theorem~\ref{thm:stress-L2}.

\begin{proof}[Proof of Theorem~\ref{thm:stress-L2}]
Let $B_{2R}\Subset\Omega$. For every
$R\le\sigma<\tau\le2R$, choose
$\eta\in C_c^\infty(B_\tau)$ such that
$0\le\eta\le1$, $\eta=1$ in $B_\sigma$ and
$|\nabla\eta|\le C/(\tau-\sigma)$.

By Lemma~\ref{lem:stress-smooth}, for every
$u\in C^\infty(\Omega)$, we have
\begin{equation*}
\begin{split}
\int_{B_\sigma}
|\nabla(\tilde a\eps u)|^2\,dx
&\le C(n,p)\int_{B_{2R}}
|\operatorname{div}(\tilde a\eps u)|^2\,dx+
\frac{C(n,p)}{(\tau-\sigma)^2}
\int_{B_\tau\setminus B_\sigma}
|\tilde a\eps u|^2\,dx .
\end{split}
\end{equation*}
Thus, we recover \cite[(6.9)]{BCDP26} for the
regularized stress tensor, in the range of $p$
considered in the present theorem.
Following the proof of \cite[Lemma~6.2]{BCDP26},
starting from (6.9), we obtain
\begin{equation}\label{eq:stress-regularized-bound}
\begin{split}
&\frac1R\|\tilde a\eps u\|_{L^2(B_R)}
+\|\nabla(\tilde a\eps u)\|_{L^2(B_R)}
\\
&\qquad\le C(n,p)\Biggl(
\|\operatorname{div}(\tilde a\eps u)\|_{L^2(B_{2R})}
+\frac1{R^{1+n/2}}
\|\tilde a\eps u\|_{L^1(B_{2R})}
\Biggr),
\end{split}
\end{equation}
where $C(n,p)$ is independent of $\e$.

For fixed $\e\in(0,1)$, by \eqref{abound} and
\eqref{eq:hat-bounds}, the map $\mathcal A_{p,\e}$
is of class $C^1$ with bounded derivative.
Hence, by smooth approximation, as in the proof of
\cite[Lemma~6.3]{BCDP26},
\eqref{eq:stress-regularized-bound} also holds
for every $u\in W^{2,2}_{\mathrm{loc}}(\Omega)$. The conclusion now follows by repeating the
approximation arguments in the proofs of
\cite[Theorems~6.1 and~1.2]{BCDP26},
using \eqref{eq:stress-regularized-bound}
in place of \cite[(6.13)]{BCDP26}.
\end{proof}

\section{An inverse-weight estimate for the symmetric gradient}\label{sec:inverse-weight}
In this section, we derive estimates for the inverse weight
that will be used in the regularity arguments of the following
sections. We first establish an analogue of
Proposition~\ref{prop:regularized-local-estimate} for the
regularized system. By approximation, this estimate also holds
under the weaker assumptions on $f$ stated in that proposition.
Here we restrict the statement to smooth data, which is
sufficient for the approximation argument below.

\begin{prop}\label{prop:regularized-inverse-weight}
Let $\Omega\subset\R^n$ be open, $n\ge2$, and let $p>1$ and
$0<\alpha<1$ satisfy the assumptions of
Lemma~\ref{lem:local-estimate-p-greater-two} or
Lemma~\ref{lem:local-estimate-p-less-two}.
Let $\e\in(0,1)$ and $f\in C^\infty(\Omega)$.
If $u\in W^{1,2}_{\mathrm{loc}}(\Omega)$ is a weak solution of
\begin{equation}\label{zucchina}
    -\operatorname{div}\bigl(a_{p,\e}(|\eps u|)\eps u\bigr)=f
\qquad\text{in }\Omega,
\end{equation}
then, for every $B_{2R}\Subset\Omega$, we have
\begin{equation}\label{eq:regularized-inverse-weight}
\begin{split}
&\int_{B_R}
\frac{|f|^2}
{\tilde{a}(\e+|\eps u|^2)^{\alpha/2}}\,dx
\\
&\quad\le
C(n,p,\alpha)
\int_{B_{2R}}
|\nabla f|\,|\eps u|^{1-\alpha}\,dx+C(n,p,\alpha,R)
\int_{B_{2R}}
\tilde{a}(\e+|\eps u|^2)^{-\alpha/2}
|\eps u|^2\,dx.
\end{split}
\end{equation}
Here $\tilde{a}$ is understood according to
\eqref{eq:hat-convention}, and $C(n,p,\alpha)$, $C(n,p,\alpha,R)$ are positive constants.
\end{prop}

\begin{proof}
Fix $B_{2R}\Subset\Omega$ and choose
\[
\psi\in C_c^\infty(B_{2R}),\qquad
0\le\psi\le1,\qquad
\psi\equiv1\text{ in }B_R,\qquad
|\nabla\psi|\le\frac{C}{R}.
\]
As recalled in the proof of
Proposition~\ref{prop:regularized-local-estimate}, since $f\in C^\infty(\Omega)$, we have 
$u\in W^{2,2}_{\mathrm{loc}}(\Omega)$.
Therefore, the following function
\[
\varphi:=
\frac{f\,\psi^2}
{\tilde{a}(\e+|\eps u|^2)^{\alpha/2}}
\]
is an admissible test function in the weak formulation \eqref{zucchina}.

By computations, it follows that
\begin{equation*}
\begin{split}
\nabla\varphi
&=
\frac{\psi^2}
{\tilde{a}(\e+|\eps u|^2)^{\alpha/2}}
\nabla f-
\left(
\frac{\tilde{a}'(\e+|\eps u|^2)^{1/2}}{\tilde{a}}
+\alpha
\right)
\frac{\psi^2}
{\tilde{a}(\e+|\eps u|^2)^{(\alpha+2)/2}}
(\nabla\eps u\eps u)\,f
\\
&\qquad\quad+
\frac{2\psi}
{\tilde{a}(\e+|\eps u|^2)^{\alpha/2}}
(\nabla\psi)\,f.
\end{split}
\end{equation*}
Testing the equation \eqref{zucchina} with $\varphi$, we obtain
\begin{equation}\label{eq:inverse-weight-tested}
\begin{split}
&\int_\Omega
\frac{|f|^2}
{\tilde{a}(\e+|\eps u|^2)^{\alpha/2}}
\psi^2\,dx
\\
&\quad=
\int_\Omega
(\e+|\eps u|^2)^{-\alpha/2}
(\eps u\cdot\nabla f)\psi^2\,dx
\\
&\quad\qquad-
\int_\Omega
\left(
\frac{\tilde{a}'(\e+|\eps u|^2)^{1/2}}{\tilde{a}}
+\alpha
\right)
(\e+|\eps u|^2)^{-(\alpha+2)/2}
f\cdot\bigl[\eps u(\nabla\eps u\eps u)\bigr]^T
\psi^2\,dx
\\
&\quad\qquad+
2\int_\Omega
(\e+|\eps u|^2)^{-\alpha/2}
f\cdot(\eps u\nabla\psi)^T\psi\,dx,
\end{split}
\end{equation}
where we have used the fact that $\eps u\cdot (\nabla \eps u\eps u) f=f\cdot\bigl[\eps u(\nabla\eps u\eps u)\bigr]^T$ and $\eps u\cdot (\nabla \psi)f=f\cdot(\eps u\nabla\psi)^T$.
Recalling \eqref{eq:hat-bounds}, we have
\[
\left|
\frac{\tilde{a}'(\e+|\eps u|^2)^{1/2}}{\tilde{a}}
+\alpha
\right|
\le |p-2|+\alpha.
\]
Applying Young's inequality to the last two integrals in
\eqref{eq:inverse-weight-tested}, we obtain
\begin{equation}\label{eq:inverse-weight-young}
\begin{split}
\int_\Omega
\frac{|f|^2}
{\tilde{a}(\e+|\eps u|^2)^{\alpha/2}}
\psi^2\,dx&\leq \int_\Omega
(\e+|\eps u|^2)^{-\alpha/2}
|\nabla f|\,|\eps u|\psi^2\,dx
\\&\qquad+
\frac{1}{2} \int_\Omega
\frac{|f|^2}
{\tilde{a}(\e+|\eps u|^2)^{\alpha/2}}
\psi^2\,dx
\\
&\qquad+
(|p-2|+\alpha)^2
\int_\Omega
\tilde{a}(\e+|\eps u|^2)^{-\alpha/2}
|\nabla\eps u|^2\psi^2\,dx
\\
&\qquad+
4\int_\Omega
\tilde{a}(\e+|\eps u|^2)^{-\alpha/2}
|\eps u|^2|\nabla\psi|^2\,dx.
\end{split}
\end{equation}
Arguing as in the proof of Proposition \ref{prop:regularized-local-estimate}, starting from \eqref{eq:W22-smooth-estimate} and retaining its left-hand side throughout the approximation argument, we obtain
\[
\begin{aligned}
&\int_\Omega
\frac{\tilde a|\nabla\mathcal Eu|^2}
{(\varepsilon+|\mathcal Eu|^2)^{\alpha/2}}
\psi^2\,dx\le C(n,p,\alpha)\int_\Omega
|\nabla f|\,|\mathcal Eu|^{1-\alpha}\psi^2\,dx+C(n,p,\alpha)\int_\Omega
\frac{\tilde a|\mathcal Eu|^2}
{(\varepsilon+|\mathcal Eu|^2)^{\alpha/2}}
|\nabla\psi|^2\,dx.
\end{aligned}
\]
Combining this estimate with 	\eqref{eq:inverse-weight-young}, we obtain
\begin{equation*}
\begin{split}
&\int_\Omega
\frac{|f|^2}
{\tilde{a}(\e+|\eps u|^2)^{\alpha/2}}
\psi^2\,dx
\\
&\qquad\quad\le
C(n,p,\alpha)\left(
\int_\Omega
|\nabla f|\,|\eps u|^{1-\alpha}\psi^2\,dx
+
\int_\Omega
\tilde{a}(\e+|\eps u|^2)^{-\alpha/2}
|\eps u|^2|\nabla\psi|^2\,dx\right).
\end{split}
\end{equation*}
The properties of $\psi$ yield
\eqref{eq:regularized-inverse-weight}.
\end{proof}
The estimate in Proposition~\ref{prop:regularized-inverse-weight}
is uniform with respect to $\e$. By passing to the limit and
approximating the data, we obtain the following result for weak
solutions to \eqref{eq:system}.

\begin{thm}\label{teo_main_inv_p}
Let $\Omega\subset\R^n$ be open, $n\ge2$, and let $p>1$ and
$0<\alpha<1$ satisfy the assumptions of
Lemma~\ref{lem:local-estimate-p-greater-two} or
Lemma~\ref{lem:local-estimate-p-less-two}.
Let $u\in W^{1,p}_{\mathrm{loc}}(\Omega)$
be a weak solution to \eqref{eq:system}, with
$f\in W_\alpha(B_{2R})$ for every ball $B_{2R}\Subset\Omega$,
where $W_\alpha(B_{2R})$ is defined in
\eqref{assumption_on_f_space}.
Then, for every $B_{2R}\Subset\Omega$, it follows that 
\begin{equation}\label{eq:main-inverse-weight-estimate}
\begin{split}
\int_{B_R}|f|^2|\eps u|^{2-p-\alpha}\,dx
&\le
C(n,p,\alpha,R)\left(
\|\nabla f\|_{L^{p/(p-1+\alpha)}(B_{2R})}
\|\eps u\|_{L^p(B_{2R})}^{1-\alpha}
+\|\eps u\|_{L^{p-\alpha}(B_{2R})}^{p-\alpha}\right).
\end{split}
\end{equation}
\end{thm}

\begin{proof}[Proof of Theorem \ref{teo_main_inv_p}]
We follow the four-step approximation argument used in the proof of Theorem \ref{main_sec_4} and we detail only the passage to the limit in the inverse-weight estimate.

\smallskip
\noindent\textbf{Step 1: approximating problems.}
We first assume that $f\in C^\infty(\Omega)$ and fix
$B_{2R}=B_{2R}(x_0)\Subset\Omega$.
Let $u_m$ and $u_{\e,m}$ be the approximations introduced in
\eqref{eq:smooth-boundary-approximation} and
\eqref{eq:approximating-dirichlet-problem}.
For $R/2<r<R$, Proposition~\ref{prop:regularized-inverse-weight}
gives
\begin{equation}\label{eq:inverse-weight-approximation}
\begin{split}
\int_{B_r}
\frac{|f|^2}
{\tilde{a}(\e+|\eps u_{\e,m}|^2)^{\alpha/2}}\,dx
&\le
C(n,p,\alpha)
\int_{B_{2r}}
|\nabla f|\,|\eps u_{\e,m}|^{1-\alpha}\,dx
\\
&\qquad+
C(n,p,\alpha,R)
\int_{B_{2r}}
\tilde{a}(\e+|\eps u_{\e,m}|^2)^{-\alpha/2}
|\eps u_{\e,m}|^2\,dx.
\end{split}
\end{equation}

\smallskip
\noindent\textbf{Step 2: passage to the limit as $\e\to0$.}
Fix $m\in\N$.
By \eqref{eq:strain-convergence-fixed-m},
\[
\eps u_{\e,m}\longrightarrow\eps w_m
\qquad\text{a.e. in }B_{2R}.
\]
The definition \eqref{aeps} 
yields
\[
|f|^2|\eps w_m|^{2-p-\alpha}
\le
\liminf_{\e\to0}
\frac{|f|^2}
{\tilde{a}(\e+|\eps u_{\e,m}|^2)^{\alpha/2}}
\qquad\text{a.e. in }B_{2R}.
\]
Moreover, the uniform energy bound
\eqref{eq:uniform-approximation-energy} and the almost everywhere
convergence imply
\[
|\eps u_{\e,m}|^{1-\alpha}
\longrightarrow|\eps w_m|^{1-\alpha}
\qquad\text{strongly in }L^1(B_{2r}).
\]
The convergence of the second integral on the right-hand side
of \eqref{eq:inverse-weight-approximation} follows from
\eqref{eq:weighted-field-convergence}.
Since $\nabla f$ is bounded on $B_{2R}$, Fatou's lemma on the
left-hand side and these strong convergences on the right-hand
side allow us to pass to the limit in
\eqref{eq:inverse-weight-approximation}.

Finally, letting $r\uparrow R$ and using monotone convergence,
we obtain
\begin{equation}\label{eq:inverse-weight-fixed-m}
\begin{split}
\int_{B_R}|f|^2|\eps w_m|^{2-p-\alpha}\,dx
&\le
C(n,p,\alpha,R)
\left(\int_{B_{2R}}
|\nabla f|\,|\eps w_m|^{1-\alpha}\,dx
 +
\int_{B_{2R}}|\eps w_m|^{p-\alpha}\,dx\right).
\end{split}
\end{equation}

\smallskip
\noindent\textbf{Step 3: passage to the limit as $m\to\infty$.}
By \eqref{eq:convergence-wm},
\[
\eps w_m\longrightarrow\eps u
\qquad\text{strongly in }L^p(B_{2R}),
\]
and almost everywhere up to a subsequence.
Since $0<1-\alpha<p$ and $0<p-\alpha<p$, we have
\[
\begin{split}
|\eps w_m|^{1-\alpha}
&\longrightarrow|\eps u|^{1-\alpha}
\qquad\text{strongly in }L^1(B_{2R}),\\
|\eps w_m|^{p-\alpha}
&\longrightarrow|\eps u|^{p-\alpha}
\qquad\text{strongly in }L^1(B_{2R}).
\end{split}
\]
Applying Fatou's lemma on the left-hand side of
\eqref{eq:inverse-weight-fixed-m} and passing to the limit
on the right-hand side yield
\begin{equation}\label{eq:inverse-weight}
\begin{split}
\int_{B_R}|f|^2|\eps u|^{2-p-\alpha}\,dx
&\le
C(n,p,\alpha,R)\left(
\int_{B_{2R}}
|\nabla f|\,|\eps u|^{1-\alpha}\,dx
+
\int_{B_{2R}}|\eps u|^{p-\alpha}\,dx\right).
\end{split}
\end{equation}

\smallskip
\noindent\textbf{Step 4: removing the assumption on $f$.} Let $f \in W_\alpha(B_{2R})$.
Choose $\{f_k\}\subset C^\infty(\Omega)$ such that
\[
f_k\longrightarrow f
\quad\text{in }
W_\alpha(B_{2R}).
\]
For every $k$, let $u_k$ be the unique
weak solution of \begin{equation*}
\begin{cases}
-\operatorname{div}(|\eps u_k|^{p-2}\eps u_k\bigr)=f_k
&\text{in }B_{2R},\\
u_k-u\in W^{1,p}_0(B_{2R}).
\end{cases}
\end{equation*}
Applying \eqref{eq:inverse-weight} with $u_k$ and $f_k$ in place of $u$ and $f$, we obtain
\begin{equation*}
\begin{split}
\int_{B_R}|f_k|^2|\eps u_k|^{2-p-\alpha}\,dx
&\le
C(n,p,\alpha)
\int_{B_{2R}}
|\nabla f_k|\,|\eps u_k|^{1-\alpha}\,dx
+
C(n,p,\alpha,R)
\int_{B_{2R}}|\eps u_k|^{p-\alpha}\,dx.
\end{split}
\end{equation*}
Moreover, the assumptions on $f$ ensure that $f\in W^{-1,p'}(B_{2R})$. Hence, arguing as in \cite[Proposition 5.1]{BCDP26}, we obtain
\begin{equation}\label{se_domani_IW}
    \eps u_k \rightarrow \eps u \ \text{ in } L^p{(B_{2R})}.
\end{equation}
Passing to the limit by Fatou's lemma on the left-hand
side and the strong convergences on the right-hand side,
we obtain \eqref{eq:inverse-weight} for the original
datum $f$. Finally, by H\"older's inequality we conclude that
\eqref{eq:main-inverse-weight-estimate} holds.
\end{proof}

\section{Higher-order regularity estimates}

In this section, we prove Theorems~\ref{zappebuone} and~\ref{thm:W2q-below-two}, assuming the estimates in Theorem~\ref{thm:cz-symmetric-laplacian} and Remark~\ref{rem:cz-all-q} (proved in Section~\ref{sec:cz-estimates}). To this end, we first establish the local $W^{2,q}$ regularity of solutions to the regularized system, which allows us to apply the local estimate to the approximating solutions and pass to the limit.

For $n\ge2$ and $1<q<\infty$, define the following constant
\begin{equation}\label{eq:cz-constant}
 \bar C(n,q)=
 \begin{cases}
  \displaystyle\sqrt{\frac{n+1}{2}}\,\frac{2q-1}{(q-1)^2},
       &1<q<2,\\[6pt]
  \sqrt{2}, &q=2,\\[6pt]
  \displaystyle\min\!\left\{C(q-1),\,
                  \sqrt{\frac{n+1}{2}}\,(q^2-1)\right\},
       &2<q<\infty,
 \end{cases}
\end{equation}
where $C$ is a positive constant appearing in the Calder\'on--Zygmund estimate in \eqref{eq:cz-symmetric-linear-q}
of Proposition~\ref{prop:cz-symmetric-gradient}.

We begin with the following estimate for smooth functions.

\begin{prop}\label{prop:localized-calderon}
Let $\Omega\subset\R^n$ be open, $n\ge2$, and let $q>1$.
Assume that $p>1$ satisfies
\begin{equation}\label{assunzionisup}
-\frac1{\bar C(n,q)}
<p-2<
\frac1{\bar C(n,q)},
\end{equation}
where $\bar C(n,q)$ is defined in
\eqref{eq:cz-constant}. If $q>\min\{p,2\}$,
then for every $\e\in(0,1)$,
$u\in C^2(\Omega)$ and
$B_{2R}\Subset\Omega$, we have
\begin{equation}\label{eq:localized-calderon}
\begin{split}
\|\nabla\eps u\|_{L^q(B_R)}\le
C(n,p,q)
\left\|
\frac{\operatorname{div}(\tilde{a}\eps u)}
{\tilde{a}}
\right\|_{L^q(B_{2R})}
+
C(n,p,q,R)
\|u\|_{W^{1,\min\{p,2\}}(B_{2R})}. 
\end{split}
\end{equation}
Here $\tilde{a}=a_{p,\e}(|\eps u|)$,
$C(n,p,q)$  and $C(n,p,q,R)$ are positive constants. 

\noindent For $1<q\le\min\{p,2\}$, the preceding estimate remains valid
with $\|u\|_{W^{1,\min\{p,2\}}(B_{2R})}$ replaced by
$\|u\|_{W^{1,q}(B_{2R})}$.
\end{prop}

\begin{proof}

Let $R\le r<s\le2R$, and choose
$\psi\in C_c^\infty(B_s)$ such that
\begin{equation}\label{proprietàcutoff}
0\le\psi\le1,\qquad
\psi\equiv1\ \text{in }B_r,\qquad
|\nabla\psi|\le\frac{C(n)}{s-r},\qquad
|D^2\psi|\le\frac{C(n)}{(s-r)^2}.
\end{equation}
Our aim is to apply the bounds in Theorem~\ref{thm:cz-symmetric-laplacian} and Remark~\ref{rem:cz-all-q}
to $u\psi^2$ in order to estimate $\psi^2\nabla\eps u$.
With this aim, we first estimate $\Delta^{sym}u$ in terms of
$\operatorname{div}(\tilde{a}\eps u)/\tilde{a}$
and $\nabla\eps u$. Then, we estimate the differences
$\nabla\eps(u\psi^2)-\psi^2\nabla\eps u$ and
$\Delta^{sym}(u\psi^2)-\psi^2\Delta^{sym}u$,
which contain the terms involving derivatives of $\psi$.
We note that
\begin{equation}\label{gnampa}
\frac{\operatorname{div}(\tilde{a}\eps u)}
{\tilde{a}}
=
\Delta^{sym}u+
\frac{\tilde{a}'(\e+|\eps u|^2)^{-1/2}}{\tilde{a}}
[\eps u(\nabla\eps u\eps u)]^T.
\end{equation}
By \eqref{gnampa} and by \eqref{eq:hat-bounds}, we deduce that
\begin{equation}\label{eq:normalized-divergence-annular}
\left|
\Delta^{sym}u
\right|
\le |p-2|\,|\nabla\eps u|+\left|\frac{\operatorname{div}(\tilde{a}\eps u)}
{\tilde{a}}\right|.
\end{equation}
Since
\(
\eps(u\psi^2)
=
\psi^2\eps u+
\psi\bigl[(\nabla\psi)u+u^T\nabla^T\psi\bigr],
\)
we obtain
\begin{equation}\label{gonzalo}
\begin{split}
\|\nabla\eps(u\psi^2)-\psi^2\nabla\eps u\|_{L^q(B_s)}
&\le
4\|\psi|\nabla\psi|\,|\nabla u|\|_{L^q(B_s)}\\
&\qquad\quad+
2\left\|
\bigl(\psi|D^2\psi|+|\nabla\psi|^2\bigr)|u|
\right\|_{L^q(B_s)}.
\end{split}
\end{equation}
Similarly, recalling the definition of $\Delta^{sym}$, we have
\begin{equation}\label{karim}
\begin{split}
\|\Delta^{sym}(u\psi^2)-\psi^2\Delta^{sym}u\|_{L^q(B_s)}
&\le
C(n)\|\psi|\nabla\psi|\,|\nabla u|\|_{L^q(B_s)}
\\
&\qquad\quad+
C(n)\left\|
\bigl(\psi|D^2\psi|+|\nabla\psi|^2\bigr)|u|
\right\|_{L^q(B_s)}.
\end{split}
\end{equation}
Applying Theorem~\ref{thm:cz-symmetric-laplacian} and Remark~\ref{rem:cz-all-q}
to the function $u\psi^2$ and using \eqref{proprietàcutoff}, \eqref{gonzalo} and \eqref{karim}, we obtain
\begin{equation*}
\begin{split}
\|\psi^2\nabla\eps u\|_{L^q(B_s)}
&\le
\bar C(n,q)\|\psi^2\Delta^{sym}u\|_{L^q(B_s)}
\\
&\qquad\quad+
\frac{C(n,q)}{s-r}\|\nabla u\|_{L^q(B_s\setminus B_r)}
+
\frac{C(n,q)}{(s-r)^2}\|u\|_{L^q(B_s\setminus B_r)}.
\end{split}
\end{equation*}
Combining the previous estimate with
\eqref{eq:normalized-divergence-annular},
and recalling that $\psi=1$ in $B_r$, yields
\begin{equation*}
\begin{split}
\bigl(1-\bar C(n,q)|p-2|\bigr)
\|\nabla\eps u\|_{L^q(B_r)}&\le
\bar C(n,q)
\left\| 
\frac{\operatorname{div}(\tilde{a}\eps u)}
{\tilde{a}}
\right\|_{L^q(B_{2R})}
\\
&\qquad+
\frac{C(n,q)}{s-r}
\|\nabla u\|_{L^q(B_s\setminus B_r)}
+
\frac{C(n,q)}{(s-r)^2}
\|u\|_{L^q(B_s\setminus B_r)}.
\end{split}
\end{equation*}
Since $1-\bar C(n,q)|p-2|>0$, see \eqref{assunzionisup}, we obtain
\begin{equation}\label{eq:calderon-annular-remainders}
\begin{split}
\|\nabla\eps u\|_{L^q(B_r)}
&\le
C(n,p,q)
\left\|
\frac{\operatorname{div}(\tilde{a}\eps u)}
{\tilde{a}}
\right\|_{L^q(B_{2R})}
\\
&\qquad+
\frac{C(n,p,q)}{s-r}
\|\nabla u\|_{L^q(B_s\setminus B_r)}
+
\frac{C(n,p,q)}{(s-r)^2}
\|u\|_{L^q(B_s\setminus B_r)}.
\end{split}
\end{equation}

We now assume that $q>\min\{p,2\}$, since the case
$1<q\le\min\{p,2\}$ has already been settled.
We next estimate the last two terms by interpolation.
For every $v\in W^{1,q}(B_s\setminus\overline{B_r})$
and every $\delta\in(0,1]$, we have
\begin{equation}\label{eq:annular-gagliardo-nirenberg}
\begin{split}
\|v\|_{L^q(B_s\setminus B_r)}
&\le
C(n,p,q)\delta R
\|\nabla v\|_{L^q(B_s\setminus B_r)}
\\
&\qquad+
\frac{C(n,p,q)}
{\delta^{n(\frac1{\min\{p,2\}}-\frac1q)}
[(s-r)R^{n-1}]^{\frac1{\min\{p,2\}}-\frac1q}}
\|v\|_{L^{\min\{p,2\}}(B_s\setminus B_r)}.
\end{split}
\end{equation}
We note that this estimate follows from
\cite[Theorem~1.2]{LiZhang2022}
(see also Lemma~2.2 therein), applied on the fixed annulus
$B_2\setminus\overline{B_1}$, by a radial change of variables
and Young's inequality.
A similar annular estimate appears in
\cite[Lemma~3.4, equation~(3.25)]{Cma3}. 

We now choose
\(
\delta=\frac{s-r}{R}.
\)
Applying \eqref{eq:annular-gagliardo-nirenberg}
first to $u$ and then to $\nabla u$ and adding the resulting inequalities, we obtain
\begin{equation}\label{eq:cutoff-remainders-annular}
\begin{split}
&\frac{\|\nabla u\|_{L^q(B_s\setminus B_r)}}{s-r}
+
\frac{\|u\|_{L^q(B_s\setminus B_r)}}{(s-r)^2}\\
&\ \quad\le
C(n,p,q)\|D^2u\|_{L^q(B_s\setminus B_r)}
\\
&\ \quad\qquad+
\frac{C(n,p,q)
R^{\frac1{\min\{p,2\}}-\frac1q}}
{(s-r)^{2+(n+1)(\frac1{\min\{p,2\}}-\frac1q)}}\left( (s-r)
\|\nabla u\|_{L^{\min\{p,2\}}(B_{2R})}
+\|u\|_{L^{\min\{p,2\}}(B_{2R})}\right).
\end{split}
\end{equation}
By \eqref{siamoforti}, recalling that $|D^2u|\le3|\nabla\eps u|$, and substituting \eqref{eq:cutoff-remainders-annular}
into \eqref{eq:calderon-annular-remainders}, we infer that
\begin{equation}\label{eq:calderon-before-hole-filling}
\begin{split}
\|\nabla\eps u\|_{L^q(B_r)}
&\le
C\|\nabla\eps u\|_{L^q(B_s\setminus B_r)}
+
C\left\|
\frac{\operatorname{div}(\tilde{a}\eps u)}
{\tilde{a}}
\right\|_{L^q(B_{2R})}
\\
&\qquad\quad+\frac{C
R^{\frac1{\min\{p,2\}}-\frac1q}}
{(s-r)^{2+(n+1)(\frac1{\min\{p,2\}}-\frac1q)}}\left( (s-r)
\|\nabla u\|_{L^{\min\{p,2\}}(B_{2R})}
\right.\\
&\qquad\qquad\qquad\qquad\qquad\qquad\qquad\qquad\qquad\quad\left.+\|u\|_{L^{\min\{p,2\}}(B_{2R})}\right),
\end{split}
\end{equation}
where $C=C(n,p,q)>0$ is a fixed constant,
independent of $r$ and $s$.

We now add $C^q\|\nabla\eps u\|_{L^q(B_r)}$
to both sides of
\eqref{eq:calderon-before-hole-filling}.
By H\"older's inequality with exponents $(q,q/(q-1))$, we note that
\begin{equation*}
\begin{split}
C^q\|\nabla\eps u\|_{L^q(B_r)}
+
C\|\nabla\eps u\|_{L^q(B_s\setminus B_r)}&\le
C(1+C^q)^{1-\frac1q}
\left(
\|\nabla\eps u\|_{L^q(B_r)}^q+
\|\nabla\eps u\|_{L^q(B_s\setminus B_r)}^q
\right)^{1/q}
\\
&=
C(1+C^q)^{1-\frac1q}
\|\nabla\eps u\|_{L^q(B_s)}.
\end{split}
\end{equation*}
Dividing the resulting inequality by $1+C^q$,
we obtain
\begin{equation*}
\begin{split}
\|\nabla\eps u\|_{L^q(B_r)}
&\le
\frac{C}{{(1+C^q)}^{1/q}}
\|\nabla\eps u\|_{L^q(B_s)}
+
C\left\|
\frac{\operatorname{div}(\tilde{a}\eps u)}
{\tilde{a}}
\right\|_{L^q(B_{2R})}
\\&\quad\qquad+\frac{C
R^{\frac1{\min\{p,2\}}-\frac1q}}
{(s-r)^{2+(n+1)(\frac1{\min\{p,2\}}-\frac1q)}}\left( (s-r)
\|\nabla u\|_{L^{\min\{p,2\}}(B_{2R})}\right.\\
&\qquad\qquad\qquad\qquad\qquad\qquad\qquad\qquad\qquad\ \left.
+\|u\|_{L^{\min\{p,2\}}(B_{2R})}\right).
\end{split}
\end{equation*}
Since \(\frac{C}{(1+C^q)^{1/q}}<1,\)
the iteration lemma
\cite[Chapter~V, Lemma~3.1]{Giaquinta1983}
applies to the function
$r\mapsto\|\nabla\eps u\|_{L^q(B_r)}$
on $[R,2R]$.
Consequently,
\begin{equation*}
\begin{split}
\|\nabla\eps u\|_{L^q(B_R)}
&\le
C
\left\|
\frac{\operatorname{div}(\tilde{a}\eps u)}
{\tilde{a}}
\right\|_{L^q(B_{2R})}
\\&\qquad\quad+
\frac{C}
{R^{2+n(\frac1{\min\{p,2\}}-\frac1q)}}
\left(R\|\nabla u\|_{L^{\min\{p,2\}}(B_{2R})}
+
\|u\|_{L^{\min\{p,2\}}(B_{2R})}\right).
\end{split}
\end{equation*}
This proves \eqref{eq:localized-calderon}.
\end{proof}

To apply Proposition~\ref{prop:localized-calderon}
to weak solutions of the regularized system, we first
establish their local $W^{2,q}$ regularity.
Indeed, approximating a solution in $W^{2,2}_{\mathrm{loc}}$
by smooth functions $u_k$ does not, by itself, provide
a uniform $L^q$ bound for
$\operatorname{div}(a_{p,\e}(|\eps u_k|)\eps u_k)$
when $q>2$. Although the limiting divergence equals
$-f$, the smooth approximations need not satisfy
the same equation.

We therefore adapt the contraction argument used in
the proof of \cite[Lemma~9.16, pp.~241--242]
{GilbargTrudinger2001}.
Using the operator introduced in
Lemma~\ref{lem:symmetric-riesz-reconstruction},
we rewrite the localized equation as a fixed-point
equation and improve the integrability of the second
derivatives through successive Sobolev embeddings.
This argument is carried out for each fixed $\e>0$;
estimates independent of $\e$ will be obtained below.

\begin{prop}\label{prop:regularized-local-W2q}
Let $\Omega\subset\R^n$ be open, $n\ge2$, and let
$B_{2R}=B_{2R}(x_0)\Subset\Omega$.
Let $\e\in(0,1)$, $2< q<\infty$, and assume that
$p>1$ satisfies the condition in
Proposition~\ref{prop:localized-calderon}.
Suppose that $f\in C^\infty(\Omega)$ and that
$u\in W^{1,2}(B_{2R})$
is a weak solution to
\begin{equation}\label{eq:regularized-system-W2q}
-\operatorname{div}\bigl(a_{p,\e}(|\eps u|)\eps u\bigr)
=f
\qquad\text{in }B_{2R}.
\end{equation}
Then $u\in W^{2,q}_{\mathrm{loc}}(B_{2R})$.
\end{prop}

\begin{proof}
Since $u$ is a weak solution to the regularized system
\eqref{eq:regularized-system-W2q}, standard interior regularity
for fixed $\e>0$ yields
$u\in W^{2,2}_{\mathrm{loc}}(B_{2R})$. Recalling the definition \eqref{eq:hat-convention}, we set
\[
\mathcal B_u(x)[H]
:=
\frac{\tilde{a}'}
{\tilde{a}\sqrt{\e+|\eps u|^2}}
\bigl[\eps u(H\eps u)\bigr]^T,
\]
where $H=(H_{kij})\in\R^{n\times n\times n}$ and
$(H\eps u)^k:=\sum_{i,j=1}^nH_{kij}\eps_{ij}u$.
By \eqref{eq:hat-bounds}, we have 
\begin{equation}\label{eq:frozen-coefficient-bound}
|\mathcal B_u(x)[H]|
\le |p-2|\,|H|.
\end{equation}
By \eqref{gnampa} and  \eqref{eq:regularized-system-W2q} we deduce
\begin{equation}\label{eq:frozen-normalized-equation}
-\Delta^{sym}u
=
\frac{f}{\tilde{a}}
+\mathcal B_u(x)[\nabla\eps u]
\qquad\text{a.e. in }B_{2R}.
\end{equation}
Let $\psi\in C_c^\infty(B_{2R})$, with $0\le\psi\le1$,
and set $w:=u\psi^2$. Moreover, we extend $w$ and $\mathcal B_u$ by zero
outside $B_{2R}$. By \eqref{eq:frozen-normalized-equation}, we infer that
\begin{equation}\label{eq:localized-frozen-equation}
-\Delta^{sym}w=\mathcal B_u(x)[\nabla\eps w]+g_\psi[u],
\end{equation}
where
\begin{equation*}
    g_\psi[u]:=\psi^2\frac{f}{\tilde{a}}
-\bigl[\Delta^{sym}(u\psi^2)-\psi^2\Delta^{sym}u\bigr]-\mathcal B_u(x)
\bigl[\nabla\eps(u\psi^2)-\psi^2\nabla\eps u\bigr].
\end{equation*}
Reasoning as in the proof of
Proposition~\ref{prop:localized-calderon}, see \eqref{gonzalo} and \eqref{karim}, together with
\eqref{abound} and \eqref{eq:frozen-coefficient-bound}, yield
\[
\begin{split}
|g_\psi[u]|
&\le \e^{-1}\psi^2|f|
+C(n,p)\psi|\nabla\psi|\,|\nabla u|
\\
&\quad\qquad+C(n,p)
\bigl(\psi|D^2\psi|+|\nabla\psi|^2\bigr)|u|.
\end{split}
\]
Since $u\in W^{2,2}_{\mathrm{loc}}(B_{2R})$,
Sobolev embedding and the compact support of $\psi$ imply
$g_\psi[u]\in L^{q_1}(\R^n)\cap L^2(\R^n)$,
where $q_1=\min\{q,2n/(n-2)\}$ if $n>2$, and $q_1=q$
if $n=2$.

Set $h_0:=-\Delta^{sym}w$. Since
$w\in W^{2,2}(\R^n)$ has compact support, we have
$h_0\in L^2(\R^n)$ and, using
Lemma~\ref{lem:symmetric-riesz-reconstruction}, by density, we have
$\mathcal Lh_0=\nabla\eps w$.
Thus \eqref{eq:localized-frozen-equation} becomes
\begin{equation}\label{eq:known-fixed-point}
h_0=\mathcal B_u(x)[\mathcal Lh_0]+g_\psi[u].
\end{equation}
Now we want to prove that $h_0\in L^{q_1}(\R^n)$. We define
$F:L^{q_1}(\R^n;\R^n)\to L^{q_1}(\R^n;\R^n)$ by
$$F(h):=\mathcal B_u(x)[\mathcal Lh]+g_\psi[u].$$
By \eqref{eq:frozen-coefficient-bound} and
\eqref{eq:L-bound-barC}, we infer that
\[
\begin{split}
\|F(h)\|_{L^{q_1}}
&\le
|p-2|\bar C(n,q_1)\|h\|_{L^{q_1}}
+\|g_\psi[u]\|_{L^{q_1}},
\\
\|F(h_1)-F(h_2)\|_{L^{q_1}}
&\le
|p-2|\bar C(n,q_1)\|h_1-h_2\|_{L^{q_1}}.
\end{split}
\]
Hence $F$ maps $L^{q_1}$ into itself.
Moreover, since $2<q_1\le q$, the condition in
Proposition~\ref{prop:localized-calderon} gives
$$|p-2|\bar C(n,q_1)\le |p-2|\bar C(n,q)<1.$$
Therefore, $F$ is a contraction and has a unique fixed
point $h_*\in L^{q_1}(\R^n)$.

Subtracting the fixed-point equations for $h_0$ and $h_*$, since $h_*$ is identically zero in $B_{2R}^c$,
we obtain
\begin{equation*}
\begin{split}
\|h_0-h_*\|_{L^2(\R^n)}
&=
\|\mathcal B_u(x)[\mathcal L(h_0-h_*)]\|_{L^2(\R^n)}
\\
&\le |p-2|\,\|\mathcal L(h_0-h_*)\|_{L^2(\R^n)}
\\
&\le |p-2|\bar C(n,2)\|h_0-h_*\|_{L^2(\R^n)}.
\end{split}
\end{equation*}
Since $|p-2|\bar C(n,2)\le |p-2|\bar C(n,q)<1$,
we conclude that $\|h_0-h_*\|_{L^2(\R^n)}=0$.
Hence $h_0=h_*$ and
$\nabla\eps w=\mathcal Lh_*\in L^{q_1}(\R^n)$.

Using $|D^2w|\le3|\nabla\eps w|$ and the fact that
$w,\nabla w\in L^{q_1}(\R^n)$, we obtain
$w\in W^{2,q_1}(\R^n)$. Moreover, choosing $\psi=1$ on any prescribed ball compactly
contained in $B_{2R}$ yields
$u\in W^{2,q_1}_{\mathrm{loc}}(B_{2R})$.

We repeat the argument, replacing the current exponent
$s\ge2$ by $\min\{q,ns/(n-s)\}$ when $s<n$, and by $q$
when $s\ge n$. Thus, after finitely many steps, we obtain
$u\in W^{2,q}_{\mathrm{loc}}(B_{2R})$.
\end{proof}

Proposition~\ref{prop:regularized-local-W2q} now allows
us to apply \eqref{eq:localized-calderon} to the
approximating solutions. Their equation identifies
the normalized divergence with $-f/\tilde{a}$.
We control this term by the energy bounds when $p<2$
and by Proposition~\ref{prop:regularized-inverse-weight}
when $p>2$. We then conclude by following the
approximation procedure used in the preceding proofs.

\begin{proof}[Proof of Theorems~\ref{zappebuone} and~\ref{thm:W2q-below-two}]
\smallskip
\noindent\textbf{Step 1: approximating problems.}
We first assume that $f\in C^\infty(\Omega)$ and fix
$B_{2R}=B_{2R}(x_0)\Subset\Omega$.
Let $u_m$ and $u_{\e,m}$ be the approximations introduced in
\eqref{eq:smooth-boundary-approximation} and
\eqref{eq:approximating-dirichlet-problem}.

We have $u_{\e,m}\in W^{2,q}_{\mathrm{loc}}(B_{2R})$ by
Proposition~\ref{prop:regularized-local-W2q} for $q>2$ and by the local
$W^{2,2}$ regularity recalled in the proof of
Proposition~\ref{prop:regularized-local-estimate} for $1<q\le2$.
Hence, by local approximation in $W^{2,q}$, we may apply
Proposition~\ref{prop:localized-calderon} to $u_{\e,m}$.
Recalling \eqref{eq:approximating-dirichlet-problem},
for every $r<R/2$ and $q>\min\{p,2\}$ we obtain
\begin{equation}\label{eq:cz-regularized-approximation}
\begin{split}
\|\nabla\eps u_{\e,m}\|_{L^q(B_r)}
&\le
C(n,p,q)
\left\|\frac{f}{\tilde{a}}\right\|_{L^q(B_{2r})}+
C(n,p,q,r)
\|u_{\e,m}\|_{W^{1,\min\{p,2\}}(B_{2r})},
\end{split}
\end{equation}
where $\tilde{a}=a_{p,\e}(|\eps u_{\e,m}|)$. We recall that, when $1<q\leq \min\{p,2\}$, the norm
$\|u_{\e,m}\|_{W^{1,\min\{p,2\}}(B_{2r})}$ is replaced by
$\|u_{\e,m}\|_{W^{1,q}(B_{2r})}$.

\noindent\textbf{Step 2: passage to the limit as $\e\to0$.}
Fix $m\in\N$. By \eqref{eq:weak-limit-fixed-m}, up to a
subsequence,
\[
u_{\e,m}\rightharpoonup w_m
\qquad\text{weakly in }
W^{1,\min\{p,2\}}(B_{2R}).
\]
Consequently, the second term on the right-hand side of
\eqref{eq:cz-regularized-approximation} is uniformly bounded
with respect to $\e$.
We now show that the first term on the right-hand side of the preceding inequality
is uniformly bounded with respect to $\e$.
To this end, we distinguish four cases. Below, $C_m$ denotes a positive
constant which may depend on $m$, $r$ and the smooth
function $f$, but is independent of $\e$.

\smallskip
\noindent\emph{Case 1: $1<p<2$ and $q\ge2$.}
Dividing the numerator and denominator in the definition of
$a_{p,\e}(|\eps u_{\e,m}|)$, see \eqref{aeps}, by
$(\e+|\eps u_{\e,m}|^2)^{(2-p)/2}$, recalling that $0<\varepsilon\leq 1$, we obtain
\begin{equation}\label{naruto}
\frac1{\tilde{a}}
=
\frac{(\e+|\eps u_{\e,m}|^2)^{(2-p)/2}+\e}
{1+\e(\e+|\eps u_{\e,m}|^2)^{(2-p)/2}}
\le 2\e^{(2-p)/2}+|\eps u_{\e,m}|^{2-p}.
\end{equation}
Moreover, the assumption on $p$ in
\eqref{assunzionisupTeoprincipale} implies $q(2-p)<p$ ($C\geq 3/2$ in \eqref{eq:cz-constant}).
By \eqref{naruto}, by H\"older's inequality with exponents $(s_q/q,p/q(2-p))$, where $s_q$ is given in \eqref{eq:data-space-V}, and the uniform
$W^{1,p}(B_{2R})$ bound, we obtain
\begin{equation}\label{eq:cz-forcing-subquadratic}
\begin{split}
\int_{B_{2r}(x)}\frac{|f|^q}{\tilde{a}^q}\,dx
&\le
C(q)\e^{q(2-p)/2}\|f\|_{L^q(B_{2r}(x))}^q
\\
&\quad\qquad+
C(q)\|f\|_{L^{s_q}(B_{2r}(x))}^q
\|\eps u_{\e,m}\|_{L^p(B_{2r}(x))}^{q(2-p)}
\le C_m.
\end{split}
\end{equation}

\smallskip
\noindent\emph{Case 2: $p>2$ and $q\ge2$.}
By the assumptions of Theorem~\ref{zappebuone},
\[
 0<p-2<\frac{\alpha}{q-1}\le\alpha\le\frac14.
\]
Since $a_{p,\e}(t)\ge(\e+t^2)^{(p-2)/2}$ when
$\e+t^2\le1$ and $a_{p,\e}(t)\ge1$ when $\e+t^2\ge1$, we obtain
\begin{equation}\label{zio}
  \frac1{a_{p,\e}(t)^q}
\le
1+\frac1{a_{p,\e}(t)(\e+t^2)^{\alpha/2}},
\qquad t\ge0.  
\end{equation}
Consequently,
\begin{equation}\label{eq:cz-forcing-superquadratic}
\begin{split}
\int_{B_{2r}(x)}\frac{|f|^q}{\tilde{a}^q}\,dx
&\le
\int_{B_{2r}(x)}|f|^q\,dx+
\|f\|_{L^\infty(B_{2R})}^{q-2}
\int_{B_{2r}(x)}
\frac{|f|^2}
{\tilde{a}(\e+|\eps u_{\e,m}|^2)^{\alpha/2}}\,dx.
\end{split}
\end{equation}
Since $0<p-2<1/4$, Remark~\ref{rem:explicit-range-p-greater-two}
allows us to apply Proposition~\ref{prop:regularized-inverse-weight}. We obtain
\begin{equation*}
\begin{split}
&\int_{B_{2r}(x)}
\frac{|f|^2}
{\tilde{a}(\e+|\eps u_{\e,m}|^2)^{\alpha/2}}\,dx
\\
&\quad\quad\le
C(n,p,\alpha)\int_{B_{4r}(x)}
|\nabla f|\,|\eps u_{\e,m}|^{1-\alpha}\,dx
\\
&\qquad\qquad+
C(n,p,\alpha,r)\int_{B_{4r}(x)}
\tilde{a}(\e+|\eps u_{\e,m}|^2)^{-\alpha/2}
|\eps u_{\e,m}|^2\,dx
\le C_m.
\end{split}
\end{equation*}
The last inequality follows from \eqref{eq:uniform-approximation-energy} and
\eqref{eq:weighted-energy-comparison}, as in Step 2 of the proof of Theorem \ref{main_sec_4}.

\smallskip
\noindent\emph{Case 3: $1<p<2$ and $1<q<2$.}
Condition
\eqref{eq:p-range-below-two} implies
$q(2-p)<p$.
Applying H\"older's inequality,
as in Case~1, we obtain
\begin{equation*}
\begin{split}
\left\|\frac f{\tilde{a}}\right\|_{L^q(B_{2r}(x))}
&\le
2\e^{(2-p)/2}\|f\|_{L^q(B_{2r}(x))}
\\
&\quad+
\|f\|_{L^{s_q}(B_{2r}(x))}
\|\eps u_{\e,m}\|_{L^p(B_{2r}(x))}^{2-p}
\le C_m.
\end{split}
\end{equation*}

\smallskip
\noindent\emph{Case 4: $p>2$ and $1<q<2$.}
By \eqref{eq:p-range-below-two} and \eqref{eq:cz-constant},
\[
 0<p-2<\alpha\le\frac14,\qquad
 \bar C(n,2)(p-2)=\sqrt{2}\,(p-2)<\frac{\sqrt{2}}4<1.
\]
Thus \eqref{eq:cz-regularized-approximation} with $q=2$, gives
\[
 \|\nabla\eps u_{\e,m}\|_{L^2(B_r)}
 \le C(n,p)\left\|\frac{f}{\tilde a}\right\|_{L^2(B_{2r})}
 +C(n,p,r)\|u_{\e,m}\|_{W^{1,2}(B_{2r})}.
\]
By \eqref{zio} with $q=2$ and \eqref{eq:regularized-inverse-weight}, as in \textit{Case}~2,
\[
 \int_{B_{2r}}\frac{|f|^2}{\tilde a^2}\,dx
 \le \int_{B_{2r}}|f|^2\,dx
 +\int_{B_{2r}}\frac{|f|^2}
 {\tilde a(\e+|\eps u_{\e,m}|^2)^{\alpha/2}}\,dx
 \le C_m.
\]
Applying Proposition \ref{prop:regularized-inverse-weight}, we get the uniform bound in $\e$.

Combining \eqref{eq:cz-regularized-approximation} with
the estimates obtained in the four cases above, we obtain
the following two bounds for $q>\min\{p,2\}$. For $1<p<2$, \textit{Case~1} and \textit{Case~3} yield
\begin{equation}\label{eq:cz-epsilon-estimate-p-less-two}
\begin{split}
\|\nabla\eps u_{\e,m}\|_{L^q(B_r)}
&\le
C(n,p,q)\e^{(2-p)/2}
\|f\|_{L^q(B_{2r})}+
C(n,p,q)\|f\|_{L^{s_q}(B_{2r})}
\|\eps u_{\e,m}\|_{L^p(B_{2r})}^{2-p}
\\
&\qquad\quad+
C(n,p,q,r)
\|u_{\e,m}\|_{W^{1,p}(B_{2r})}.
\end{split}
\end{equation}
For $p>2$, \textit{Case~2} and \textit{Case~4}, together with
Proposition~\ref{prop:regularized-inverse-weight}, give
\begin{equation}\label{eq:cz-epsilon-estimate-p-greater-two}
\begin{split}
&\|\nabla\eps u_{\e,m}\|_{L^q(B_r)}\\
&\qquad\le
C(n,p,q,\alpha,r)
\|f\|_{L^{\max\{q,2\}}(B_{2r})}
\\
&\quad\qquad+
C(n,p,q,\alpha,r)
\|f\|_{L^\infty(B_{2R})}^{1-\frac{2}{\max\{q,2\}}}
\\
&\qquad\qquad\times
\Biggl[
\int_{B_{4r}}
|\nabla f|\,|\eps u_{\e,m}|^{1-\alpha}\,dx+
\int_{B_{4r}}
\tilde{a}(\e+|\eps u_{\e,m}|^2)^{-\alpha/2}
|\eps u_{\e,m}|^2\,dx
\Biggr]^{\frac1{\max\{q,2\}}}
\\
&\qquad\quad+
C(n,p,q,\alpha,r)
\|u_{\e,m}\|_{W^{1,2}(B_{2r})}.
\end{split}
\end{equation}
Notice that, in \textit{Case} 4, since $1<q<2$, we used the fact that $C(n,r,q)\|\nabla\eps u_{\e,m}\|_{L^q(B_r)} \leq \|\nabla\eps u_{\e,m}\|_{L^2(B_r)}$.

For $1<q\le p<2$, estimate
\eqref{eq:cz-epsilon-estimate-p-less-two} remains valid
with $\|u_{\e,m}\|_{W^{1,p}(B_{2r})}$ replaced by
$\|u_{\e,m}\|_{W^{1,q}(B_{2r})}$.
For $p>2$ and $1<q<2$, we retain the $W^{1,2}$ norm,
since Proposition~\ref{prop:localized-calderon}
has been applied with $q=2$.

The preceding estimates, together with the inequality
\(
|D^2u_{\varepsilon,m}|\leq 3|\nabla\mathcal E u_{\varepsilon,m}|,
\)
interpolation and the uniform \(W^{1,\min\{p,2\}}(B_{2R})\) bound, yield uniform local \(W^{2,q}\) bounds.

When \(1<q<2\), we also observe that
\(
\overline C(n,2)\leq\overline C(n,q).
\)
Hence, Proposition \ref{prop:localized-calderon} applies with $q=2$. Since \(f\) is smooth, we may repeat the estimates in \textit{Case} 1 and \textit{Case} 2 with \(q=2\), observing that \eqref{eq:p-range-below-two} implies \(2(2-p)<p\) for \(p<2\) and \(p-2<\alpha\) for \(p>2\). We thus obtain uniform local \(W^{2,2}\) bounds. Therefore, by \eqref{eq:weak-limit-fixed-m} and Rellich's theorem, up to a subsequence, we obtain
\begin{equation}\label{eq:cz-epsilon-convergences}
\begin{split}
u_{\e,m}&\rightharpoonup w_m
\qquad\text{weakly in }W^{2,q}_{\mathrm{loc}}(B_{2R}),
\\
u_{\e,m}&\rightarrow w_m
\qquad\text{strongly in }
W^{1,\min\{p,2\}}_{\mathrm{loc}}(B_{2R}),
\end{split}
\end{equation}
where $w_m$ is the weak solution of \eqref{eq:limit-dirichlet-problem}.

For $1<p<2$, the strong convergence in
\eqref{eq:cz-epsilon-convergences} allows us to pass
to the limit in both norms involving $u_{\e,m}$ on
the right-hand side of
\eqref{eq:cz-epsilon-estimate-p-less-two}.
Moreover, the term containing $\e^{(2-p)/2}$ tends to zero.

For $p>2$, we also use
\eqref{eq:weighted-field-convergence}, which implies
\[
\tilde{a}(\e+|\eps u_{\e,m}|^2)^{-\alpha/2}
|\eps u_{\e,m}|^2
\longrightarrow
|\eps w_m|^{p-\alpha}
\qquad\text{strongly in }L^1_{\mathrm{loc}}(B_{2R}).
\]
Since $0<\alpha<1$ and $\nabla f$ is locally bounded,
\eqref{eq:cz-epsilon-convergences} also yields
\[
\int_{B_{4r}}|\nabla f|\,|\eps u_{\e,m}|^{1-\alpha}\,dx
\longrightarrow
\int_{B_{4r}}|\nabla f|\,|\eps w_m|^{1-\alpha}\,dx.
\]
Thus, using weak lower semicontinuity on the left-hand
side, we may pass to the limit in
\eqref{eq:cz-epsilon-estimate-p-less-two} and
\eqref{eq:cz-epsilon-estimate-p-greater-two}.
By a  covering argument, we obtain, for $1<p<2$,
\begin{equation}\label{eq:cz-fixed-m-p-less-two}
\begin{split}
\|\nabla\eps w_m\|_{L^q(B_R)}
&\le
C(n,p,q)\|f\|_{L^{s_q}(B_{2R})}
\|\eps w_m\|_{L^p(B_{2R})}^{2-p}
\\
&\quad\qquad+
C(n,p,q,R)
\|w_m\|_{W^{1,p}(B_{2R})},
\end{split}
\end{equation}
and, for $p>2$,
\begin{equation}\label{eq:cz-fixed-m-p-greater-two}
\begin{split}
\|\nabla\eps w_m\|_{L^q(B_R)}
&\le
C(n,p,q,\alpha,R)
\|f\|_{L^{\max\{q,2\}}(B_{2R})}
\\
&\quad\quad+
C(n,p,q,\alpha,R)
\|f\|_{L^\infty(B_{2R})}^{1-\frac{2}{\max\{q,2\}}}
\\
&\qquad\quad\times
\Biggl[
\int_{B_{2R}}
|\nabla f|\,|\eps w_m|^{1-\alpha}\,dx
+
\int_{B_{2R}}
|\eps w_m|^{p-\alpha}\,dx
\Biggr]^{\frac1{\max\{q,2\}}}
\\
&\quad\quad+
C(n,p,q,\alpha,R)
\|w_m\|_{W^{1,2}(B_{2R})}.
\end{split}
\end{equation}
For $1<q\le p<2$, estimate
\eqref{eq:cz-fixed-m-p-less-two} remains valid
with $\|w_m\|_{W^{1,p}(B_{2R})}$ replaced by
$\|w_m\|_{W^{1,q}(B_{2R})}$.

\smallskip
\noindent\textbf{Step 3: passage to the limit as $m\to\infty$.}
The convergences established in Step~3 of the proof of
Theorem~\ref{main_sec_4}, give $w_m\to u$ strongly in $W^{1,p}(B_{2R})$.
The estimates
\eqref{eq:cz-fixed-m-p-less-two} and
\eqref{eq:cz-fixed-m-p-greater-two}
therefore imply that, up to a subsequence,
$w_m\rightharpoonup u$ weakly in $W^{2,q}(B_R)$.

Passing to the limit on the right-hand sides as in
Step~3 of the proof of Theorem~\ref{teo_main_inv_p},
and using weak lower semicontinuity on the left-hand
sides, we obtain the same estimates with $u$ in place
of $w_m$. This proves the result for smooth data.

\smallskip
\noindent\textbf{Step 4: removing the assumption on $f$.} In the case $p>2$ and $q>2$, we consider the sequence $\{f_k\}$ such that 
$\|f_k\|_{L^\infty(B_{2R})}\le
\|f\|_{L^\infty(B_{2R})}$, $f_k\rightarrow f$ in $L^s$, for every $s>1$, and $\nabla f_k\rightarrow \nabla f$ in $L^{p/(p-1+\alpha)}$. Otherwise,
let $f\in V_\alpha(B_{2R})$ and choose smooth approximations
$\{f_k\}$ converging to $f$ in the norms
required by \eqref{eq:data-space-V}.

Let $u_k\in u+W^{1,p}_0(B_{2R})$ be the unique weak solution to
\[
\begin{cases}
-\operatorname{div}\bigl(\mathcal A_p(\eps u_k)\bigr)=f_k
&\text{in }B_{2R},\\
u_k=u
&\text{on }\partial B_{2R}.
\end{cases}
\]
Since $f_k\to f$ in the dual of $W^{1,p}_0(B_{2R})$,
the energy and monotonicity argument used in Step~4
of the preceding proofs yields
$u_k\to u$ strongly in $W^{1,p}(B_{2R})$.

Applying Step~3 to $u_k$ and $f_k$, the assumptions
on $f$ give uniform $W^{2,q}(B_R)$--bounds.
For $p>2$, the integral involving $\nabla f$ is controlled by
H\"older's inequality with conjugate exponents
$p/(p-1+\alpha)$ and $p/(1-\alpha)$, exactly as in
Step~4 of the proof of Theorem~\ref{teo_main_inv_p}.

We may therefore pass to the limit in the estimates,
using the convergences from that step, the uniform
$L^\infty$ bound when required, and weak lower
semicontinuity on the left-hand sides.
Since $B_{2R}\Subset\Omega$ is arbitrary, we conclude that $u\in W^{2,q}_{\mathrm{loc}}(\Omega)$, with the asserted estimates after an application of H\"older's inequality.
\end{proof}

\section{Calder\'on--Zygmund estimates}\label{sec:cz-estimates}

In this section, we establish Calder\'on--Zygmund estimates
for the symmetric Laplacian. We prove the estimates in Theorem~\ref{thm:cz-symmetric-laplacian} and Remark~\ref{rem:cz-all-q}.
For related elliptic estimates, see
\cite{Beirao2016,AlBabaAlTakiHussein2024,SunWangZhang2011,Rabier2018}. For dimension-free estimates for systems of Riesz transforms, see
\cite{DR}.

In order to prove the main theorem, we first establish some preliminary results. We begin with Lemma~\ref{lem:symmetric-riesz-reconstruction},
where we construct a Fourier multiplier $\mathcal L$ such that
\(
 \mathcal L(-\Delta^{sym}u)=\nabla\eps u .
\)
Therefore, it suffices to estimate $\mathcal L$ on $L^q$.
\begin{lem}
\label{lem:symmetric-riesz-reconstruction}
Let $n\ge2$. For $\theta\in\mathbb S^{n-1}$ and
$k,i,j,\ell\in\{1,\ldots,n\}$, set
\begin{equation}\label{eq:symmetric-reconstruction-symbol}
m_{kij,\ell}(\theta)
:=
-\theta_k\theta_i\delta_{j\ell}
-\theta_k\theta_j\delta_{i\ell}
+\theta_k\theta_i\theta_j\theta_\ell.
\end{equation}
For $\xi\ne0$, define $\mathcal L$ on the Schwartz space $\mathcal S(\R^n;\R^n)$ by
\begin{equation}\label{eq:symmetric-reconstruction-multiplier}
\widehat{(\mathcal L G)_{kij}}(\xi)
=
\sum_{\ell=1}^n
m_{kij,\ell}\!\left(\frac{\xi}{|\xi|}\right)
\widehat{G^\ell}(\xi).
\end{equation}
Then, for every $u\in C_c^\infty(\R^n;\R^n)$,
\begin{equation}\label{eq:S-reconstruction}
\mathcal L(-\Delta^{sym}u)=\nabla\eps u.
\end{equation}
\end{lem}

\begin{proof}
Consider $G=-\Delta^{sym}u$.
By \eqref{eq:5}, we have
\[
 G^j=-\frac12\left(\Delta u^j+\partial_{x_j}\operatorname{div}u\right).
\]
Taking the Fourier transform and setting
$\theta=\xi/|\xi|$, we obtain
\begin{equation}\label{eq:symmetric-laplacian-fourier}
\widehat{G^j}(\xi)
=
\frac{|\xi|^2}{2}
\left(
\widehat{u^j}(\xi)
+\theta_j\sum_{\ell=1}^n
\theta_\ell\widehat{u^\ell}(\xi)
\right).
\end{equation}
Multiplying by $\theta_j$ and summing over $j$, we deduce
\[
\sum_{j=1}^n\theta_j\widehat{G^j}(\xi)
=
|\xi|^2\sum_{j=1}^n\theta_j\widehat{u^j}(\xi),
\]
since $\sum_{j=1}^n\theta_j^2=1$.
Using the previous equality, \eqref{eq:symmetric-laplacian-fourier} becomes
\begin{equation}\label{eq:symmetric-laplacian-fourier-inverse}
\widehat{u^j}(\xi)
=
\frac{1}{|\xi|^2}
\left(
2\widehat{G^j}(\xi)
-\theta_j\sum_{\ell=1}^n
\theta_\ell\widehat{G^\ell}(\xi)
\right).
\end{equation}
On the other hand, the definition of the symmetric gradient gives
\[
\widehat{\partial_{x_k}(\eps_{ij}u)}(\xi)
=
-\frac12\xi_k
\left(
\xi_i\widehat{u^j}(\xi)
+\xi_j\widehat{u^i}(\xi)
\right).
\]
Using \eqref{eq:symmetric-laplacian-fourier-inverse} and
$\xi=|\xi|\theta$, we conclude that
\[
\begin{aligned}
 \widehat{\partial_{x_k}(\eps_{ij}u)}(\xi)
 &=-\theta_k\theta_i\widehat{G^j}(\xi)
   -\theta_k\theta_j\widehat{G^i}(\xi)+\tfrac12\theta_k(\theta_i\theta_j+\theta_j\theta_i)
      \sum_{\ell=1}^n\theta_\ell\widehat{G^\ell}(\xi)\\
 &=-\theta_k\theta_i\widehat{G^j}(\xi)
   -\theta_k\theta_j\widehat{G^i}(\xi)
   +\theta_k\theta_i\theta_j
      \sum_{\ell=1}^n\theta_\ell\widehat{G^\ell}(\xi)\\
 &=\widehat{(\mathcal L G)_{kij}}(\xi).
\end{aligned}
\]
The last equality follows from \eqref{eq:symmetric-reconstruction-multiplier}. Applying the inverse Fourier transform yields \eqref{eq:S-reconstruction}.
\end{proof}
We extend $\mathcal L$ by complex linearity and write
\[
 (m(\theta)v)_{kij}=\sum_{\ell=1}^n m_{kij,\ell}(\theta)v^\ell,
 \qquad v\in\mathbb C^n.
\]

We first consider the case $q=2$.
\begin{lem}\label{siamopotenti}
Let $n\ge2$. The operator $\mathcal L$ defined in
\eqref{eq:symmetric-reconstruction-multiplier} satisfies
\begin{equation}\label{eq:L-two}
\|\mathcal Lh\|_{L^2(\R^n)}
\le\sqrt{2}\,\|h\|_{L^2(\R^n)}
\qquad\text{for every } \ h\in L^2(\R^n;\mathbb C^n).
\end{equation}

\end{lem}

\begin{proof}
Let $\theta\in\mathbb S^{n-1}$ and $v\in\mathbb C^n$.
By \eqref{eq:symmetric-reconstruction-symbol}, we have
\begin{equation*}
(m(\theta)v)_{kij}
=-\theta_k\left[
\theta_i v^j+\theta_j\left(
v^i-\theta_i\sum_{\ell=1}^n\theta_\ell v^\ell
\right)\right].
\end{equation*}
Since $|\theta|=1$, we have
\begin{equation}\label{sassocarta}
\sum_{i=1}^n\theta_i
\left(v^i-\theta_i\sum_{\ell=1}^n\theta_\ell v^\ell\right)=0.
\end{equation}
Using \eqref{sassocarta}, we thus obtain
\begin{equation*}
\begin{split}
|m(\theta)v|^2
&=\sum_{k,i,j=1}^n\theta_k^2
\left|\theta_i v^j+\theta_j
\left(v^i-\theta_i\sum_{\ell=1}^n\theta_\ell v^\ell\right)\right|^2
\\
&=|v|^2+\sum_{i=1}^n
\left|v^i-\theta_i\sum_{\ell=1}^n\theta_\ell v^\ell\right|^2=2|v|^2-\left|\sum_{\ell=1}^n\theta_\ell v^\ell\right|^2
\le 2|v|^2.
\end{split}
\end{equation*}
Taking $\theta=\xi/|\xi|$ and $v=\widehat h(\xi)$,
by Plancherel's identity and by the previous estimate, we obtain, for every
$h\in\mathcal S(\R^n;\mathbb C^n)$,
\begin{equation*}
\begin{split}
\|\mathcal Lh\|_{L^2(\R^n)}^2
&=\frac{1}{(2\pi)^n}\int_{\R^n}
\left|m\left(\frac{\xi}{|\xi|}\right)
\widehat h(\xi)\right|^2\,d\xi
\le\frac{2}{(2\pi)^n}\int_{\R^n}
|\widehat h(\xi)|^2\,d\xi
=2\|h\|_{L^2(\R^n)}^2.
\end{split}
\end{equation*}
By density, \eqref{eq:L-two} follows.
\end{proof}
To estimate $\mathcal L$ by duality, we bound the pairing of
$\mathcal L h$ with $F$ in terms of the third spatial derivatives
of $e^{t\Delta}h$ and the first spatial derivatives of $e^{t\Delta}F$.
We write $D^k$ for the vector of all ordered spatial derivatives of order $k$. In Lemma~\ref{cz:four} we express this pairing in terms of two heat
extensions. In particular, see lemma below, the quartic term in \eqref{eq:symmetric-reconstruction-symbol}
leads us to place three derivatives on one extension and one on the other (see \cite[Theorem~1]{DV} for a similar estimate involving one spatial derivative on each heat extension).
\begin{lem}\label{cz:four}
For all smooth compactly supported fields $h\colon\R^n\to\mathbb C^n$ and $F\colon\R^n\to\mathbb C^{n^3}$,
\begin{equation}\label{cz:bilinear-reduction}
 \left|\int_{\R^n}\mathcal L h\cdot\overline F\,dx\right|
 \le 12\int_0^\infty\!\int_{\R^n}t\,|D^3 e^{t\Delta}h|\,|D e^{t\Delta}F|\,dx\,dt .
\end{equation}
\end{lem}
\begin{proof}
By Plancherel's identity and \eqref{eq:symmetric-reconstruction-multiplier}, it follows that
\[
 \int_{\R^n}\mathcal L h\cdot\overline F\,dx
 =\frac{1}{(2\pi)^n}\int_{\R^n}\sum_{k,i,j=1}^n
 \bigl(m(\xi/|\xi|)\widehat{h}(\xi)\bigr)_{kij}\,
 \overline{\widehat{F}_{kij}(\xi)}\,d\xi .
\]
Since $|\xi|^2=\sum_{\ell=1}^n\xi_\ell^2$, we observe that
\[
\begin{aligned}
 &\bigl(m(\xi/|\xi|)\widehat{h}(\xi)\bigr)_{kij}=-\sum_{\ell=1}^n\frac{\xi_\ell}{|\xi|^4}
 \Bigl(\xi_k\xi_i\xi_\ell\widehat{h}^j(\xi)
 +\xi_k\xi_j\xi_\ell\widehat{h}^i(\xi)
 -\xi_k\xi_i\xi_j\widehat{h}^\ell(\xi)\Bigr).
\end{aligned}
\]
Moreover, we note that for $\xi\ne0$, the following identity holds
\[
 \frac{1}{|\xi|^4}=4\int_0^\infty t\,e^{-t|\xi|^2}e^{-t|\xi|^2}\,dt .
\]
 Recalling that $\mathcal F(e^{t\Delta}h)(\xi)=e^{-t|\xi|^2}\widehat{h}(\xi)$, writing $\partial_{ki\ell}=\partial_k\partial_i\partial_\ell$,
we obtain for the first term
\[
\begin{aligned}
 \mathcal F(\partial_{ki\ell}e^{t\Delta}h^j)(\xi)\,
    \overline{\mathcal F(\partial_\ell e^{t\Delta}F_{kij})(\xi)}&=(\ii\xi_k)(\ii\xi_i)(\ii\xi_\ell)\overline{\ii\xi_\ell}\,
 e^{-2t|\xi|^2}\widehat{h}^j(\xi)\,\overline{\widehat{F}_{kij}(\xi)}\\
 &=-\xi_k\xi_i\xi_\ell^2 e^{-2t|\xi|^2}
 \widehat{h}^j(\xi)\,\overline{\widehat{F}_{kij}(\xi)} .
\end{aligned}
\]
Applying Plancherel's identity again to each of the three terms and by the previous equality, we obtain
\[
\begin{aligned}
 &\int_{\R^n}\mathcal L h\cdot\overline F\,dx=4\int_0^\infty\!\int_{\R^n}t\sum_{k,i,j,\ell=1}^n
 \Bigl(\partial_{ki\ell}e^{t\Delta}h^j
       +\partial_{kj\ell}e^{t\Delta}h^i
       -\partial_{kij}e^{t\Delta}h^\ell\Bigr)
 \overline{\partial_\ell e^{t\Delta}F_{kij}}\,dx\,dt .
\end{aligned}
\]
Applying the Cauchy–Schwarz inequality, we get 
\[
\begin{aligned}
 \left|\sum_{k,i,j,\ell=1}^n
 \partial_{ki\ell}e^{t\Delta}h^j\,
 \overline{\partial_\ell e^{t\Delta}F_{kij}}\right|&\le
 \left(\sum_{k,i,j,\ell=1}^n|\partial_{ki\ell}e^{t\Delta}h^j|^2\right)^{1/2}
 \left(\sum_{k,i,j,\ell=1}^n|\partial_\ell e^{t\Delta}F_{kij}|^2\right)^{1/2}
 \\&=|D^3e^{t\Delta}h|\,|De^{t\Delta}F|.
\end{aligned}
\]
The other two terms are estimated in the same way. This proves \eqref{cz:bilinear-reduction}.
\end{proof}
To proceed, let $2\le q<\infty$, $q'=q/(q-1)$ and  set $\|h\|_q=\|h\|_{L^q(\R^n)}$.
By the previous lemma, our aim is to estimate the following term
\[
 \int_0^\infty\!\int_{\R^n}
 t\,|D^3e^{t\Delta}h|\,|De^{t\Delta}F|\,dx\,dt .
\]
Classical dissipation estimates yield
\[
 \|D^3e^{t\Delta}h\|_q\le C_n t^{-3/2}\|h\|_q,\qquad
 \|De^{t\Delta}F\|_{q'}\le C_n t^{-1/2}\|F\|_{q'} .
\]
By H\"older's inequality we deduce
\[
\begin{aligned}
 \int_{\R^n}t|D^3e^{t\Delta}h|\,|De^{t\Delta}F|\,dx
 &\le t\|D^3e^{t\Delta}h\|_q\|De^{t\Delta}F\|_{q'}\\
 &\le C_n\,t\cdot t^{-3/2}\cdot t^{-1/2}\|h\|_q\|F\|_{q'}
 =\frac{C_n}{t}\|h\|_q\|F\|_{q'} .
\end{aligned}
\]
The right hand side of the previous inequality is not integrable in time. Hence, to overcome this issue, we prove the following result. Let us now consider $q\ge3$. In order to prove the estimate in this case, we introduce a weight in the estimate for
$tD^3e^{t\Delta}h$ and its reciprocal in the estimate for
$De^{t\Delta}F$.
\begin{prop}\label{cz:heat}
Let $3\le q<\infty$ and $q'=q/(q-1)$. For all smooth compactly supported fields $h\colon\R^n\to\mathbb C^n$ and $F\colon\R^n\to\mathbb C^{n^3}$, we have
\begin{equation}\label{cz:bilinear}
 \int_0^\infty\!\int_{\R^n} t\,|D^3e^{t\Delta}h|\,|De^{t\Delta}F|\,dx\,dt
 \le C(q-1)\|h\|_q\|F\|_{q'} ,
\end{equation}
where $C$ is independent of $q$, $n$.
\end{prop}

\begin{proof}
If either field vanishes identically, the result is immediate.
Otherwise, by homogeneity we may assume $\|h\|_q=\|F\|_{q'}=1$. Set
\[
 \mathcal P=\Delta_x-\partial_t .
\]
Our aim is to find a nonnegative function $\mathcal B$ such that
\begin{equation}\label{cz:aim}
 \sup_{t>0}\int_{\R^n}\mathcal B(x,t)\,dx\le C,\qquad
 \mathcal P\mathcal B\ge (q'-1)t\,|D^3 e^{t\Delta}h|\,|D e^{t\Delta}F| .
\end{equation}
Moreover, at the end of the proof, we will show that 
\begin{equation}\label{stima_FINN}
 (q'-1)\int_\delta^T\!\int_{\R^n} t\,|D^3 e^{t\Delta}h|\,|D e^{t\Delta}F|\,dx\,dt\le \int_{\R^n}\bigl(\mathcal B(x,\delta)-\mathcal B(x,T)\bigr)\,dx\le C .
\end{equation}
Thus, letting $\delta\rightarrow0$ and $T\rightarrow\infty$ and dividing by $q'-1$ we prove the thesis.

Hence, the proof reduces to the construction of a suitable function $\mathcal B$. To this end, we proceed in two steps.
\par\smallskip
\noindent\textbf{Step 1.}
Set
\[
 W=e^{t\Delta}\bigl(|h|^{q-1}+|F|\bigr) .
\]
We notice that
\(
 |e^{t\Delta}F|\le e^{t\Delta}|F|\le W .
\)
Since for every $v\in L^{q'}(\R^n)$ and $t>0$ one has
\(
 \|e^{t\Delta}v\|_{q'}\le\|v\|_{q'},
\)
and since $(q-1)q'=q$, we obtain
\begin{equation}\label{cz:wnorm}
 \|W(\cdot,t)\|_{q'}
 \le\big\||h|^{q-1}+|F|\big\|_{q'}
 \le\|h\|_q^{q-1}+\|F\|_{q'}=2 .
\end{equation}
We want to obtain $t^2|D^3 e^{t\Delta}h|^2$ by applying $\mathcal P$ to a
function that we can bound in terms of $W$. To this end, set
\[
 U=|e^{t\Delta}h|^2+t|D e^{t\Delta}h|^2
       +\tfrac{t^2}{2}|D^2 e^{t\Delta}h|^2 .
\]
We first compute $\mathcal P U$. For any smooth field $v$,
\[
 \mathcal P(|v|^2)=2|Dv|^2+2\operatorname{Re}\bigl(\overline v\cdot\mathcal P v\bigr).
\]
Since $e^{t\Delta}h$ and all its spatial derivatives solve the heat
equation, the last term vanishes for each of them. Hence, we obtain
\begin{align*}
 &\mathcal P\bigl(|e^{t\Delta}h|^2\bigr)
 =2|D e^{t\Delta}h|^2,\\
 &\mathcal P\bigl(t|D e^{t\Delta}h|^2\bigr)
 =2t|D^2 e^{t\Delta}h|^2-|D e^{t\Delta}h|^2,\\
 &\mathcal P\bigl(\tfrac{t^2}{2}|D^2 e^{t\Delta}h|^2\bigr)
 =t^2|D^3 e^{t\Delta}h|^2-t|D^2 e^{t\Delta}h|^2 .
\end{align*}
Adding these identities gives
\begin{equation}\label{cz:Uident}
 \mathcal P U=|D e^{t\Delta}h|^2+t|D^2 e^{t\Delta}h|^2+t^2|D^3 e^{t\Delta}h|^2 .
\end{equation}
Fix $r\in[0,t]$. Since $U(\cdot,0)=|h|^2$, we have 
\begin{equation}\label{canitanti}
 \left.e^{(t-r)\Delta}U(\cdot,r)\right|_{r=0}
 =e^{t\Delta}(|h|^2),\qquad
 \left.e^{(t-r)\Delta}U(\cdot,r)\right|_{r=t}
 =U(\cdot,t).
\end{equation}
We differentiate with respect to $r$, keeping $t$ fixed. Since the
heat equation gives $\partial_\tau e^{\tau\Delta}v=e^{\tau\Delta}\Delta v$
for Schwartz functions $v$, the chain rule gives a minus sign when $\tau=t-r$.
Thus, for $0<r<t$,
\[
\begin{aligned}
 \frac{d}{dr}\bigl(e^{(t-r)\Delta}U(\cdot,r)\bigr)
 &=-e^{(t-r)\Delta}\Delta U(\cdot,r)
   +e^{(t-r)\Delta}\partial_r U(\cdot,r)\\
 &=-e^{(t-r)\Delta}(\mathcal P U)(\cdot,r).
\end{aligned}
\]
Integrating from $0$ to $t$ , by \eqref{canitanti}, we get
\[
 e^{t\Delta}(|h|^2)-U(\cdot,t)
 =\int_0^t e^{(t-r)\Delta}(\mathcal P U)(\cdot,r)\,dr\ge0,
\]
where the inequality follows from \eqref{cz:Uident} and the positivity of
the heat kernel. Hence
\[
 U(\cdot,t)\le e^{t\Delta}(|h|^2).
\]
We now bound $e^{t\Delta}(|h|^2)$ in terms of $W$.
Since $q\ge3$, we have $0<2(q'-1)=2/(q-1)\le1$. Hence, the function
$z\mapsto z^{2(q'-1)}$ is concave on $[0,\infty)$. Applying Jensen's
inequality to the heat kernel, which has integral one, we find
\begin{equation}\label{cz:Udom}
 \begin{aligned}
 U(\cdot,t)
 &\le e^{t\Delta}(|h|^2)=e^{t\Delta}\bigl((|h|^{q-1})^{2(q'-1)}\bigr)\le \bigl(e^{t\Delta}(|h|^{q-1})\bigr)^{2(q'-1)}
 \le W(\cdot,t)^{2(q'-1)} .
 \end{aligned}
\end{equation}

\par\smallskip
\noindent\textbf{Step 2.}
We now use the bounds from \textbf{Step 1} to prove the two inequalities in
\eqref{cz:aim}. Set
\begin{equation}\label{cz:energy}
 \mathcal B=(q'-1)\bigl(UW^{2-q'}+|e^{t\Delta}F|^2W^{q'-2}\bigr)+K W^{q'},
\end{equation}
where $K$ is a positive constant to be chosen later. By \eqref{cz:Udom} and $|e^{t\Delta}F|\le W$, the following inequalities hold
\[
 UW^{2-q'}\le W^{q'},\qquad \quad
 |e^{t\Delta}F|^2 W^{q'-2}\le W^{q'}.
\]
Using \eqref{cz:wnorm}, we obtain the first bound in \eqref{cz:aim}, namely
\[
 0\le \mathcal B\le (K+2(q'-1))W^{q'},\qquad
 \int_{\R^n}\mathcal B(x,t)\,dx\le(K+2(q'-1))\int_{\R^n}W^{q'}\,dx\le C .
\]
To prove the second inequality in \eqref{cz:aim}, we compute $\mathcal P(YW^\beta)$
for the two pairs
\[
 (Y,\beta)=(U,2-q')\qquad\text{and}\qquad (Y,\beta)=(|e^{t\Delta}F|^2,q'-2).
\]
In both cases 
\begin{equation}\label{stima_VV}
YW^\beta\le W^{q'} \quad\text{ and } \quad |DY|^2\le4Y\mathcal P Y.
\end{equation}
The first inequality is trivial. For the second one, we proceed as follows. Let $(Y,\beta)=(U,2-q')$. Differentiating $U$ with respect to the variable \(x_i\), we obtain
\[
\begin{aligned}
\partial_i U
=2\operatorname{Re}&\bigg(
\sum_{\ell=1}^n
\overline{e^{t\Delta}h^\ell}\,
\partial_i(e^{t\Delta}h^\ell)+t\sum_{j,\ell=1}^n
\overline{\partial_j(e^{t\Delta}h^\ell)}\,
\partial_{ij}(e^{t\Delta}h^\ell)\\
&\qquad+\frac{t^2}{2}\sum_{j,k,\ell=1}^n
\overline{\partial_{jk}(e^{t\Delta}h^\ell)}\,
\partial_{ijk}(e^{t\Delta}h^\ell)
\bigg).
\end{aligned}
\]
Taking the Euclidean norm with respect to $i$ and applying
the triangle and Cauchy-Schwarz inequalities, we obtain
\[
\begin{aligned}
|DU|
\leq 2\bigg(&|e^{t\Delta}h|\,|De^{t\Delta}h|+t|De^{t\Delta}h|\,|D^2e^{t\Delta}h|+\frac{t^2}{2}|D^2e^{t\Delta}h|\,|D^3e^{t\Delta}h|
\bigg).
\end{aligned}
\]
In particular, using \eqref{cz:Uident} and Cauchy-Schwarz inequality we conclude that
\begin{equation*}
\begin{split}
|DU|^2\leq 4U\bigg(
|De^{t\Delta}h|^2
+t|D^2e^{t\Delta}h|^2+\frac{t^2}{2}|D^3e^{t\Delta}h|^2
\bigg)\leq 4U\mathcal P U.
\end{split}
\end{equation*}
Regarding the case $(Y,\beta)=(|e^{t\Delta}F|^2,q'-2)$, using the equality \(\mathcal P(|e^{t\Delta}F|^2)=2|D e^{t\Delta}F|^2\), it is easily verified that
\[
\begin{aligned}
\bigl|D(|e^{t\Delta}F|^2)\bigr|^2
&\le 4|e^{t\Delta}F|^2|De^{t\Delta}F|^2=2Y\mathcal P Y\le 4Y\mathcal P Y.
\end{aligned}
\]
Since $\mathcal P W=0$, the product rule gives
\begin{equation}\label{eq_VV}
 \mathcal P(YW^\beta)
 = W^\beta\mathcal P Y+2\beta W^{\beta-1}DY\cdot DW
    +\beta(\beta-1)YW^{\beta-2}|DW|^2 .
\end{equation}
Using Young's inequality and the second inequality in \eqref{stima_VV}, we obtain
\begin{equation}\label{stima_VVV}
 2|\beta|W^{\beta-1}|DY|\,|DW|\le4\bigl(W^\beta\mathcal P Y\bigr)^{1/2}
          \bigl(YW^{\beta-2}|DW|^2\bigr)^{1/2}\le\tfrac12 W^\beta\mathcal P Y+8 YW^{\beta-2}|DW|^2 .
\end{equation}
Moreover, since $|\beta|\le 1 $, it follows that $\beta(\beta-1)-8 > -C$, where $C$ is a positive constant. Hence, by \eqref{eq_VV}, \eqref{stima_VVV} and the first inequality in \eqref{stima_VV}, we conclude that
\begin{equation}\label{cz:both}
 \mathcal P(YW^\beta)\ge\tfrac12 W^\beta\mathcal P Y-CW^{q'-2}|DW|^2 .
\end{equation}
In addition, since $\mathcal P W=0$, we deduce that
\[
 \mathcal P(KW^{q'})=Kq'(q'-1)W^{q'-2}|DW|^2 .
\]
Now, choosing $K$ large enough so that $Kq'-2C>0$, by \eqref{cz:Uident} and since $\mathcal P\bigl(|e^{t\Delta}F|^2\bigr)
 =2|D e^{t\Delta}F|^2$, we obtain
\begin{align*}
 \mathcal P\mathcal B
 &\ge\tfrac{q'-1}{2}\bigl(W^{2-q'}\mathcal P U+W^{q'-2}\mathcal P(|e^{t\Delta}F|^2)\bigr)\\
 &\ge\tfrac{q'-1}{2}\bigl(W^{2-q'}t^2|D^3 e^{t\Delta}h|^2+W^{q'-2}|D e^{t\Delta}F|^2\bigr)\\
 &\ge(q'-1)t\,|D^3 e^{t\Delta}h|\,|D e^{t\Delta}F|,
\end{align*}
where the last inequality follows from an application of the Cauchy-Schwarz inequality. This concludes \textbf{Step 2.}

\vspace{5pt}
To prove \eqref{stima_FINN} and thus to conclude the proof, let $\chi_R(x)=\chi(x/R)$, where $0\le\chi\le1$ is the classical cut-off function supported on $B_2$ and equal to one on the unit ball. For $0<\delta<T$, integrating by parts
twice  and by \eqref{cz:aim} we have
\[
\begin{aligned}
 &(q'-1)\int_\delta^T\!\int_{\R^n}\chi_R\,t|D^3 e^{t\Delta}h|\,|D e^{t\Delta}F|\,dx\,dt\\
 &\qquad\qquad\quad\le\int_{\R^n}\chi_R\bigl(\mathcal B(x,\delta)-\mathcal B(x,T)\bigr)\,dx+\int_\delta^T\!\int_{\R^n}\mathcal B\,\Delta\chi_R\,dx\,dt\\
 &\qquad\qquad\quad\le C+\frac{CT}{R^2}\|\Delta\chi\|_\infty,
\end{aligned}
\]
Hence, the thesis follows by first letting $R\to\infty$ and applying Fatou's lemma, and subsequently taking the limits $\delta\to0$ and $T\to\infty$.
\end{proof}

\begin{prop}\label{prop:cz-symmetric-gradient}
Let $n\ge2$ and $2\le q<\infty$. Then the operator $\mathcal L$, defined in \eqref{eq:symmetric-reconstruction-multiplier},  satisfies
\begin{equation}\label{eq:cz-symmetric-linear-q}
 \|\mathcal L h\|_{L^q(\R^n)}\le C(q-1)\|h\|_{L^q(\R^n)},
\end{equation}
where $C$ is a positive constant independent of $n$ and $q$.
\end{prop}

\begin{proof}
Let $h$ and $F$ be as in Lemma~\ref{cz:four}. For $q\ge3$, combining
\eqref{cz:bilinear-reduction} and Proposition \ref{cz:heat}, see \eqref{cz:bilinear}, gives
\[
 \left|\int_{\R^n}\mathcal L h\cdot\overline F\,dx\right|
 \le C(q-1)\|h\|_q\|F\|_{q'} .
\]
For $q=2$ the same conclusion follows from Lemma \ref{siamopotenti}.
Taking the supremum over $F$ with $\|F\|_{q'}\le1$ and using density
gives \eqref{eq:cz-symmetric-linear-q} in both cases.
For $2<q<3$, choose $0<\theta<1$ so that
\[
 \frac1q=\frac{1-\theta}{2}+\frac{\theta}{3}.
\]
The Riesz--Thorin interpolation theorem gives
\[
 \|\mathcal L\|_{q\to q}
 \le \|\mathcal L\|_{2\to2}^{1-\theta}
      \|\mathcal L\|_{3\to3}^{\theta}
 \le C(q-1).\qedhere
\]
\end{proof}

A second bound follows from Hyt\"onen's estimate.
It holds for every $1<q<\infty$ and gives an explicit
constant in terms of $n$ and $q$.

\begin{prop}\label{prop:cz-symmetric-heat}
Let $n\ge2$ and $1<q<\infty$. For every $h\in L^q(\R^n;\R^n)$,
\begin{equation}\label{eq:S-bound}
 \|\mathcal L h\|_{L^q(\R^n)}
 \le \sqrt{\frac{n+1}{2}}\,(\tilde{q}^2-1)\,\|h\|_{L^q(\R^n)},
 \qquad \tilde{q}=\max\!\left\{q,\frac{q}{q-1}\right\}.
\end{equation}
\end{prop}

\begin{proof}
\smallskip
We prove the estimate by expressing $\mathcal L$ in terms
of the operators $P$ and $U$ defined below, whose norms
are estimated using Lemma~\ref{Finlandia}.

\noindent\textbf{Step 1.}
Write $H_t=e^{t\Delta/2}$ for the heat semigroup. The Riesz transform $R_j$ is defined by
\[
 \mathcal F(R_j\psi)(\xi)=-\ii\frac{\xi_j}{|\xi|}\widehat \psi(\xi),
 \qquad \xi\ne0.
\]
For real-valued $\psi,g\in\mathcal S(\R^n)$ and $1\le i,j\le n$, we claim that
\begin{equation}\label{RieszHeatIdentity}
\int_{\mathbb{R}^n} (-R_i R_j \psi) g \, dx = \int_0^\infty \int_{\mathbb{R}^n} \partial_i(H_t \psi)\,\partial_j(H_t g)\,dx \, dt.
\end{equation}
Since $\mathcal F(\partial_i H_t \psi)(\xi)
=\ii\xi_i e^{-t|\xi|^2/2}\widehat \psi(\xi)$, Plancherel's identity gives
\begin{equation*}
\begin{split}
\int_{\mathbb{R}^n}
\partial_i\bigl(H_t \psi\bigr)\,
\partial_j\bigl(H_t g\bigr)\,dx=
\frac{1}{(2\pi)^n}
\int_{\mathbb{R}^n}
\xi_i\xi_j e^{-t|\xi|^2}
\widehat \psi(\xi)\overline{\widehat g(\xi)}\,d\xi.
\end{split}
\end{equation*}
Integrating in $t$, applying Fubini's theorem, using Plancherel's identity once more and observing that $\mathcal F(R_iR_j\psi)(\xi) = - \frac{\xi_i\xi_j}{|\xi|^2}\widehat \psi(\xi)$, we obtain
\begin{equation*}
\begin{split}
\int_0^\infty\int_{\mathbb{R}^n}
\partial_i\bigl(H_t \psi\bigr)\,
\partial_j\bigl(H_t g\bigr)\,dx\,dt&=
\frac{1}{(2\pi)^n}
\int_{\mathbb{R}^n}
\xi_i\xi_j\widehat \psi(\xi)\overline{\widehat g(\xi)}
\left(\int_0^\infty e^{-t|\xi|^2}\,dt\right)d\xi\\
&=
\frac{1}{(2\pi)^n}
\int_{\mathbb{R}^n}
\frac{\xi_i\xi_j}{|\xi|^2}
\widehat \psi(\xi)\overline{\widehat g(\xi)}\,d\xi=
\int_{\mathbb{R}^n}(-R_iR_j\psi)\,g\,dx.
\end{split}
\end{equation*}

\smallskip
\noindent\textbf{Step 2.}
We first estimate the operator 
\[
P: h\longmapsto
\left(-\sum_{j=1}^nR_iR_jh^j\right)_{i=1}^n.
\]
It is bounded on $L^q(\R^n;\R^n)$ by the boundedness of the scalar
Riesz transforms \cite{Duo}. We now estimate its norm.

For arbitrary $F,h\in\mathcal S(\R^n;\R^n)$,
applying \eqref{RieszHeatIdentity} to each pair
of components gives
\begin{equation*}
\begin{split}
\sum_{i=1}^n\int_{\R^n}
\left(-\sum_{j=1}^nR_iR_jh^j\right)F^i\,dx
&=
\int_0^\infty\int_{\R^n}
\sum_{i,j=1}^n
\partial_i(H_t h^j)
\partial_j(H_t F^i)\,dx\,dt
\\
&=
\int_0^\infty\int_{\R^n}
\left(D(H_t h)\right)^T
\cdot D(H_t F)\,dx\,dt.
\end{split}
\end{equation*}
Here $N=M=n$ and the coefficient map is transposition, $Az=z^T$.
Since $|z^T|=|z|$, its Euclidean operator norm is one. Applying Lemma \ref{Finlandia}, we obtain
\begin{equation}\label{eq:projection-bound-independent}
\left\|
Ph
\right\|_{L^q(\R^n)}
\le
(\tilde q-1)\|h\|_{L^q(\R^n)},
\end{equation}
for every $h\in L^q(\R^n;\R^n)$.

\smallskip
\noindent\textbf{Step 3.} We next estimate the operator
\[
U: h\longmapsto
\left(
-\frac12\bigl(R_kR_ih^j+R_kR_jh^i\bigr)
\right)_{k,i,j=1}^n.
\]
Again, the boundedness of the scalar Riesz transforms
ensures that this operator is bounded from
$L^q(\R^n;\R^n)$ to $L^q(\R^n;\R^{n^3})$.

Let $h\in\mathcal S(\R^n;\R^n)$ and
$F=(F_{kij})\in\mathcal S(\R^n;\R^{n^3})$ be arbitrary.
By \eqref{RieszHeatIdentity}, it follows that
\begin{equation}\label{eq:tensor-heat-independent}
\begin{split}
&-\frac12\sum_{k,i,j=1}^n
\int_{\R^n}
\bigl(R_kR_ih^j+R_kR_jh^i\bigr)F_{kij}\,dx
\\
&\qquad\qquad=
\frac12\int_0^\infty\int_{\R^n}
\sum_{k,i,j=1}^n
\Bigl[
\partial_k(H_t h^j)
\partial_i(H_t F_{kij})
+
\partial_k(H_t h^i)
\partial_j(H_t F_{kij})
\Bigr]\,dx\,dt.
\end{split}
\end{equation}
Define the linear map $B:\R^{n\times n}\to\R^{n\times n^3}$ by
\[
(Bz)_{\ell;kij}
=
\frac12\bigl(
\delta_{\ell i}z_{kj}
+\delta_{\ell j}z_{ki}
\bigr),
\]
where $\delta_{\ell i}$ denotes the Kronecker delta.
Then
\[
B \left(D(H_t h)\right)
\cdot D(H_t F)=
\frac12\sum_{k,i,j=1}^n
\Bigl[
\partial_k(H_t h^j)
\partial_i(H_t F_{kij})
+
\partial_k(H_t h^i)
\partial_j(H_t F_{kij})
\Bigr].
\]
Thus \eqref{eq:tensor-heat-independent} is the heat representation
of $U$, with $N=n$, $M=n^3$ and matrix $B$.

To compute its norm, we observe that
\begin{equation*}
\begin{split}
|Bz|^2
&=
\frac14\sum_{\ell,k,i,j=1}^n
\bigl(
\delta_{\ell i}z_{kj}
+\delta_{\ell j}z_{ki}
\bigr)^2
\\
&=
\frac14\left(
n\sum_{k,j=1}^n|z_{kj}|^2
+n\sum_{k,i=1}^n|z_{ki}|^2
+2\sum_{k,i=1}^n|z_{ki}|^2
\right)
=
\frac{n+1}{2}|z|^2.
\end{split}
\end{equation*}
Hence
\[
\|B\|
=
\sqrt{\frac{n+1}{2}}.
\]
Hyt\"onen's estimate applied to $U$ now gives
\begin{equation}\label{eq:tensor-bound-independent}
\left\|
Uh
\right\|_{L^q(\R^n)}
\le
\sqrt{\frac{n+1}{2}}(\tilde q-1)
\|h\|_{L^q(\R^n)},
\end{equation}
for every $h\in L^q(\R^n;\R^n)$.
For an arbitrary Schwartz field $h$, comparison of the symbols of $P$ and
$U$ with \eqref{eq:symmetric-reconstruction-symbol} gives
$\mathcal L h=-U(2h-Ph)$. The bounds
\eqref{eq:projection-bound-independent} and \eqref{eq:tensor-bound-independent}
therefore give
\[
 \|\mathcal L h\|_{L^q}
 \le \sqrt{\frac{n+1}{2}}\,(\tilde q-1)
       \bigl(2\|h\|_{L^q}+\|Ph\|_{L^q}\bigr)
 \le \sqrt{\frac{n+1}{2}}\,(\tilde q^2-1)\|h\|_{L^q}.
\]
Density of Schwartz fields in $L^q(\R^n;\R^n)$ proves \eqref{eq:S-bound}.
\end{proof}
\begin{proof}[Proof of Theorem~\ref{thm:cz-symmetric-laplacian} and Remark~\ref{rem:cz-all-q}]
By Lemma \ref{siamopotenti}, Propositions~\ref{prop:cz-symmetric-gradient}
and~\ref{prop:cz-symmetric-heat} for $q\ne2$, we obtain
\begin{equation}\label{eq:L-bound-barC}
\|\mathcal Lh\|_{L^q(\R^n)}
\le
\bar C(n,q)\|h\|_{L^q(\R^n)}
\qquad
\text{for every }h\in L^q(\R^n;\R^n).
\end{equation}
For $u\in C_c^\infty(\R^n;\R^n)$,
applying this bound to $h=-\Delta^{sym}u$ and using
\eqref{eq:S-reconstruction} yields
\[
\|\nabla\eps u\|_{L^q(\R^n)}
=
\|\mathcal L(-\Delta^{sym}u)\|_{L^q(\R^n)}
\le
\bar C(n,q)\|\Delta^{sym}u\|_{L^q(\R^n)}.
\]
The conclusion follows by density of
$C_c^\infty(\R^n;\R^n)$ in $W^{2,q}(\R^n;\R^n)$.
\end{proof}

\section*{Acknowledgements}
The authors are supported by PRIN PNRR P2022YFAJH \emph{Linear and Nonlinear PDEs: New directions and applications} and by Gruppo Nazionale per l'Analisi Matematica, la Probabilità. B. Sciunzi and D. Vuono have been partially supported by \emph{INdAM-GNAMPA Esistenza, regolarità e proprietà qualitative per problemi non lineari} E5324001950001. F. Iandoli and Giuseppe Spadaro have been partially supported by \emph{INdAM-GNAMPA Esistenza e proprietà qualitative per soluzioni di equazioni ellittiche con termini di ordine inferiore} E5324001950001.

\textbf{Declarations.} Data sharing is not applicable to this article as no datasets were generated or analyzed during the current study.
Conflicts of interest: The authors have no conflicts of interest to declare.

\end{document}